\documentclass[11pt,reqno]{amsart}

\usepackage[a4paper,margin=2.8cm]{geometry}
\usepackage[utf8]{inputenc}
\usepackage[T1]{fontenc}
\usepackage[english]{babel}
\usepackage{lmodern}

\usepackage{amsmath,amssymb,mathtools}
\usepackage{microtype}
\usepackage{booktabs}
\usepackage{graphicx}
\usepackage{caption}
\usepackage{xcolor}
\usepackage{cite}

\definecolor{verderef}{RGB}{0,170,0}
\definecolor{azulref}{RGB}{0,0,250}
\definecolor{emailcolor}{RGB}{120,0,0}

\usepackage[
    colorlinks=true,
    linkcolor=azulref,
    citecolor=verderef,
    urlcolor=magenta,
    bookmarks=true,
    bookmarksopen=true,
    bookmarksnumbered=true,
    bookmarksdepth=3,
    pdfpagemode=UseOutlines
]{hyperref}

\usepackage{bookmark}

\newtheorem{theorem}{Theorem}[section]
\newtheorem{lemma}[theorem]{Lemma}

\newtheorem{corollary}[theorem]{Corollary}
\theoremstyle{remark}
\newtheorem{remark}[theorem]{Remark}

\newcommand{\R}{\mathbb R}
\newcommand{\N}{\mathbb N}
\newcommand{\Z}{\mathbb Z}
\newcommand{\diag}{\operatorname{diag}}
\newcommand{\dd}{\,\mathrm d}
\newcommand{\wt}{\widetilde}
\newcommand{\obar}[1]{\overline{#1}}
\newcommand{\I}{\mathcal I}
\newcommand{\T}{\mathcal T}
\newcommand{\NN}{\mathcal N}
\newcommand{\MM}{\mathcal M}
\newcommand{\tr}[1]{#1^\text{T}}

\newcommand{\dqHUm}[2]{\text{H}_{#1}(#2\,|\,q)}
\newcommand{\zdHUm}[1]{\varsigma_{n,#1}(q)}
\newcommand{\dqHUmtil}[2]{\widetilde{\text{H}}_{#1}(#2\,|\,q)}

\newcommand{\dqHDo}[2]{\mathcal{H}_{#1}(#2\,|\,q)}
\newcommand{\zdHDo}[1]{\zeta_{n,#1}(q)}
\newcommand{\dqHDotil}[2]{\widetilde{\mathcal{H}}_{#1}(#2\,|\,q)}

\newcommand{\SSS}[4]{S_{#1}(#2;#3,#4\,|\,q)}
\newcommand{\SSStre}[2]{\mathcal S_{#1}(#2;\sqrt{1-t}\,|\,q)}
\newcommand{\zs}[1]{s_{n,#1}(\sqrt{1-t}\,|\,q)}
\newcommand{\SSStim}[2]{{\mathcal S}_{#1}(#2;i\sqrt{1-t}\,|\,q)}
\newcommand{\zsim}[1]{s_{n,#1}(i\sqrt{1-t}\,|\,q)}

\newcommand{\MP}[3]{P_{#1}^{(\lambda)}(#2;#3)}
\newcommand{\qMP}[2]{\mathcal{P}_{#1}(#2;a\,|\,q)}
\newcommand{\qMPtil}[2]{\wt{\mathcal{P}}_{#1}(#2)}
\newcommand{\zqMP}[1]{\rho_{n,#1}^{(\lambda)}(q)}
\newcommand{\zMP}[1]{p_{n,#1}^{(\lambda)}}

\newcommand{\kk}{k=1,\ldots,\lfloor n/2\rfloor}

\newcommand{\jn}{j=1,\ldots,n-1}
\newcommand{\jinf}{j=1,2,\ldots}
\newcommand{\jN}{j=0,\ldots,N-1}
\newcommand{\ninf}{n=1,2,\ldots}
\newcommand{\ee}{\qquad\text{and}\qquad}
\newcommand{\derlog}[1]{\frac{\partial}{\partial #1}\log}
\newcommand{\derlogbeta}[1]{\derlog{#1}[\beta_j(#1)]}
\newcommand{\EtaPC}[1]{\eta_{1}(#1) \,<\, \eta_{2}(#1)\,<\,\ldots\,<\,\eta_{n-1}(#1)}
\newcommand{\EtaPD}[1]{\eta_{n-1}(#1)\,<\,\ldots\,<\, \eta_{2}(#1)\,<\, \eta_{1}(#1)}
\newcommand{\EtaNC}[1]{\eta_{1}(#1)\,<\, \eta_{2}(#1)\,<\,\ldots\,<\,\eta_{n-1}(#1)}
\newcommand{\EtaND}[1]{\eta_{n-1}(#1)\,<\,\ldots\,<\,\eta_{2}(#1)\,<\,\eta_{1}(#1)}

\newcommand{\K}{\mathcal K}
\newcommand{\zdqK}[1]{\kappa_{n,#1}(N|q)}
\newcommand{\zerosinterv}[5]{#1 \,<\, #2 \,<\, \ldots \,<\, #3 \,<\, #4 \,<\, #5}

\newcommand{\zcqH}[1]{{\sf h}_{n,#1}(q)}
\newcommand{\cqH}[2]{{\sf H}_{#1}\left(#2\,|\,q\right)}
\newcommand{\cqHtilde}[2]{\wt{{\sf H}}_{#1}\left(#2\,|\,q\right)}

\newcommand{\TrPhiDo}[7]{\,{}_{3}\phi_{2}\!\!\left(\!\!\!\!\!
\begin{array}{c|c}
	\begin{array}{c}
		\displaystyle{#1},\,\displaystyle{#2},\,\displaystyle{#3} \\
		\displaystyle{#4},\,\displaystyle{#5}
	\end{array}
	&
	\displaystyle{#6};\,\displaystyle{#7}
\end{array}\!\!\!
\right)}

\newcommand{\DoPhiZe}[4]{\,{}_{2}\phi_{0}\!\!\left(\!\!\!\!\!
\begin{array}{c|c}
	\begin{array}{c}
		\displaystyle{#1},\,\displaystyle{#2} \\
		-
	\end{array}
	&
	\displaystyle{#3};\,\displaystyle{#4}
\end{array}\!\!\!
\right)}

\newcommand{\DoPhiUm}[5]{\,{}_{2}\phi_{1}\!\!\left(\!\!\!\!\!
\begin{array}{c|c}
	\begin{array}{c}
		\displaystyle{#1},\,\displaystyle{#2} \\
		\displaystyle{#3}
	\end{array}
	&
	\displaystyle{#4};\,\displaystyle{#5}
\end{array}\!\!\!
\right)}

\newcommand{\DoFUm}[4]{\,{}_{2}F_{1}\!\!\left(\!\!\!\!\!
\begin{array}{c|c}
	\begin{array}{c}
		\displaystyle{#1},\,\displaystyle{#2}\\
		\displaystyle{#3}
	\end{array}
	&
	\displaystyle{#4}
\end{array}\!\!\!
\right)}

\newcommand{\TrFDo}[6]{\,{}_{3}F_{2}\!\!\left(\!\!\!\!\!
\begin{array}{c|c}
	\begin{array}{c}
		\displaystyle{#1},\,\displaystyle{#2},\,\displaystyle{#3}\\
		\displaystyle{#4},\,\displaystyle{#5}
	\end{array}
	&
	\displaystyle{#6}
\end{array}\!\!\!
\right)}

\newcommand{\DoFTr}[6]{\,{}_{2}F_{3}\!\!\left(\!\!\!\!\!
\begin{array}{c|c}
	\begin{array}{c}
		\displaystyle{#1},\,\displaystyle{#2}\\
		\displaystyle{#3},\,\displaystyle{#4},\,\displaystyle{#5}
	\end{array}
	&
	\displaystyle{#6}
\end{array}\!\!\!
\right)}

\newcommand{\recsmall}[3]{
\begin{array}{l}
	\displaystyle{#1}, \qquad \displaystyle{#2},\\
	\displaystyle{#3}
\end{array}
}

\title[Zeros of Symmetric Orthogonal Polynomials]{Monotone Convergence and Bounds for Each Positive Zero of Symmetric Orthogonal Polynomials}
\author[Louren\c{c}o L.\ Peixoto]{Louren\c{c}o L.\ Peixoto\textsuperscript{$\dagger$}}
\thanks{\textsuperscript{$\dagger$}Departamento de Matemática, Instituto Federal de Minas Gerais, 36415-000 Congonhas, MG, Brazil (\href{mailto:lourenco.peixoto@ifmg.edu.br}{\textcolor{emailcolor}{\texttt{lourenco.peixoto@ifmg.edu.br}}})}

\begin{document}

\begin{abstract}
We investigate the monotone convergence of the positive zeros of symmetric orthogonal polynomials and derive individual bounds for these zeros. Our approach relies on a sufficient monotonicity criterion based on the sign and ordering of the logarithmic derivatives of the coefficients in the monic three-term recurrence relation. When the recurrence coefficients have finite positive limits, we construct, for each positive zero, two monotone functions that converge to the corresponding zero of the limiting polynomial, one from below and the other from above, thereby providing lower and upper bounds. We apply our results to Hahn (including Gram as a special case), Krawtchouk, continuous Hahn, Meixner--Pollaczek, Gegenbauer, modified Lommel, Tricomi--Carlitz, continuous $q$-Hermite, Al-Salam--Chihara, $q$-Meixner--Pollaczek, dual $q$-Krawtchouk, and discrete $q$-Hermite I and II polynomials. These applications yield new monotone functions and new bounds for the zeros of these families.
\end{abstract}

\maketitle

\begin{quotation}
	\footnotesize
	\noindent\textbf{Keywords.} Zeros of symmetric orthogonal polynomials, monotonicity of zeros, bounds for zeros, asymptotically monotone functions, Jacobi matrices, Hellmann--Feynman theorem.
	
	\medskip
	
	\noindent\textbf{2020 Mathematics Subject Classification.} 33C45, 42C05.
\end{quotation}

\section{Introduction}\label{sec:intro}
How orthogonal polynomial zeros vary with a parameter  has been a subject of research since the pioneering work of A.~Markov and Stieltjes in the late nineteenth century. A classical result in this area is Markov's theorem~\cite{Markoff1886,Szego1975}, which gives sufficient conditions for the monotonicity\footnote{Throughout this article, the terms monotone,
increasing, and decreasing are used in the strict sense.} of the zeros with respect to a parameter. Since then, various other tools have been developed to investigate these problems and to obtain bounds for zeros. An extension of Markov's result is stated in~\cite[Prob.~5, Ch.~III]{Freud1971} and proved in~\cite[Thm.\ 7.1.1]{Ismail2005classical}. The version of the Hellmann--Feynman theorem in~\cite{IsmailZhang1988}, together with the characterization of zeros as eigenvalues of a matrix~\cite[Ex.~9, p.~80]{Wilf1962}, also yields monotonicity results for the zeros of orthogonal polynomials. Techniques for obtaining bounds for zeros include Sturm comparison methods for differential equations~\cite{Szego1975}, chain sequences, and the \linebreak Perron--Frobenius theorem.

We formulate a sufficient criterion for establishing the monotonicity of the zeros of polynomials $\phi_j(\cdot\,;\tau)$ of degree $j$ that depend on a parameter $\tau$ and satisfy the recurrence relation
\begin{equation}\label{eq:rec}
	\recsmall{\phi_{0}(x;\tau)\,=\,1}{\phi_1(x;\tau)\,=\,x}{\phi_{j+1}(x;\tau)\,=\,x\,\phi_{j}(x;\tau)\,-\,\beta_j(\tau)\,\phi_{j-1}(x;\tau),\qquad j=1,2,\ldots,\NN-1,}
\end{equation}
with
$$
\beta_j(\tau)\,>\,0, \qquad j=1,2,\ldots,\NN-1.
$$
Throughout this article, we assume that the sequence of polynomials is infinite\footnote{By abuse of notation, $\NN=\infty$.} if $\beta_j(\tau)>0$ for $j=1,2,\ldots$. Favard's theorem, also known as the spectral theorem~\cite[\S 1.3]{Simon2011}, ensures the existence of a positive Borel measure $\!\dd\lambda(\cdot\,;\tau)$ on $\R$ with respect to which the polynomials in the sequence $\{\phi_j(\cdot\,;\tau)\}_{j= 0}^\NN$ are orthogonal. Thus, for $m,n\leq\NN$,
$$
\int_\R \phi_m(x;\tau)\phi_n(x;\tau) \dd\lambda(x;\tau)\;=\;h_n(\tau)\delta_{mn},
$$
where $h_n(\tau)>0$ and $\delta_{mn}$ is the Kronecker delta. It is well known~\cite{Szego1975,Chihara1978} that under these conditions an orthogonal polynomial of degree $n$ has $n$ real, simple zeros that are symmetric about the origin. Such a polynomial, uniquely determined up to a nonzero constant factor, is called a symmetric orthogonal polynomial, and its zeros lie inside the convex hull of the support of the measure. Although these conditions do not uniquely determine the measure, one can choose a measure for which the convex hull is symmetric about the origin. Accordingly, let
$$
\zerosinterv{-\xi}{z_{n,n}(\tau)}{z_{n,2}(\tau)}{z_{n,1}(\tau)}{\xi}
$$
be the zeros of $\phi_n(\cdot\,;\tau)$ in decreasing order, where the real interval $[-\xi,\,\xi]$ is the convex hull of the support of $\!\dd\lambda(\cdot\,;\tau)$. These zeros are also the eigenvalues~\cite{Wilf1962} of the Jacobi tridiagonal matrix of order $n$,
\begin{equation}\label{eq:matrizJacobi}
 J_n=J_n(\tau):=\begin{pmatrix}
 0&\sqrt{\beta_1}&&&\\ 
 \sqrt{\beta_1}&0&\sqrt{\beta_2}&&\\
 &\sqrt{\beta_2}&0&\ddots&\\ 
 &&\ddots&\ddots&\sqrt{\beta_{n-1}}\\
 &&&\sqrt{\beta_{n-1}}&0 
 			\end{pmatrix}, \qquad \beta_j:=\beta_j(\tau),\quad j=1,2,\ldots,n-1.
\end{equation}
Let $\T\subset\R$ be the admissible set for the parameter $\tau$ of the sequence $\{\phi_j(\cdot\,;\tau)\}_{j=0}^\NN$, and let $\I$ be the convex hull of $\T$. Let $I$ be an open interval containing $\I$. For each $j=1,2,\ldots,\NN-1$, assume that $\beta_j$ is a differentiable function of $\tau$ on $I$.

\section{Main results}

For notational convenience, let
\begin{equation}\label{eq:eta}
	\eta_j=\eta_j(\tau):=\frac{\partial}{\partial\tau}\log\beta_j(\tau), \quad j=1,2,\ldots,n-1,
\end{equation}
with $\tau\in \I$. 

\begin{theorem}[Criterion for the monotonicity of zeros]\label{teo:teste} Let
$\{\phi_j(\cdot\,,\tau)\}_{j= 0}^\NN$ be a sequence of symmetric orthogonal polynomials satisfying the recurrence relation (\ref{eq:rec}). Fix $n\in\N$ with $n\leq\NN$. For $n\geq 3$, if the sequence
\begin{equation*}
	\left\{\eta_j(\tau) \right\}_{j=1}^{{n-1}}
\end{equation*}
is monotone and nonnegative (nonpositive), then the positive zeros of $\phi_n(\cdot\,;\tau)$ are increasing (decreasing) functions of $\tau\in \T$. For $n=2$, the same conclusion holds if $\eta_1(\tau)$ is positive (negative).
\end{theorem}

We focus on the positive zeros because the negative zeros exhibit the corresponding behavior by symmetry. Fix $\tau^{\star}\in \{\inf \I,\, \sup \I\}$. If, in addition,
\begin{equation}\label{eq:beta:B}
	\displaystyle \lim_{\tau\,\rightarrow\,\tau^{\star}}\beta_j(\tau)\;=\;B_j,\quad \text{with $0<B_j<\infty$},\qquad j=1,2,\ldots,n-1,
\end{equation}
then the zeros $z_{n,k}(\tau)$, $k=1,\ldots,n$, converge to the corresponding zeros
$$
y_{n,n} \,<\, \ldots \,<\, y_{n,2} \,<\, y_{n,1}
$$
of the symmetric polynomial $\varphi_n$ of degree $n$ satisfying the recurrence relation
\begin{equation}\label{eq:rec:varphi}
	\recsmall{\varphi_0(x)\,=\,1}{\varphi_1(x)\,=\,x}{\varphi_{j+1}(x)\,=\,
	x\varphi_j(x) \,-\,
	B_j\,\varphi_{j-1}(x),\qquad j=1,2,\ldots,\MM-1,\qquad \text{where $\MM\geq\NN$},}
\end{equation}
with $B_j>0$, for $j=1,2,\ldots,\MM-1$. To see this, consider the Jacobi tridiagonal matrix of order $n$,
\begin{equation}\label{eq:matrizJacobilim}
 J_n^{[\infty]}\,:=\,\begin{pmatrix}
				 0&\sqrt{B_1}&&&\\ 
				 \sqrt{B_1}&0&\sqrt{B_2}&&\\
				 &\sqrt{B_2}&0&\ddots&\\ 
				 &&\ddots&\ddots&\sqrt{B_{n-1}}\\
				 &&&\sqrt{B_{n-1}}&0 
 				\end{pmatrix}.
 \end{equation}
We have $J_n(\tau)\rightarrow J_n^{[\infty]}$ as $\tau\rightarrow\tau^{\star}$. By Weyl's perturbation theorem~\cite[p.\ 63]{Bhatia1997},
 \begin{equation*}
 	\left|z_{n,k}(\tau) - y_{n,k}\right|\,\leq\,\left\|J_n(\tau)- J_n^{[\infty]}\right\|_2,
 \end{equation*}
where $\|\cdot\|_2$ denotes the norm induced by the Euclidean norm. Consequently,
$$
\lim_{\tau\,\rightarrow\,\tau^{\star}}z_{n,k}(\tau)\;=\;y_{n,k},\qquad k=1,2,\ldots,n.
$$
Without loss of generality, assume $\tau^{\star}=\sup\I$. Our main result is the following.

\begin{theorem}[Bounds for zeros and asymptotically monotone functions]\label{teo:desigualdadestipo1}
Let $\{\phi_j(\cdot\,;\tau)\}_{j= 0}^\NN$ and $\{\varphi_j\}_{j=0}^\MM$ be two sequences of symmetric polynomials satisfying (\ref{eq:rec}) and (\ref{eq:rec:varphi}), respectively. Let $n\in \N$ with $n\leq\NN$. For $n\geq 3$, if the sequence
$$
\{\eta_j(\tau)\}_{j=1}^{n-1}
$$
is increasing (decreasing), then, for each $\kk$, the following inequalities hold (with both inequality signs reversed):
\begin{equation}\label{eq:desZerosEtaCre}
	\frac{y_{n,k}}{S(\tau)} \;\leq\; 
	z_{n,k}(\tau) \;\leq\; 
	\frac{y_{n,k}}{R(\tau)},
\end{equation}
where
\begin{equation}\label{eq:RS}
	R(\tau):=\sqrt{\frac{B_1}{\beta_1(\tau)}} \ee
	S(\tau):=\sqrt{\frac{B_{n-1}}{\beta_{n-1}(\tau)}}.
\end{equation}
Moreover, the functions
\begin{equation}\label{eq:fun:teo}
	R(\tau)\,z_{n,k}(\tau) \ee S(\tau)\,z_{n,k}(\tau)
\end{equation}
are increasing (decreasing) and decreasing (increasing) in $\tau\in \T$, respectively, and converge to $y_{n,k}$, $\kk$.

For $n=2$ and $k=1$, equality holds in both inequalities in (\ref{eq:desZerosEtaCre}), and both functions in (\ref{eq:fun:teo}) are constant and equal to $y_{2,1}$.
\end{theorem}

Theorem~\ref{teo:desigualdadestipo1} refines the results of Theorem~\ref{teo:teste}. Indeed, if each positive zero $z_{n,k}$ increases with $\tau$ toward $y_{n,k}$ and
$$
0\,\leq\,\EtaPC{\tau},
$$
then $\beta_1'(\tau)\geq0$, so $\beta_1$ is nondecreasing in $\tau$. It follows that $R(\tau)\geq 1$. Consequently, the upper bound in~\eqref{eq:desZerosEtaCre} either stays the same or becomes sharper, and the increasing function $R(\tau)z_{n,k}(\tau)$ is at least $z_{n,k}(\tau)$. Analogously, if 
$$
0\,\leq\,\EtaPD{\tau},
$$
then, similarly, $S(\tau)\geq1$, and the bound with $S$ in~\eqref{eq:desZerosEtaCre} either stays the same or becomes sharper, while the increasing function $S(\tau)z_{n,k}(\tau)$ is at least $z_{n,k}(\tau)$. Likewise, if $\{\eta_j(\tau)\}_{j=1}^{n-1}$ is nonpositive.

Ismail~\cite[Thm.\ 4]{Ismail1987} proves the monotonicity of all positive zeros of symmetric polynomials $\psi_j(\cdot\,;\tau)$ of degree $j$ whose recurrence is written as $\psi_{j+1}(x)=a_j(\tau)x\psi_j(x)-\psi_{j-1}(x)$, with $a_j$ monotone in $\tau$. A more recent study~\cite{JordaanWangZhou2014} investigates the monotonicity of the zeros of symmetric orthogonal polynomials using the orthogonality measure $\!\dd\lambda(\cdot\,;\tau)$. 

Although some of the results obtained in this work recover already known properties, most of them are new contributions, particularly through the inequalities~\eqref{eq:desZerosEtaCre} and also through the asymptotically monotone functions~\eqref{eq:fun:teo}. The applications cover cases of the Hahn (including the special case of Gram), Krawtchouk, continuous Hahn, Meixner--Pollaczek, Gegenbauer, modified Lommel, Tricomi--Carlitz, continuous $q$-Hermite, Al-Salam--Chihara, $q$-Meixner--Pollaczek, dual $q$-Krawtchouk, and discrete $q$-Hermite I and II families of polynomials. To the best of our knowledge, except for the Gram~\cite{AreaEtAl2014}, symmetric Krawtchouk~\cite{AreaEtAl2015}, and Gegenbauer~\cite{Szego1975,ElbertLaforgia1990,AreaDimitrovGodoyRonveaux2004,ElbertSiafarikas1999} cases, the bounds available in the literature for the zeros of the polynomials considered, when they exist, are restricted to the extreme zeros. Moreover, the bounds in~\cite{AreaEtAl2014,AreaEtAl2015} are refined by those obtained in this work, and a new lower bound for each positive zero of the Gegenbauer polynomials is presented. An analogous situation occurs with the asymptotically monotone functions. We also prove a conjecture posed in~\cite{AreaEtAl2015}.

The remainder of the paper is organized as follows. Section~\ref{sec:basic} gathers the preliminary results needed to prove the theorems, whose proofs are given in Section~\ref{sec:provas}. In Section~\ref{sec:aplicacoes}, we apply our theorems to different families of orthogonal polynomials, obtaining monotone functions and bounds for their zeros. Each polynomial case is accompanied by numerical examples and, where relevant, by comparisons with results known in the literature. Where appropriate, we also comment on other important related results. Final remarks are given in Section~\ref{sec:conclusao}.

\section{Basic tools}\label{sec:basic}

We use the following version of the Hellmann--Feynman theorem~\cite[Thm.~7.3.1]{Ismail2005classical}, adapted to our setting.

\begin{theorem}[Hellmann--Feynman]\label{teo:HellmannF} Let $J_n'$ be the matrix obtained by differentiating the entries of $J_n$ in (\ref{eq:matrizJacobi}) with respect to $\tau\in \I$. Let $\lambda_k:=\lambda_k(\tau)$, $k=1,\ldots,n$, be the distinct eigenvalues of $J_n$, and let $v_k:=v_k(\tau)$ be the corresponding eigenvectors. Then
$$
\frac{\partial \lambda_k}{\partial\tau}=\frac{\tr{v_k}\,J_n'\,v_k}{\tr{v_k}\,v_k},\qquad k=1,\ldots,n.
$$	
\end{theorem}

\begin{lemma}\label{lema:DeltaPosit} For $n\in\N$ with $n\geq3$, let $\{e_j\}_{j=1}^{n-1}$ be a monotone, nonnegative sequence. Then there exists a nonnegative sequence $\{d_j\}_{j=1}^n$ satisfying the recurrence
\begin{equation}\label{eq:defRecDelta}
	d_{j+1}=e_j-d_j, \qquad j=1,\ldots,n-1,
\end{equation}
with $d_n>0$ or $d_1>0$.

For $n=2$, the same conclusion holds if $e_1>0$.
\end{lemma}

\begin{proof}
Let $n\geq 3$. Suppose the sequence $\{e_j\}_{j=1}^{n-1}$ is increasing, so that
\begin{equation}\label{eq:etaCres}
	0\,\leq\,e_1\,<\,\ldots\,<\,e_{n-1}.
\end{equation}
Choose $\varepsilon$ such that $0\leq\varepsilon\leq e_1$ and set $d_1=\varepsilon$. Then $d_2\geq0$. By the recurrence (\ref{eq:defRecDelta}), the terms $d_3,\ldots, d_{n}$ have the form
\begin{equation}\label{eq:deltas}
	d_{j+1}=e_j-e_{j-1}+e_{j-2}-\ldots+(-1)^{j-1}e_1+(-1)^{j}\varepsilon, \qquad j=2,\ldots,n-1.
\end{equation}
The inequalities (\ref{eq:etaCres}) imply $d_j>0$, $j=3,\ldots,n$. In fact, if the alternating sum in $(\ref{eq:deltas})$ contains an even number of terms, it can be grouped as
$$
(e_j-e_{j-1})+(e_{j-2}-e_{j-3})+\ldots+(e_1-\varepsilon)
$$
where every difference is positive except the last, which is nonnegative. If the sum contains an odd number of terms, it can be grouped as
$$
(e_j-e_{j-1})+(e_{j-2}-e_{j-3})+\ldots+(e_2-e_1)+\varepsilon,
$$
where all differences are positive. If $\{e_j\}_{j=1}^{n-1}$ is decreasing, so that
$$
0\,\leq\,e_{n-1}\,<\,\ldots\,<\,e_1.
$$
we choose $0\leq\varepsilon\leq e_{n-1}$ and set $d_n=\varepsilon$. Then $d_{n-1}\geq0$. Grouping the terms of the recurrence (\ref{eq:defRecDelta}) as in the previous case gives $d_j>0$, $j=1,\ldots,n-2$.
 
For $n=2$, choose $\varepsilon$ such that $0<\varepsilon<e_1$ and set $d_1=\varepsilon$. By (\ref{eq:defRecDelta}), $d_2>0$.
\end{proof}
The Lemma~\ref{lema:DeltaPosit} also has a nonpositive version. For $n\geq3$, if $\{e_j\}_{j=1}^{n-1}$
is monotone and nonpositive, apply the lemma to $\{-e_j\}_{j=1}^{n-1}$
and negate the resulting sequence. This yields a nonpositive sequence
$\{d_j\}_{j=1}^{n}$ satisfying \eqref{eq:defRecDelta}, with $d_1<0$
or $d_n<0$. For $n=2$, the same conclusion holds if $e_1<0$.

\begin{lemma}\label{lema:wnNaoNulo} Let $n\in\N$ with $n\geq 2$. If $w=\tr{(w_{1},\,\ldots,\,w_{n})}$ is an eigenvector of the Jacobi matrix $J_n$ in (\ref{eq:matrizJacobi}), then
$$
w_{1}w_{n}\neq0.
$$
\begin{proof}
Let $\ell$ be the eigenvalue associated with $w$. The last row of the matrix equation $J_nw=\ell w$ gives $\sqrt{\beta_{n-1}}w_{n-1}=\ell w_{n}$. If $w_{n}=0$, then $\sqrt{\beta_{n-1}}w_{n-1}=0$. Since $\sqrt{\beta_{n-1}}>0$, this would give $w_{n-1}=0$. If $n\geq 3$, the penultimate equation would be $\sqrt{\beta_{n-2}}w_{n-2}=0$, implying $w_{n-2}=0$ because $\sqrt{\beta_{n-2}}>0$. Repeating the argument with the remaining equations would imply that $w$ is the zero vector, a contradiction. Hence $w_{n}\neq0$. Similarly, $w_{1}\neq 0$ follows by working from the first row of $J_n w=\ell w$ to the last.
\end{proof}
\end{lemma}

\section{Proofs of the theorems}\label{sec:provas}

\subsection{Proof of Theorem \ref{teo:teste}}
\begin{proof}
Fix $n\in \N$ with $n\geq 2$ and assume that $\eta_j(\tau)\geq 0$
for $j=1,\ldots,n-1$ and $\tau\in\I$ (with $\eta_1(\tau)>0$ when $n=2$). By
Lemma~\ref{lema:DeltaPosit}, we can construct a nonnegative sequence
$\{\delta_j\}_{j=1}^{n}$ such that
\begin{equation}\label{eq:seqDelta}
	\delta_{j+1}(\tau):=\eta_j(\tau)-\delta_j(\tau), \qquad j=1,\ldots,n-1,
\end{equation}
for $\tau\in \I$, with $\delta_1(\tau)>0$ or $\delta_n(\tau)>0$. Define the diagonal matrix of order $n$,
$$
D=D(\tau):=\diag(\delta_1(\tau),\ldots,\delta_{n}(\tau)).
$$
Then
\begin{equation}\label{eq:Jder}
	J_n'=\frac12(DJ_n+J_nD).
\end{equation}
Indeed, since the diagonal of $J_n$ is zero, both sides of the identity have zero diagonals. At positions $(j,\,j+1)$, we have
$$
\left[\frac12(DJ_n+J_nD)\right]_{(j,\,j+1)} \,=\,
\frac{\delta_j+\delta_{j+1}}{2}\sqrt{\beta_j} \,=\,
\frac{\eta_j}{2}\sqrt{\beta_j} \,=\,
\frac{\partial}{\partial\tau}\sqrt{\beta_j}.
$$
Both sides are symmetric matrices, so (\ref{eq:Jder}) holds. Now let $v_k=\tr{(v_{k,1},\,\ldots,\,v_{k,n})}$ be the normalized eigenvector of $J_n$, with $\tr{v_k}v_k=1$, associated with the eigenvalue $\lambda_k$. Theorem~\ref{teo:HellmannF} gives
\begin{equation}\label{eq:HellmannF}
	\lambda_k'\,=\,\tr{v_k}\,J_n'\,v_k, \qquad k=1,\ldots,n,
\end{equation}
where $\lambda_k':=\frac{\partial\lambda_k}{\partial \tau}$. Thus, by (\ref{eq:Jder}),
\begin{eqnarray*}
	\lambda_k'&=&\frac12 \,\tr{v_k}\,(DJ_n\,+\,J_nD)\,v_k,\\
	&=&\frac12\,\left[\tr{v_k}D\,(J_nv_k)\,+\,(\tr{v_k}J_n)\,Dv_k\right],\\
	&=&\frac12\left[\tr{v_k}\,D\,(\lambda_kv_k)\,+\,(\lambda_k\tr{v_k})\,Dv_k\right].
\end{eqnarray*}
We therefore arrive at the following remarkable identities:
\begin{equation}\label{eq:lamDer}
	\lambda_k'(\tau)\;=\;\lambda_k(\tau)\,\sum_{j=1}^n\delta_j(\tau)\,\left[v_{k,j}(\tau)\right]^2, \qquad k=1,\ldots,n.
\end{equation}
We have $\delta_j(\tau)\geq 0$, $j=1,\ldots,n$, with $\delta_1(\tau)>0$ or $\delta_n(\tau)>0$. By Lemma~\ref{lema:wnNaoNulo} we know that $v_{k,1}(\tau)v_{k,n}(\tau)\neq 0$. Consequently, the sum in (\ref{eq:lamDer}) is positive. Thus, for every nonzero eigenvalue, $\lambda_k'$ and $\lambda_k$ have the same sign for all $\tau$ in $\I$. The zero eigenvalue, when present, remains constant as $\tau$ varies. Hence $\lambda_k$ is an increasing (respectively, decreasing) function of $\tau\in \I$ when $\lambda_k$ is positive (respectively, negative).

If $\eta_j(\tau)\leq 0$ for $j=1,\ldots,n-1$ and $\tau\in\I$
(with $\eta_1(\tau)<0$ when $n=2$), the nonpositive version of
Lemma~\ref{lema:DeltaPosit} gives $\delta_j(\tau)\leq 0$ for
$j=1,\ldots,n$, with $\delta_1(\tau)<0$ or $\delta_n(\tau)<0$.
The sum in \eqref{eq:lamDer} is then negative. Hence the positive
eigenvalues decrease and the negative eigenvalues increase as
$\tau$ varies in $\I$.
\end{proof}

Since $J_n'$ is indefinite, the Hellmann--Feynman formula  (\ref{eq:HellmannF}) alone does not establish the monotonicity of $\lambda_k$. The anticommutator factorization (\ref{eq:Jder}) therefore plays a central role in the proof of Theorem~\ref{teo:teste}. The sign and ordering of their logarithmic
derivatives $\eta_j$ allow Lemma~\ref{lema:DeltaPosit} to construct the diagonal matrix $D$ with the endpoint positivity that gives a strict derivative sign in~\eqref{eq:lamDer}. Nonnegativity of $D$ together with $\delta_1>0$ or $\delta_n>0$ suffices for the conclusions of the preceding theorem. We state the theorem in its current form for ease of application. 

\begin{remark}
	In Ismail's recurrence \cite[Thm.~4]{Ismail1987} , $\beta_j=(a_j a_{j-1})^{-1}$, so $\delta_j=-a_{j-1}'/a_{j-1}$ satisfies~\eqref{eq:seqDelta}, and~\eqref{eq:lamDer} becomes
Ismail's formula~(2.12). The practical advantage of Theorem~\ref{teo:teste} is
that one can check the criterion directly from the $\beta_j$, without
first finding monotone factors $a_j$.
\end{remark}

\subsection{Proof of Theorem \ref{teo:desigualdadestipo1}}
\begin{proof}
Consider the polynomials
	\begin{equation}\label{eq:phiTilR}
		\obar{\phi}_j(x;\tau):=[R(\tau)]^j\,\phi_j(x/R(\tau);\tau),\qquad j=0,\ldots,\NN.
	\end{equation}
By (\ref{eq:rec}), the recurrence relation for $\left\{\obar{\phi}_j\right\}_{j= 0}^\NN$ is
	$$
	\recsmall{\obar{\phi}_{0}(x;\tau)=1}{\obar{\phi}_1(x;\tau)=x}{\obar{\phi}_{j+1}(x;\tau)\,=\,x\,\obar{\phi}_j(x;\tau)\,-\,\frac{B_1\beta_j(\tau)}{\beta_1(\tau)}\,\,\obar{\phi}_{j-1}(x;\tau),\qquad j=1,\ldots,\NN-1.}
	$$
For $n\geq 3$, let
	$$
	\obar{\eta}_j(\tau):=\frac{\partial}{\partial\tau}\log\left[\frac{B_1\beta_j(\tau)}{\beta_1(\tau)} \right]=\eta_j(\tau)-\eta_1(\tau),\qquad j=1,\ldots,n-1.
	$$
By hypothesis,
\begin{equation}\label{eq:etapos}
	\eta_1(\tau)\,<\,\eta_2(\tau)\,<\,\ldots\,<\,\eta_{n-1}(\tau).
\end{equation}
Thus,
	\begin{equation*}
	0\,=\,\obar{\eta}_1(\tau)\,<\,\obar{\eta}_2(\tau)\,<\,\ldots\,<\,\obar{\eta}_{n-1}(\tau).
\end{equation*}
By Theorem~\ref{teo:teste}, the positive zeros of $\obar{\phi}_n$ are increasing functions of $\tau\in \T$. Moreover,
	 $$
	 \lim_{\tau\,\rightarrow\,\sup\I}\frac{B_1\beta_j(\tau)}{\beta_1(\tau)}=B_j.
	 $$
Thus, for each $\kk$, the functions $R(\tau)z_{n,k}(\tau)$ are increasing in $\tau$ on $\T$ and converge to $y_{n,k}$. Similarly, for the polynomials
	\begin{equation*}
		\widehat \phi_j(x;\tau):=[S(\tau)]^j\,\phi_j(x/S(\tau);\tau),\qquad j=0,\ldots,\NN
	\end{equation*}
	and
	$$
	\widehat\eta_j(\tau):=\frac{\partial}{\partial\tau}\log\left[\frac{B_{n-1}\beta_j(\tau)}{\beta_{n-1}(\tau)} \right]=\eta_j(\tau)-\eta_{n-1}(\tau),\qquad j=1,\ldots,n-1,
	$$
we obtain
	\begin{equation*}
	\widehat\eta_{1}(\tau)\,<\,\widehat\eta_2(\tau)\,<\,\ldots\,<\,\widehat\eta_{n-1}(\tau)\,=\,0.
\end{equation*}
Thus, for each $\kk$, Theorem~\ref{teo:teste} shows that $S(\tau)z_{n,k}(\tau)$ are decreasing functions of $\tau$ on $\I$ and converge to $y_{n,k}$.
	 
Now suppose $n=2$. Then $R(\tau)=S(\tau)$ and
	 $$
	 \obar{\phi}_2(x;\tau)=\widehat\phi_2(x;\tau)=x^2-B_1.
	 $$
Hence $\obar{\phi}_2(x;\tau)=\varphi_2(x)$. The two polynomials therefore have the same zeros, so the functions $R(\tau)\,z_{2,1}(\tau)$ and $S(\tau)\,z_{2,1}(\tau)$ are constant and equal to $y_{2,1}$. Equality also holds in both inequalities in (\ref{eq:desZerosEtaCre}).
\end{proof}

\section{Applications}\label{sec:aplicacoes}

In each of the following subsections, we apply our results to a family of symmetric polynomials. The results are generally motivated by a known limit relation between two polynomial families as the parameter $\tau$ varies. Each subsection includes numerical examples. To our knowledge, most of the results are new. Where possible, we compare them with the strongest results available in the literature.

\subsection{Gram}
The monic Gram\footnote{It is also known as the discrete Chebyshev polynomial, up to rescaling and a constant factor.} polynomial $G_n(\cdot\,;N)$ of degree $n<N$, with $N\in \N$, is defined by the hypergeometric function
\begin{equation*}
	G_n(x;N)\,=\,\frac{2^n(1-N)_n}{N^n\binom{2n}{n}}\TrFDo{-n}{n+1}{(1-N-Nx)/2}{1}{1-N}{1},
\end{equation*}
where the Pochhammer symbol $(x)_n$ denotes the rising factorial $(x)_n:=x(x+1)\ldots(x+n-1), n\geq 1$, and $(x)_0:=1$. The orthogonality measure for the Gram polynomials is supported on the discrete set $\{-1+(2j-1)/N;\; j=1,2,\ldots,N\}$. The results are motivated by the well-known limit
\begin{equation}\label{eq:lim:gram:leg}
	\lim_{N\rightarrow\infty}G_n(x;N)=P_n(x),
\end{equation}
where $P_n$ is the monic Legendre polynomial~\cite[Eq.~(2.8.6)]{Szego1975}. Write the zeros of $G_n(\cdot\,;N)$ and $P_n$ in decreasing order as
\begin{equation}\label{eq:int:zero:Gram}
	\zerosinterv{-1+1/N}{g_{n,n}(N)}{g_{n,2}(N)}{g_{n,1}(N)}{1-1/N}
\end{equation}
and
\begin{equation}\label{eq:int:zero:Leg}
	\zerosinterv{-1}{x_{n,n}}{x_{n,2}}{x_{n,1}}{1},
\end{equation}
respectively.

\begin{theorem}[Monotonicity of Gram zeros]\label{teo:gram} Let $n,N\in\N$ with $n\geq 2$. The positive zeros of $G_n(\cdot\,;N)$ increase with $N$ and converge to the corresponding Legendre zeros. Thus, for each $\kk$ and $N>n$,
$$
g_{n,k}(N)\,<\,g_{n,k}(N+1)\,<\,x_{n,k},\qquad g_{n,k}(N)\nearrow x_{n,k}\quad\text{as $N\rightarrow\infty$.}
$$
\end{theorem}
\begin{proof}
The Gram polynomials satisfy the recurrence relation
\begin{equation}\label{eq:rec:gram}
\recsmall{G_{0}(x;N)=1}{G_{1}(x;N)=x}
{
G_{j+1}(x;N) \;=\;
x\,G_{j}(x;N) \,-\, 
\frac{j^2}{4j^2-1}\left(1-\frac{j^2}{N^2}\right)G_{j-1}(x;N),\qquad j=1,\ldots,N-2,
}
\end{equation}
see~\cite{AreaEtAl2015}. It follows that
\begin{equation}\label{eq:betaGram}
	\beta_j(N)=\frac{j^2}{4j^2-1}\left(1-\frac{j^2}{N^2}\right).
\end{equation}
Observe that
\begin{equation}\label{eq:etaGram}
	\eta_j(N)=\derlogbeta{N} =\frac{2j^2}{N(N^2-j^2)}
\end{equation}
is positive and increasing for $j=1,2,\ldots,n-1<N$. By (\ref{eq:lim:gram:leg}), $g_{n,k}(N)\rightarrow x_{n,k}$ as $N$ increases. The result now follows from Theorem~\ref{teo:teste} with $\tau=N$.
\end{proof}

\begin{figure}[ht]
\centering

\begin{minipage}[c]{0.49\textwidth}
    \centering
    \includegraphics[width=\textwidth]{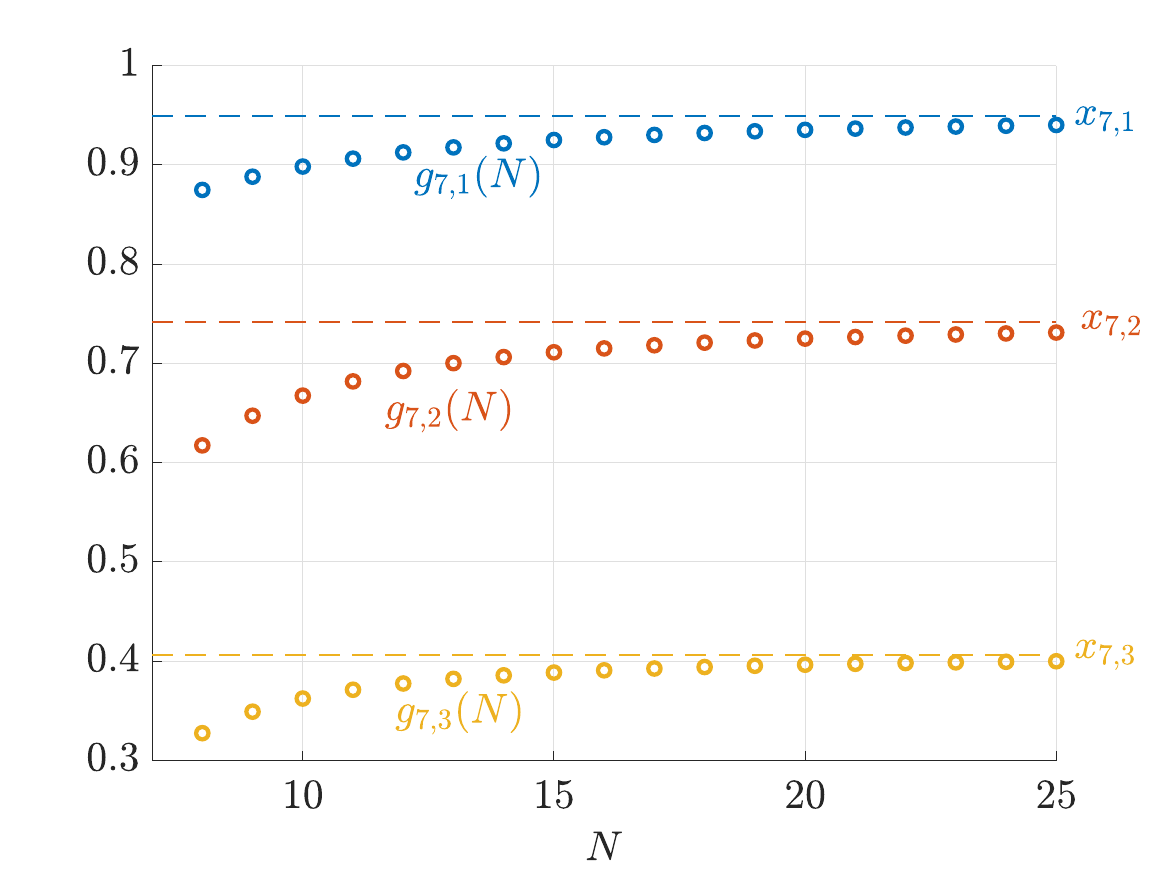}
\end{minipage}
\hfill
\begin{minipage}[c]{0.5\textwidth}
    \centering
    \begin{tabular}{c|ccc}
        $N$ & $g_{7,1}(N)$ & $g_{7,2}(N)$ & $g_{7,3}(N)$ \\
        \hline
10  &  0.8983  &  0.6675  & 0.3623\\
20  &  0.9353  &  0.7250  & 0.3964\\
30  &  0.9429  &  0.7343  & 0.4017\\
40  &  0.9456  &  0.7375  & 0.4036\\
50  &  0.9468  &  0.7390  & 0.4044\\
60  &  0.9475  &  0.7398  & 0.4048\\
70  &  0.9480  &  0.7402  & 0.4051\\
\hline
$\infty$ & \textbf{0.9491} & \textbf{0.7415} & \textbf{0.4058} \\
    \end{tabular}
    \label{tab:valores}
\end{minipage}
\caption{Monotone increase of the positive zeros of the Gram
polynomial of degree $7$ to the corresponding Legendre zeros.
The plot illustrates the convergence, while the table gives the
numerical values for $N=10,20,\ldots,70$ and the limiting values
$x_{7,k}$, $k=1,2,3$.}
\label{fig:ConvGramLeg}
\end{figure}

Figure~\ref{fig:ConvGramLeg} gives a numerical example illustrating Theorem~\ref{teo:gram}. % convgram2leg(7,[8:26), xlim([7 25])

\begin{theorem}[Bounds for Gram zeros]\label{teo:desGram} Let $n, N\in \N$ with $2\leq n<N$. Then, for each $\kk$, the following inequalities hold:
\begin{equation}\label{eq:desZeroGram}
	\sqrt{1-\frac{(n-1)^2}{N^2}}\,x_{n,k}\,\leq\,g_{n,k}(N)\,\leq\,\sqrt{1-\frac{1}{N^2}} \,x_{n,k},
\end{equation}	
with equality attained at $n=2$. Moreover, for $n\geq 3$, the functions
\begin{equation}\label{eq:funGram}
	\frac{N}{\sqrt{N^2-1}}\,g_{n,k}(N)\ee \frac{N}{\sqrt{N^2-(n-1)^2}}\,g_{n,k}(N),
\end{equation}
are increasing and decreasing in $N$, respectively, and both converge to $x_{n,k}$, $\kk$. For $n=2$ and $k=1$, both functions are constant and equal to $x_{2,1}$.
\end{theorem}
\begin{proof}
By (\ref{eq:betaGram}),
	$$
	\lim_{N\rightarrow\infty}\beta_j(N)=j^2/(4j^2-1)=B_j,\qquad \jn,
	$$
where $B_j$ is the recurrence coefficient for the monic Legendre polynomials~\cite[Eq.\ (9.8.65)]{KLS2010}, as expected. For $n\geq 3$, (\ref{eq:etaGram}) already gives
	$$
	\EtaPC{N}.
	$$
The result then follows from Theorem~\ref{teo:desigualdadestipo1}, using
	\begin{equation*}
		R(N)=\frac{N}{\sqrt{N^2-1}} \ee S(N)=\frac{N}{\sqrt{N^2-(n-1)^2}}.
	\end{equation*}	
\end{proof}

Area, Dimitrov, Godoy, and Paschoa~\cite[Thm.~2.1]{AreaEtAl2014} establish the following sharp bounds for each $\kk$ with $2\leq n<N$:
\begin{equation}\label{eq:desDimitar}
	\sqrt{x_{n,k}^2-\frac{n^2\bar{\zeta}}{N^2}} \,\leq\,
	g_{n,k}(N) \,\leq\,
	\sqrt{x_{n,k}^2+\frac{n^2\bar{\xi}_n}{N^2}},
\end{equation}
where $\bar{\zeta}=\frac{12+7\sqrt{3}}{24}\approx 1.00518$ and $\bar{\xi}_n=\left\{\begin{array}{ll}
		\!\!\frac{-7945+\sqrt{74267554}}{41580}\;\approx\; 0.0161824, & \text{$n$ even}\\
		\!\!\frac{-489951+8\sqrt{4255370889}}{2207205}\;\approx\; 0.0144593, & \text{$n$ odd}
\end{array}\right..
$
The bounds in Theorem~\ref{teo:desGram} sharpen those in \eqref{eq:desDimitar}, which, to our knowledge, are the best available in the literature. Indeed, for each $k=1,\ldots,\lfloor n/2\rfloor$,
$$
\sqrt{x_{n,k}^2-\frac{n^2\bar{\zeta}}{N^2}}\,\,<\,\,\sqrt{x_{n,k}^2-\frac{(n-1)^2\,x_{n,k}^2}{N^2}}\,=\,\sqrt{1-\frac{(n-1)^2}{N^2}}\,x_{n,k},
$$
which shows that the lower bounds in Theorem~\ref{teo:desGram} are sharper. The upper bound in Theorem~\ref{teo:desGram} is also sharper. Moreover, Theorem~\ref{teo:gram} shows that the parameter $\bar{\xi}_n$ in (\ref{eq:desDimitar}) can be replaced by zero. Table~\ref{tab:desZeroGram} compares the bounds in Theorem~\ref{teo:desGram} with those in (\ref{eq:desDimitar}).

\begin{center}
	\begin{tabular}{c|c|c|c|c|c}
	$k$ & low.\ (\ref{eq:desDimitar}) & low.\ (\ref{eq:desZeroGram}) & $g_{15,k}(100)$ & upp.\ (\ref{eq:desZeroGram}) & upp.\ (\ref{eq:desDimitar})\\
	\hline
1 & 0.97648 & 0.97826 & \textbf{0.98549} & 0.98794 & 0.98816 \\ 
2 & 0.92513 & 0.92804 & \textbf{0.93374} & 0.93723 & 0.93745 \\ 
3 & 0.83477 & 0.83985 & \textbf{0.84488} & 0.84816 & 0.84840 \\ 
4 & 0.70864 & 0.71728 & \textbf{0.72155} & 0.72438 & 0.72464 \\ 
5 & 0.55081 & 0.56535 & \textbf{0.56870} & 0.57094 & 0.57126 \\ 
6 & 0.36433 & 0.39027 & \textbf{0.39258} & 0.39413 & 0.39456 \\ 
7 & 0.13365 & 0.19921 & \textbf{0.20039} & 0.20118 & 0.20200 \\
\end{tabular}
\captionof{table}{Positive Gram zeros for $n=15$ and $N=100$, with the lower and upper bounds from (\ref{eq:desDimitar}) and (\ref{eq:desZeroGram}).}
    \label{tab:desZeroGram}
\end{center}

\begin{center}
	\begin{figure}[h]
		\includegraphics[scale=.4]{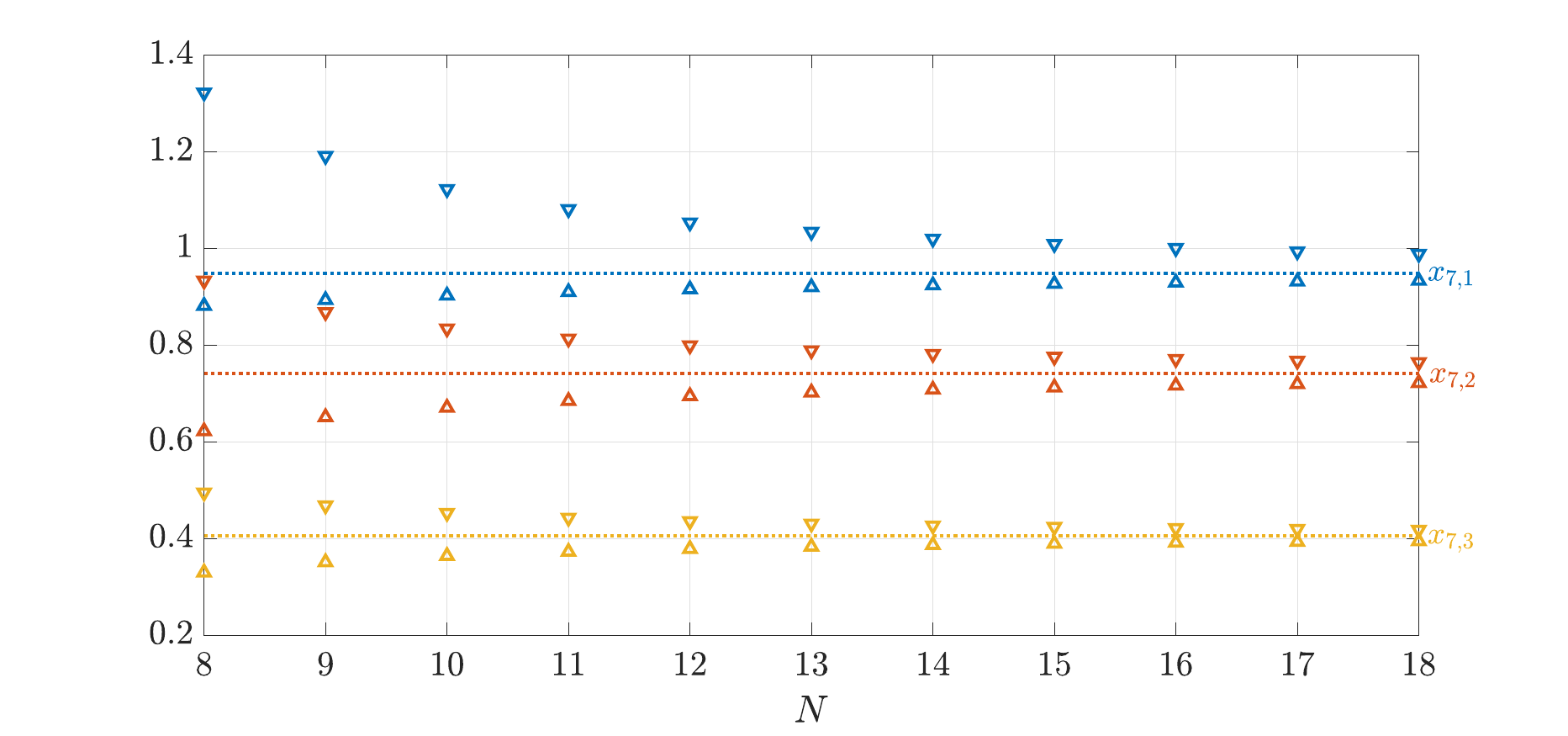}
\caption{Functions in (\ref{eq:funGram}) for $n=7$ and $k=1,2,3$, converging asymptotically to the corresponding positive Legendre zero $x_{n,k}$ on the interval $8\leq N\leq 18$.}
		\label{fig:GramFun}
	\end{figure}
\end{center}

Figure~\ref{fig:GramFun} illustrates the monotonicity of the functions\footnote{Upward-pointing and downward-pointing triangles represent increasing and decreasing functions, respectively, both of which converge asymptotically to the corresponding zero of the Legendre polynomial. We use this convention in all plots.} in Theorem~\ref{teo:desGram}.

\subsection{Hahn} The Hahn polynomial of degree $n\leq N$, with $N\in \N$, is defined by
\begin{equation*}
	Q_n(x;\alpha,\beta,N)\,=\,\TrFDo{-n}{n+\alpha+\beta+1}{-x}{\alpha+1}{-N}{1}.
\end{equation*}
For $\alpha>-1$ and $\beta>-1$, these polynomials are orthogonal with respect to a discrete measure supported on $\{0,1\ldots,N\}$. When $\alpha=\beta$, their zeros are symmetric about $N/2$. The Gram polynomial $G_n(\cdot\,;N)$ is a special case of the Hahn polynomial:
$$
G_n(x;N)=\frac{2^n(1-N)_n}{N^n\binom{2n}{n}}Q_n((N-1+Nx)/2;0,0,N-1).
$$ 
Let $\lambda>-\frac12$ with $\lambda\neq0$, and let
$$
\zerosinterv{0}{q_{n,n}^{(\lambda)}(N)}{q_{n,2}^{(\lambda)}(N)}{q_{n,1}^{(\lambda)}(N)}{N}
$$
be the zeros of $Q_n\left(\cdot\,;\lambda-\frac12,\,\lambda-\frac12,\,N\right)$ in decreasing order. Consider the Gegenbauer polynomial (the ultraspherical case of the Jacobi polynomial) of degree $n$ defined by
\begin{equation*}
	C_n^{(\lambda)}(x)=\frac{(2\lambda)_n}{n!}\DoFUm{-n}{n+2\lambda}{\lambda+\frac12}{\frac{1-x}{2}}.
\end{equation*}
Let
$$
\zerosinterv{-1}{x_{n,n}^{(\lambda)}}{x_{n,2}^{(\lambda)}}{x_{n,1}^{(\lambda)}}{1}
$$
be the zeros of $C_n^{(\lambda)}$ in decreasing order. The results in this subsection are motivated by the limit relation~\cite[Eq.\ (9.5.14)]{KLS2010}
$$
\lim_{N\,\rightarrow\,\infty} Q_{n}\left(\frac{N(1+x)}{2};\,\lambda-\frac12,\,\lambda-\frac12,\,N\right)\;=\;(-1)^n\frac{C_n^{(\lambda)}(x)}{C_n^{(\lambda)}(1)}.
$$

\begin{theorem}[Bounds for Hahn zeros $(\alpha=\beta=\lambda-1/2)$]\label{teo:desHahn}
Let $n,\,N\in \N$ with $2\leq n\leq N$, $\lambda>-\frac12$, and $\lambda\neq0$. Then, for each $\kk$, the following inequalities hold:
	\begin{equation}\label{eq:desZeroHahn}
		\frac{\sqrt{(N-n+2)(N+n+2\lambda-1)}}{2}\,x_{n,k}^{(\lambda)}+\frac{N}{2} \,\;\leq\;\, 
		q_{n,k}^{(\lambda)}(N) \,\;\leq\;\, 
		\frac{\sqrt{N(N+2\lambda+1)}}{2}\,x_{n,k}^{(\lambda)}+\frac{N}{2},
	\end{equation}
with equality attained at $n=2$. Moreover, for $n\geq 3$, the functions
	\begin{equation}\label{eq:funHahn}
		\frac{2\,q_{n,k}^{(\lambda)}(N)\,-\,N}{\sqrt{N(N+2\lambda+1)}} \ee
		\frac{2\,q_{n,k}^{(\lambda)}(N)\,-\,N}{\sqrt{(N-n+2)(N+n+2\lambda-1)}}
	\end{equation}
are increasing and decreasing in $N$, respectively, and converge to $x_{n,k}^{(\lambda)}$, $\kk$. For $n=2$ and $k=1$, both functions are constant and equal to $x_{2,1}^{(\lambda)}$.
\end{theorem}
\begin{proof}
Let the symmetric polynomial of degree $n\leq N$ be
$$
\wt Q_{n}(x;\lambda,N):=Q_n\left(\frac{N+\sqrt{D}\,x}{2};\,\,\lambda-\frac12,\,\,\lambda-\frac12,\,\,N\right),
$$
where $D:=N(N+2\lambda+1)$. Using the recurrence relation for $\{Q_j\}_{j=0}^{N}$ in~\cite[Eq.\ (9.5.3)]{KLS2010} and simplifying, we obtain
$$
\recsmall{\wt Q_{0}(x;\lambda,N)=1}{\wt Q_{1}(x;\lambda,N)=-\frac{\sqrt{D}}{N}x}{\wt Q_{j+1}(x;\lambda,N)=-\frac{\sqrt{D}}{2A_j}\,x\,\wt Q_{j}(x;\lambda,N)\,-\,\frac{C_j}{A_j}\,\wt Q_{j-1}(x;\lambda,N),\qquad j=1,2,\ldots,N-1,}
$$
where $A_j=\frac{(N-j)(j+2\lambda)}{4j+4\lambda}$ and $C_j=\frac{(j+2\lambda+N)j}{4j+4\lambda}$.
The corresponding monic recurrence coefficient is
$$
\beta_j(N)=\frac{(N-j+1)(j-1+2\lambda)(j+2\lambda+N)j}{4(j-1+\lambda)(j+\lambda)(N+2\lambda+1)N}
$$
with the property that
$$
\lim_{N\rightarrow\infty}\beta_j(N)=\frac{(j-1+2\lambda)j}{4(j-1+\lambda)(j+\lambda)}=B_j,
$$
where $B_j$ is the recurrence coefficient for the monic Gegenbauer polynomials~\cite[Eq.\ (9.8.2)]{KLS2010}. For $\jn$, we have
$$
\eta_j(N)=\derlogbeta{N} =\frac{(2N+2\lambda+1)(j+2\lambda)(j-1)}{N(j+2\lambda+N)(N-j+1)(N+2\lambda+1)}.
$$
Hence
$$
\frac{\partial}{\partial j}\eta_j(N)=\frac{(2j+2\lambda-1)(2N+2\lambda+1)}{(N-j+1)^2(j+2\lambda+N)^2}.
$$
The preceding fraction is positive for every real $j$ in the interval $1\leq
j\leq n-1<N$. Thus, for $n\geq 3$,
$$
\EtaPC{N}.
$$
We apply Theorem~\ref{teo:desigualdadestipo1} with $\tau=N$,
$$
R(N)=1,\qquad\qquad
S(N)=\frac{\sqrt{D}}{\sqrt{(N-n+2)(N+n+2\lambda-1)}}
$$
and $y_{n,k}$ denoting the $k$th zero of $C_n^{(\lambda)}$. We then express the zeros of $\wt Q_n(\cdot\,;\lambda,N)$ in terms of those of $Q_n\left(\cdot\,;\lambda-\frac12,\lambda-\frac12,N\right)$.
\end{proof}

\begin{figure}[ht]
\centering

\begin{minipage}[c]{0.56\textwidth}
    \centering
    {\footnotesize
    \begin{tabular}{c|c|c|c|c|c}
	$k$ & low.\ \eqref{des:joostie} & low.\ (\ref{eq:desZeroHahn}) & $q_{16,k}^{(1/5)}(100)$ & upp.\ (\ref{eq:desZeroHahn}) & upp.\ (\ref{des:DimitarHahn}) \\
	\hline
1  & 98.7736   & 99.4602 & \textbf{99.8919} & 99.9946 & 99.9958 \\ 
2 & -- & 97.4179 & \textbf{97.7379} & 97.9302 & -- \\ 
3 & -- & 93.5989 & \textbf{93.8847} & 94.0700 & --\\ 
4 & -- & 88.1456 & \textbf{88.3938} & 88.5577 & --\\ 
5 & -- & 81.2622 & \textbf{81.4650} & 81.6000 & --\\ 
6 & -- & 73.2069 & \textbf{73.3572} & 73.4576 & --\\ 
7 & -- & 64.2815 & \textbf{64.3740} & 64.4358 & --\\ 
8 & -- & 54.8207 & \textbf{54.8519} & 54.8728 & --\\  
\end{tabular}
}
\label{tab:Hahn}
    \end{minipage}
\begin{minipage}[c]{0.43\textwidth}
    \centering
    \includegraphics[width=\textwidth]{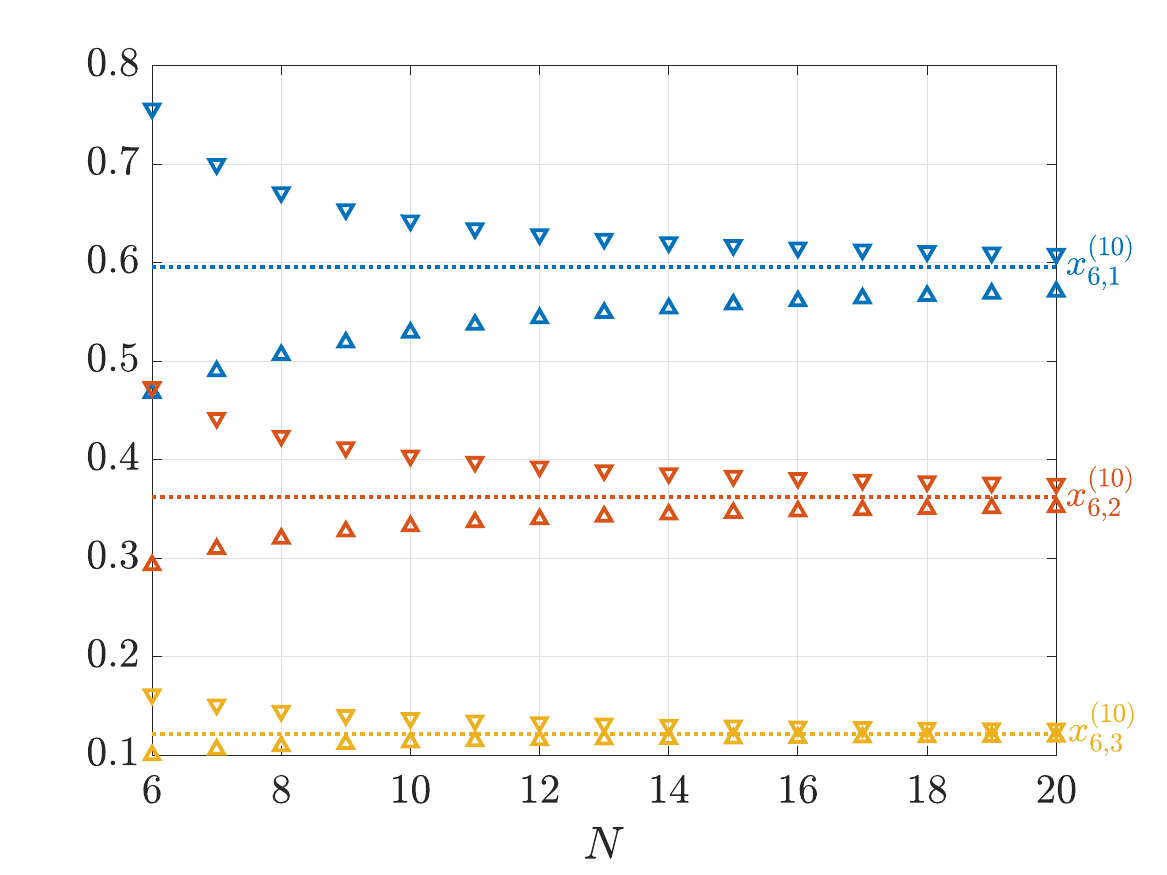}
\end{minipage}
\caption{Left: upper bound (\ref{des:DimitarHahn}) and lower bound \eqref{des:joostie} for the largest Hahn zero, together with the bounds in (\ref{eq:desZeroHahn}) for each zero to the right of $N/2$ with $n=16$, $\lambda=1/5$, and $N=100$. Right: monotone functions in (\ref{eq:funHahn}) approaching the positive Gegenbauer zeros for $n=6$ and $\lambda=10$ on $6\leq N\leq 20$.}
\label{fig:Hahn}
\end{figure}

Area, Dimitrov, Godoy, and Paschoa \cite[Thm.~6.1]{AreaEtAl2013} give bounds for the extreme Hahn zeros with $\alpha,\,\beta>-1$. In the ultraspherical case ($\alpha=\beta=\lambda-1/2$), these bounds are symmetric about $N/2$, and the upper bound for the largest zero is
\begin{equation}\label{des:DimitarHahn}
	q_{n,1}^{(\lambda)}(N)\,\,\leq\,\,
	\frac{2N+2\lambda+1}{4}\,x_{n,1}^{(\lambda)}+\frac{N}{2}.
\end{equation}
Since the geometric mean of $N$ and $N+2\lambda+1$ is less than their arithmetic mean, the upper bound in (\ref{eq:desZeroHahn}) is sharper. Jooste, Njionou Sadjang, and Koepf~\cite{JoosteNjionouSadjangKoepf2017} give lower bounds for the extreme zeros, which are also symmetric about $N/2$ in the ultraspherical case. For the largest zero, they obtain
\begin{equation}\label{des:joostie}
	B_n^{(\lambda-1/2,\,\lambda+7/2)} \;<\;
	q_{n,1}^{(\lambda)}(N),
\end{equation}
where $B_n^{(\lambda-1/2,\,\lambda+7/2)}$ is given in~\cite[Eq.\ (2.6)]{JoosteNjionouSadjangKoepf2017}. The table in Figure~\ref{fig:Hahn} illustrates the sharpness of our bounds.

Levit~\cite{Levit1967} established several separation theorems for Hahn zeros in $[0,N]$ for different degrees and values of $\alpha$, $\beta$, and $N$, and showed that the zeros increase with $N$. The works in~\cite{AreaEtAl2013,JoosteNjionouSadjangKoepf2017} extends beyond the ultraspherical case $\alpha=\beta$. However, when $\alpha=\beta$, our results give lower and upper bounds for each zero. We also obtain increasing or decreasing functions for each zero.

\subsection{Krawtchouk} For $N\in \N$, the Krawtchouk polynomial of degree $n\leq N$ is defined by
\begin{equation*}
	K_n(x;p,N)=\DoFUm{-n}{-x}{-N}{\frac{1}{p}}, \qquad 0<p<1.
\end{equation*}
The orthogonality measure for the Krawtchouk polynomial is supported on the discrete set $\{0,1,\ldots,N\}$. When $p=1/2$, the zeros are symmetric about $N/2$. Let the symmetric Krawtchouk polynomial of degree $n\leq N=2M$ be defined by
$$
\widetilde{K}_n(x;M):=\frac{(-2M)_n}{(2\sqrt{M})^n}\,K_n(M+\sqrt{M}x;\,1/2,\,2M)
$$
with zeros denoted by
$$
\zerosinterv{-\sqrt{M}}{\tilde{k}_{n,n}(M)}{\tilde{k}_{n,2}(M)}{\tilde{k}_{n,1}(M)}{\sqrt{M}}.
$$
The next theorem is motivated by the limit~\cite[Eq.\ (9.11.15)]{KLS2010}
\begin{equation}\label{eq:limKRAW-HER}
	\lim_{M\rightarrow\infty}\widetilde{K}_{n}(x;M)=\frac{H_n(x)}{2^n},
\end{equation}
where $H_n$ is the Hermite polynomial~\cite[Eq.\ (9.15.1)]{KLS2010} of degree $n$ with zeros denoted by
$$
\zerosinterv{-\infty}{h_{n,n}}{h_{n,2}}{h_{n,1}}{\infty}.
$$
\begin{theorem}[Bounds for symmetric Krawtchouk zeros]\label{teo:desKrawsim} Let $n,\, 2M\in\N$ with $2\leq n\leq 2M$. Then, for each $\kk$, the following inequalities hold:
\begin{equation}\label{eq:desZeroKrawSim}
	\sqrt{1-\frac{n-2}{2M}}\,h_{n,k} \;\leq\; 
	\tilde{k}_{n,k}(M) \;\leq\;
	h_{n,k},
\end{equation}
with equality attained at $n=2$. Moreover, for $n\geq 3$, the functions
\begin{equation}\label{eq:funKrawsim}
	\tilde{k}_{n,k}(M)\ee\sqrt{\frac{2M}{2M-n+2}}\,\tilde{k}_{n,k}(M)
\end{equation}
are increasing and decreasing in $M$, respectively, and converge to $h_{n,k}$, $\kk$. For $n=2$, both functions are constant and equal to $h_{2,1}$.
\end{theorem}
\begin{proof}
The recurrence relation for the Krawtchouk polynomials~\cite[Eq.\ (9.11.3)]{KLS2010} yields the monic recurrence
\begin{equation}\label{eq:krawrec}
\recsmall{\widetilde{K}_{0}(x;M)=1}{\widetilde{K}_1(x;M)=x}
{
\widetilde{K}_{j+1}(x;M) \,=\, 
x\widetilde{K}_j(x;M) \,-\, 
\frac{j(2M-j+1)}{4M}\widetilde{K}_{j-1}(x;M), \qquad j=1,2,\ldots,2M-1.}
\end{equation}
Thus,
$$
\beta_j(M)=\frac{j(2M-j+1)}{4M}
$$
with
$$
\lim_{M\rightarrow\infty}\beta_j(M)=\frac{j}{2}=:B_j^{[H_n]},
$$
where $B_j^{[H_n]}$ is the recurrence coefficient for the monic Hermite polynomials~\cite[Eq.\ (9.15.4)]{KLS2010}. For $\jn$, we have
$$
\eta_j(M)=\derlogbeta{M}=\frac{j-1}{M(2M-j+1)}.
$$
For $3\leq n\leq 2M$, the ordering $\EtaPC{M}$ follows. We now apply Theorem~\ref{teo:desigualdadestipo1} with $\tau=M$,
\begin{equation*}
	R(M)=1,\qquad\qquad
	S(M)=\sqrt{\frac{2M}{2M-n+2}}
\end{equation*}
and $y_{n,k}$ denoting the $k$th zero of $H_n$.
\end{proof}
Area, Dimitrov, Godoy, and Paschoa~\cite[Conj.\ 1]{AreaEtAl2015} conjectured that, for each $\kk$,
\begin{equation}\label{eq:conjDim}
	\sqrt{h_{n,k}^2-\frac{n^2}{M}} \;\leq\; 
	\tilde{k}_{n,k}(M) \;\leq\; 
	h_{n,k}.
\end{equation}
The inequalities (\ref{eq:desZeroKrawSim}) in Theorem~\ref{teo:desKrawsim} prove this conjecture. Indeed, the upper bounds in (\ref{eq:conjDim}) and (\ref{eq:desZeroKrawSim}) coincide. For the lower bounds, note that $h_{n,k}^2<2n+1$; see~\cite[Eq.\ (6.32.3)]{Szego1975}. Thus
$$
(n-2)h_{n,k}^2\,<\,(n-2)(2n+1)\,=\,2n^2-3n-2\,<\,2n^2.
$$
It follows that
$$
\frac{n-2}{2M}\,h_{n,k}^2\,<\,\frac{n^2}{M},
$$
or, equivalently,
$$
\sqrt{h_{n,k}^2-\frac{n^2}{M}}\,<\,\sqrt{h_{n,k}^2-\frac{n-2}{2M}\,h_{n,k}^2},
$$
which shows that the lower bound in (\ref{eq:desZeroKrawSim}) is higher than the corresponding bound in (\ref{eq:conjDim}). The bounds in Theorem~\ref{teo:desKrawsim} also sharpen those in~\cite[Thm.~1]{AreaEtAl2015}.

Now let
$$
\zerosinterv{0}{k_{n,n}}{k_{n,2}}{k_{n,1}}{N}
$$
be the zeros of $K_n(\cdot\,;1/2,N)$ in decreasing order.

\begin{corollary}[Bounds for Krawtchouk zeros $(p=1/2)$]\label{cor:desZeroKraw}
Let $n,\, N\in\N$ with $2\leq n\leq N$. Then, for each $\kk$, the following inequalities hold:
\begin{equation}\label{eq:desZeroKraw}
	\sqrt{\frac12(N-n+2)}\,h_{n,k}\,+\,\frac{N}{2} \;\;\leq\;\; 
	k_{n,k}(N) \;\;\leq\;\; 
	\sqrt{\frac{N}{2}}\,h_{n,k}\,+\,\frac{N}{2},
\end{equation}
with equality attained at $n=2$. Moreover, for $n\geq 3$, the functions
\begin{equation}\label{eq:funKraw}
	\sqrt{\frac{2}{N}} \left(k_{n,k}(N)-\frac{N}{2}\right)\ee\sqrt{\frac{2}{N-n+2}}\left(k_{n,k}(N)-\frac{N}{2}\right)
\end{equation}
are increasing and decreasing in $N$, respectively, and converge to $h_{n,k}$. For $n=2$, both are constant and equal to $h_{2,1}$.
\end{corollary}
\begin{proof}
Apply Theorem~\ref{teo:desKrawsim} and observe that $\displaystyle \tilde{k}_{n,k}(N/2)=\frac{k_{n,k}(N)-N/2}{\sqrt{N/2}}$.
\end{proof}

\begin{figure}[ht]
\centering
\begin{minipage}[c]{0.48\textwidth}
    \centering
   \begin{tabular}{c|c|c|c}
	$k$ &  low.\ (\ref{eq:desZeroKraw}) & $k_{13,k}(100)$ & upp.\ (\ref{eq:desZeroKraw})  \\
	\hline
1 & 77.3593 & \textbf{77.6545} & 79.0008 \\ 
2 & 71.6576 & \textbf{72.1379} & 72.9570 \\ 
3 & 66.8087 & \textbf{67.3063} & 67.8172 \\ 
4 & 62.3618 & \textbf{62.7906} & 63.1034 \\ 
5 & 58.1388 & \textbf{58.4485} & 58.6271 \\ 
6 & 54.0409 & \textbf{54.2025} & 54.2834 \\ 
\end{tabular}        \label{tab:Kraw}
\end{minipage}
\begin{minipage}[c]{0.51\textwidth}
    \centering
    \includegraphics[width=\textwidth]{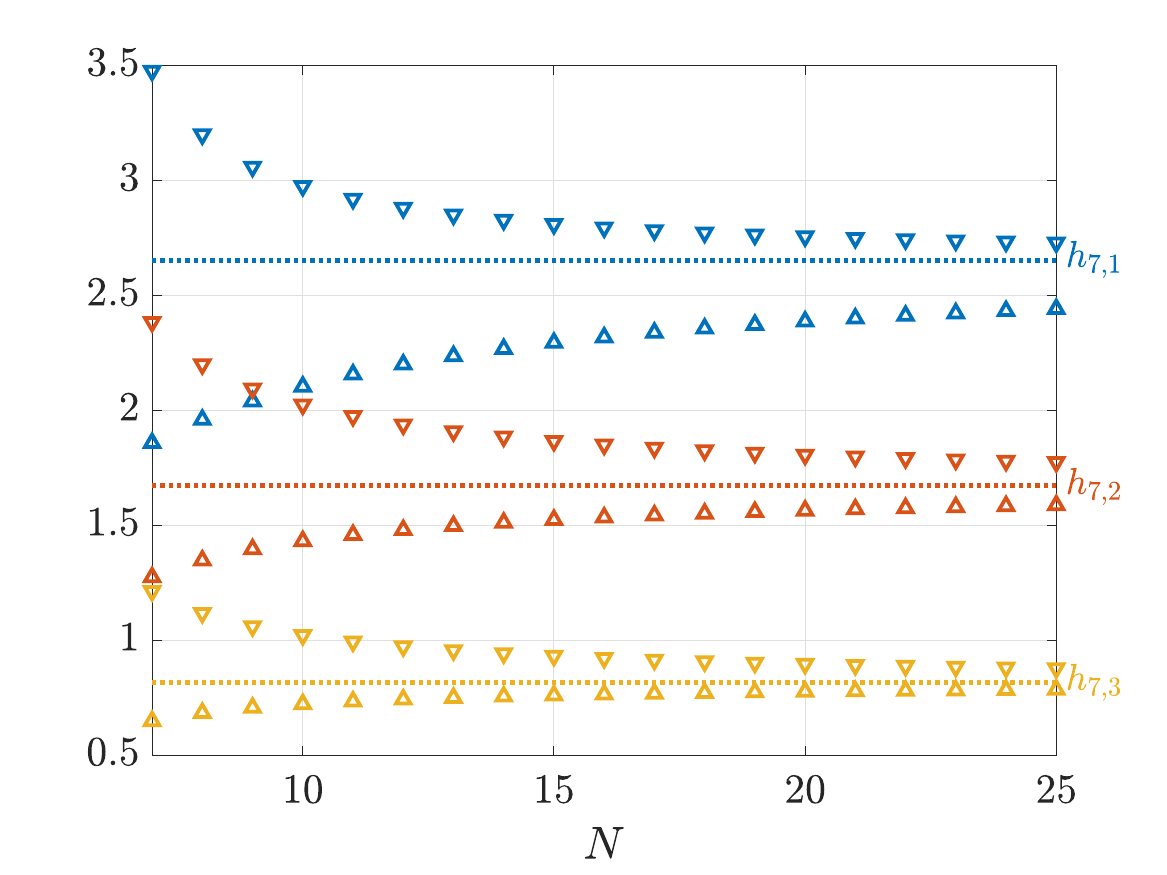}
   \end{minipage}
\caption{Left: lower and upper bounds from Corollary~\ref{cor:desZeroKraw} for each zero to the right of $N/2$ of the Krawtchouk polynomial ($p=1/2$) with $n=13$ and $N=100$. Right: monotone functions in (\ref{eq:funKraw}) approaching the positive Hermite zeros for $n=7$ on $7\leq N\leq 25$.}
\label{fig:Kraw}
\end{figure}

On the interval $0<p<1$, Chihara and Stanton~\cite{CHIHARA199043} establish the monotonicity of the Krawtchouk zeros with respect to $N$. On the same interval, Area \textit{et al.\ }\cite[Thm.~5.1]{AreaEtAl2013} give bounds for the extreme zeros and monotone functions that, to our knowledge, are the best available in the literature. The bounds in Corollary~\ref{cor:desZeroKraw} for the extreme zero agree with those in~\cite{AreaEtAl2013} with $p=1/2$, and the monotone functions in (\ref{eq:funKraw}) agree up to constant factors. However our results apply to each Krawtchouk zero when $p=1/2$. Figure~\ref{fig:Kraw} illustrates Corollary~\ref{cor:desZeroKraw}.

\subsection{Continuous Hahn} Let the continuous Hahn polynomial of degree $n\geq 0$ be defined by
\begin{equation*}
	p_n(x;a,b,c,d)\,=\,i^n\frac{(a+c)_n(a+d)_n}{n!}\TrFDo{-n}{n+a+b+c+d-1}{a+ix}{a+c}{a+d}{1}.
\end{equation*}
If Re$(a,b,c,d)>0$, $c=\bar{a}$, and $d=\bar{b}$, the continuous Hahn polynomials are orthogonal with respect to a measure supported on the real line. In particular, the polynomial is symmetric when $d=a$ and $c=b$. For $\alpha>-1$ and $t>0$, consider
$$
a:=a(\alpha,t)=\frac12(\alpha+1-it).
$$
Let
$$
-\infty\,<\,c_{n,n}^{(\alpha)}(t)\,<\,\ldots<c_{n,2}^{(\alpha)}(t)\,<\,c_{n,1}^{(\alpha)}(t)\,<\,\infty
$$
be the zeros of $p_n(\cdot\,;a,\bar a,\bar a, a)$ in decreasing order.
\begin{theorem}[Monotonicity of symmetric continuous Hahn zeros]\label{teo:zerocHahn} Let $n\in \N$ with $n\geq2$ and $a=\frac12(\alpha+1-it)$ with $\alpha>-1$. The positive zeros of $p_n(\cdot\,;a,\bar a,\bar a, a)$ increase with $t>0$. Thus, for each $\kk$ and $0<t_1<t_2$,
$$
c_{n,k}^{(\alpha)}(t_1)\,<\,c_{n,k}^{(\alpha)}(t_2).
$$
\end{theorem}
\begin{proof}
The monic recurrence relation for the symmetric continuous Hahn polynomials~\cite[Eq.\ (9.4.4)]{KLS2010} has coefficients
	$$
	\beta_1(t)=\frac{(1+\alpha)^2+t^2}{4(3+2\alpha)}
	$$
and, for $j\geq 2$,
	$$
	\beta_j(t)=\frac{j[(j+\alpha)^2+t^2](j+2\alpha)}{16\alpha^2+32\alpha j+16j^2-4}.
	$$
Hence
	$$
	\eta_j(t)=\derlog{t}\beta_j(t)=\frac{2t}{(j+\alpha)^2+t^2}, \quad \jn.
	$$
Thus, for $n\geq2$,
	$$
	0\,<\,\EtaPD{t}.
	$$
The result follows from Theorem~\ref{teo:teste} with $\tau=t$.
\end{proof}

The following results are motivated by the limit

\begin{equation}\label{eq:limcHahn-GEGE}
	\lim_{t\rightarrow\infty}\frac{1}{t^n}\,p_n(xt/2;a,\bar a,\bar a, a) \;=\; 
	\frac{(\alpha+1)_n}{(2\alpha+1)_n}C_n^{(\alpha+\frac12)}(x),\quad-1<\alpha\neq-1/2 ,
\end{equation}
see~\cite[Eq.\ (9.4.15)]{KLS2010}.

\begin{theorem}[Bounds for symmetric continuous Hahn zeros]\label{teo:descHahn} Let $n\in\N$ with $n\geq 2$, $\alpha>-1$, and $t>0$. Then, for each $\kk$, the following inequalities hold:
\begin{equation}\label{eq:desZerocHahn}
	\frac{\sqrt{t^2+(\alpha+1)^2}}{2}\, x_{n,k}^{(\alpha+1/2)}
	\;\;\leq\;\;
	c_{n,k}^{(\alpha)}(t)
	\;\;\leq\;\;
	\frac{\sqrt{t^2+(\alpha+n-1)^2}}{2}\,x_{n,k}^{(\alpha+1/2)},
\end{equation}
with equality attained at $n=2$. Moreover, for $n\geq3$, the functions
\begin{equation}\label{eq:funcHahn}
	\frac{2}{\sqrt{t^2+(\alpha+n-1)^2}}\,c_{n,k}^{(\alpha)}(t)
	\ee
	\frac{2}{\sqrt{t^2+(\alpha+1)^2}}\,c_{n,k}^{(\alpha)}(t)
\end{equation}
are increasing and decreasing in $t$, respectively, and converge to $x_{n,k}^{(\alpha+1/2)}$, $\kk$. For $n=2$, both functions are constant and equal to $x_{2,1}^{(\alpha+1/2)}$. When $\alpha=-1/2$, replace $x_{n,k}^{(0)}$ by the Chebyshev zero of the second kind $\cos (k\pi/(n+1))$.
\end{theorem}
\begin{proof}
Let the symmetric polynomial be
\begin{equation}\label{eq:HahnSim}
	\wt p_n(x;t,\alpha):=p_n(xt/2;a,\bar a,\bar a, a).
\end{equation}
Using~\cite[Eq.\ (9.4.3)]{KLS2010} and simplifying, we obtain the recurrence relation
$$
\recsmall{\widetilde{p}_{0}(x;t,\alpha)=1}{\widetilde{p}_1(x;t,\alpha)=(\alpha+1)t\,x}{\widetilde{p}_{j+1}(x;t,\alpha)=\gamma_j\,x\, \widetilde{p}_j(x;t,\alpha)\,-\,\sigma_{j}\,\widetilde{p}_{j-1}(x;t,\alpha),\qquad j=1,2,\ldots,}
$$
where
\begin{equation*}
	\displaystyle\gamma_j=\frac{(2j+2\alpha+1)(j+\alpha+1)t}{(j+2\alpha+1)(j+1)} \ee
	\displaystyle\sigma_j=\frac{[(j+\alpha)^2+t^2](j+\alpha)(j+\alpha+1)}{(j+2\alpha+1)(j+1)}.
\end{equation*}
Thus, the corresponding monic recurrence coefficient is
$$
\beta_j(t)=\frac{[(\alpha+j)^2+t^2](j+2\alpha)j}{t^2(2j+2\alpha-1)(2j+2\alpha+1)}.
$$
Note that
$$
\lim_{t\rightarrow\infty}\beta_j(t)=\frac{(j+2\alpha)j}{(2j+2\alpha+1)(2j-1+2\alpha)}=B_j,
$$
where $B_j$ is the recurrence coefficient for the monic Gegenbauer polynomials when $\alpha\neq-1/2$ with $\lambda=\alpha+1/2$. When $\alpha=-1/2$, $B_j$ is the recurrence coefficient for the monic Chebyshev polynomials of the first kind. We have
$$
\eta_j(t)=\derlogbeta{t} =-\frac{2(j+\alpha)^2}{t[(\alpha+j)^2+t^2]}
$$
and
$$
\frac{\partial}{\partial j}\eta_j(t)=-\frac{4(j+\alpha)t}{[(\alpha+j)^2+t^2]^2}.
$$
The preceding fraction is negative for every real $j$ in the interval $1\leq j\leq n-1$. Thus, for $n\geq 3$,
$$
\EtaND{t}.
$$
We apply Theorem~\ref{teo:desigualdadestipo1} with $\tau=t$,
$$
R(t)=\frac{t}{\sqrt{t^2+(\alpha+1)^2}}, \qquad\qquad
S(t)=\frac{t}{\sqrt{t^2+(n-1+\alpha)^2}}
$$
and $y_{n,k}$ denoting the $k$th zero of $C_n^{(\alpha+1/2)}$. We then express the zeros of $\wt p_n(\cdot\,;t,\alpha)$ in terms of those of $ p_n(\cdot\,;a,\bar a,\bar a,a)$.
\end{proof}

\begin{figure}[ht]
\centering

\begin{minipage}[c]{0.55\textwidth}
    \centering
    {\footnotesize
    \begin{tabular}{c|c|c|c|c|c}
        $k$ & low.\ \eqref{eq:joostieContHahn}  & low.\ (\ref{eq:desZerocHahn})  & $c_{13,k}^{(2)}(100)$ & upp.\ (\ref{eq:desZerocHahn}) &  upp.\ (\ref{eq:CaoLiLin})\\
        \hline
1 & 46.9136 & 47.2876 & \textbf{47.5011} & 47.7273 & 50.0017\\ 
2 & -- & 42.7886 & \textbf{42.9552} & 43.1865  & -\\ 
3 & -- & 36.5427 & \textbf{36.6791} & 36.8824 & -\\ 
4 & -- & 28.8018 & \textbf{28.9075} & 29.0696 & -\\ 
5 & -- & 19.8822 & \textbf{19.9546} & 20.0671 & -\\ 
6 & -- & 10.1488 & \textbf{10.1856} & 10.2432 & -
    \end{tabular}
    }
        \label{tab:cHahn}
\end{minipage}
\begin{minipage}[c]{0.44\textwidth}
    \centering
    \includegraphics[width=\textwidth]{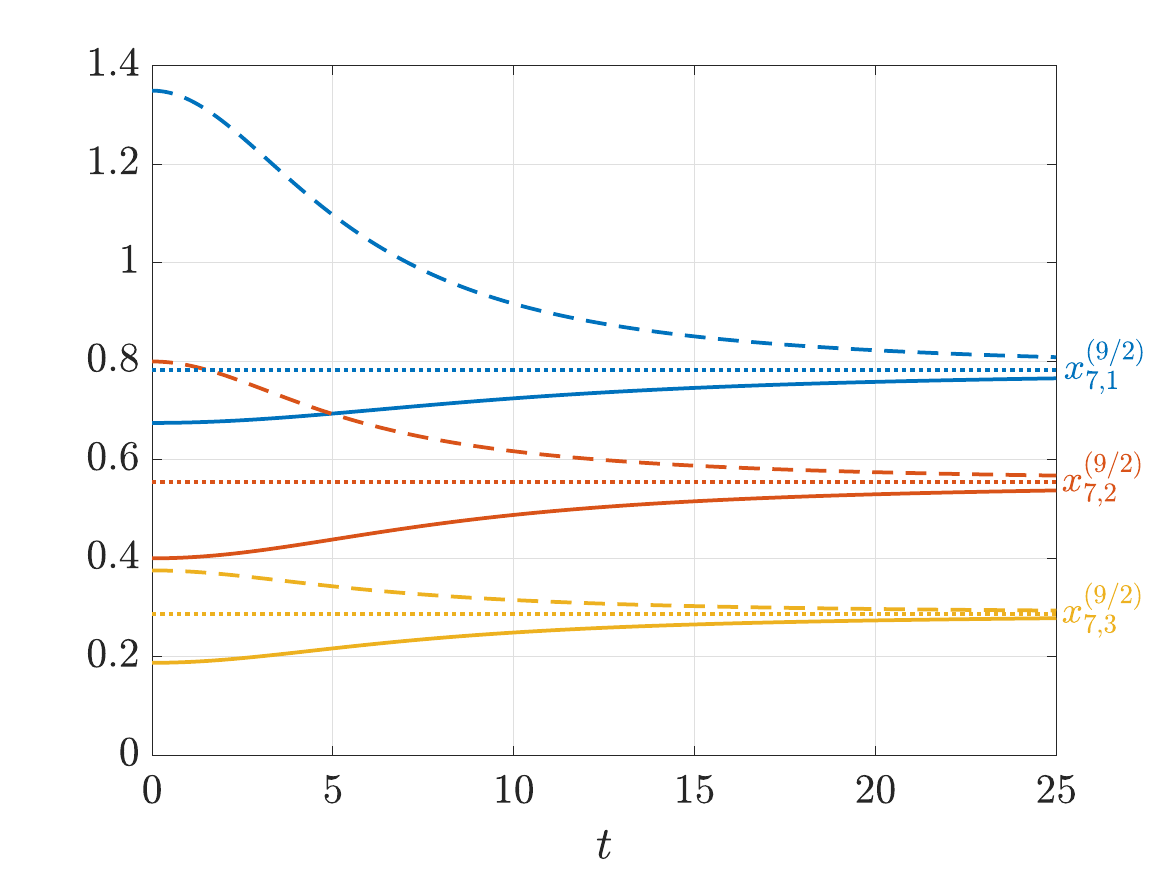}
\end{minipage}
\caption{Left: lower bound \eqref{eq:joostieContHahn} and upper bound (\ref{eq:CaoLiLin}) for the largest zero, together with the bounds in (\ref{eq:desZerocHahn}) for each positive continuous Hahn zero with $n=13$, $\alpha=2$, and $t=100$. Right: monotone functions in (\ref{eq:funcHahn}) approaching the positive Gegenbauer zeros for $n=7$ and $\alpha=4$ on $0<t\leq 25$.}
\label{fig:cHahn}
\end{figure}

Using a result of Ismail and Li~\cite{IsmailLi1992}, Cao, Li, and Lin~\cite{CaoLiLin2019} obtain the following upper bound for the largest zero of $p_n(\cdot\,;a,\bar a,\bar a,a)$:
\begin{equation}\label{eq:CaoLiLin}
	c_{n,1}^{(\alpha)}(t)<
\max_{1\le k\le n-1}
\sqrt{
\frac{k(k+2\alpha)\bigl[(k+\alpha)^2+t^2\bigr]}
{(2k+2\alpha-1)(2k+2\alpha+1)}
}.
\end{equation}
The authors of~\cite{JoosteNjionouSadjangKoepf2017} give inner bounds for the extreme continuous Hahn zeros, the sharpest of which is
\begin{equation}\label{eq:joostieContHahn}
	\frac{t(n-1)(n+2\alpha+2)}
{2[(n+\alpha+1)^2-n]}\,<\,
c_{n,1}^{(\alpha)}(t).
\end{equation}
The table in Figure~\ref{fig:cHahn} compares the results and illustrates how the bounds obtained here can be sharper.

The authors of~\cite{CaoLiLin2019} also give asymptotic approximations for the continuous Hahn zeros. Jooste and Jordaan~\cite{JoosteJordaan2026} establish interlacing results for zeros of $p_n(\cdot\,;a+1,b,c+1,d)$, $p_{n+1}(\cdot\,;a,b,c,d)$, and $p_{n}(\cdot\,;a,b,c,d)$.

\subsection{Meixner--Pollaczek}\label{subsec:meixpol-her} Let the Meixner--Pollaczek polynomial of degree $n\geq0$ be defined by
$$
P_n^{(\lambda)}(x;\phi)\,=\,\frac{(2\lambda)_n}{n!}e^{in\phi}\DoFUm{-n}{\lambda+ix}{2\lambda}{1-e^{-2i\phi}}.
$$
When $\lambda>0$ and $0<\phi<\pi$, these polynomials are orthogonal with respect to a measure supported on the real line. For $\phi=\pi/2$, they are the symmetric Meixner--Pollaczek polynomials. Let
$$
-\infty\,<\,p_{n,n}^{(\lambda)}\,<\,\ldots<p_{n,2}^{(\lambda)}\,<\,p_{n,1}^{(\lambda)}<\infty
$$
be the zeros of $P_n^{(\lambda)}(\cdot\,;\pi/2)$ in decreasing order. Theorem~\ref{teo:teste} can be used to show that the positive zeros of the symmetric Meixner--Pollaczek polynomials increase with $\lambda>0$. We omit the proof because Jordaan, Wang, and Zhou~\cite[Thm. 3.2]{JordaanWangZhou2014} already established this result.

\begin{theorem}[Bounds for symmetric Meixner--Pollaczek zeros]\label{teo:desMP}
Let $n\in\N$ with $n\geq2$ and $\lambda>0$. Then, for each $\kk$, the following inequalities hold:
\begin{equation}\label{eq:desZeroMP}
	\sqrt{\lambda}\,\,h_{n,k} \;\;\leq\;\; 
	p_{n,k}^{(\lambda)} \;\;\leq\;\;
	\sqrt{\frac{n}{2}-1+\lambda}\,\,h_{n,k},
\end{equation}
with equality attained at $n=2$. Moreover, for $n\geq 3$, the functions
\begin{equation}\label{eq:funMP}
	\frac{p_{n,k}^{(\lambda)}}{\sqrt{\frac{n}{2}-1+\lambda}}
	\ee
	\frac{p_{n,k}^{(\lambda)}}{\sqrt{\lambda}}
\end{equation}
are increasing and decreasing in $\lambda$, respectively, and converge to $h_{n,k}$, $\kk$. For $n=2$, both functions are constant and equal to $h_{2,1}$.
\end{theorem}
\begin{proof}
Consider the symmetric polynomials
\begin{equation}\label{eq:polMeixPol}
	\wt {P}_n^{(\lambda)}(x):=P_{n}^{(\lambda)}(x\sqrt{\lambda};\pi/2), \qquad n=0,1,\ldots.
\end{equation}
The definition in (\ref{eq:polMeixPol}) is motivated by the limit
\begin{equation}\label{eq:limMEIXPOL-HER}
	\lim_{\lambda\rightarrow\infty}\frac{\widetilde{P}_n^{(\lambda)}(x)}{\lambda^{n/2}}=\frac{H_n(x)}{n!},
\end{equation}
see~\cite[Eq.\ (9.7.15)]{KLS2010}. Using~\cite[Eq.\ (9.7.3)]{KLS2010}, we obtain the recurrence for $\widetilde{P}_n^{(\lambda)}$,
$$
\recsmall{\widetilde{P}_0^{(\lambda)}(x)=1}{\widetilde{P}_1^{(\lambda)}(x)=2\sqrt{\lambda}\,x}{\wt {P}_{j+1}^{(\lambda)}(x)\,=
\,\frac{2\sqrt{\lambda}}{j+1}\,x\,\wt {P}_j^{(\lambda)}(x) \,-\,
\frac{j+2\lambda-1}{j+1}\,\wt{P}_{j-1}^{(\lambda)}(x), 
\quad \jinf.}
$$
so the corresponding monic recurrence coefficient is
$$
\beta_j(\lambda)=\frac{j(j+2\lambda-1)}{4\lambda}.
$$
As expected,
$$
\lim_{\lambda\rightarrow\infty}\beta_j(\lambda)=\frac{j}{2}=B_j^{[H_n]}.
$$
We have
$$
\eta_j(\lambda)=\derlogbeta{\lambda}=\frac{1-j}{\lambda(j+2\lambda-1)}, \quad\jn,
$$
with
$$
\frac{\partial}{\partial j}\eta_j(\lambda)=-\frac{2}{(j+2\lambda-1)^2}.
$$
Since the preceding fraction is negative for every real $j$ in the interval $1\leq j\leq n-1$, for $n\geq 3$ we have
$$
\EtaND{\lambda}.
$$
We now apply Theorem~\ref{teo:desigualdadestipo1} with $\tau=\lambda$,
$$
R(\lambda)=1,\qquad\qquad
S(\lambda)=\sqrt{\frac{2\lambda}{n-2+2\lambda}}
$$
and $y_{n,k}$ denoting the $k$th zero of $H_n$. We then express the zeros of $\wt P_n^{(\lambda)}$ in terms of those of $P_n^{(\lambda)}$.
\end{proof}

\begin{figure}[ht]
\centering
\begin{minipage}[c]{0.49\textwidth}
    \centering
    \begin{tabular}{c|c|c|c}
        $k$ & low.\ (\ref{eq:desZeroMP})  & $p_{15,k}^{(40)}$ & upp.\ (\ref{eq:desZeroMP}) \\
        \hline
1 & 28.4604 & \textbf{30.3480} & 30.6858 \\
2 & 23.2108 & \textbf{24.4371} & 25.0257 \\ 
3 & 18.7660 & \textbf{19.5784} & 20.2334 \\ 
4 & 14.7092 & \textbf{15.2416} & 15.8594 \\ 
5 & 10.8782 & \textbf{11.2153} & 11.7288 \\ 
6 & 7.1854 & \textbf{7.3823} & 7.7473 \\ 
7 & 3.5738 & \textbf{3.6642} & 3.8533 \\ 
    \end{tabular}
    \label{tab:MP}
\end{minipage}
\begin{minipage}[c]{0.49\textwidth}
    \centering
    \includegraphics[width=\textwidth]{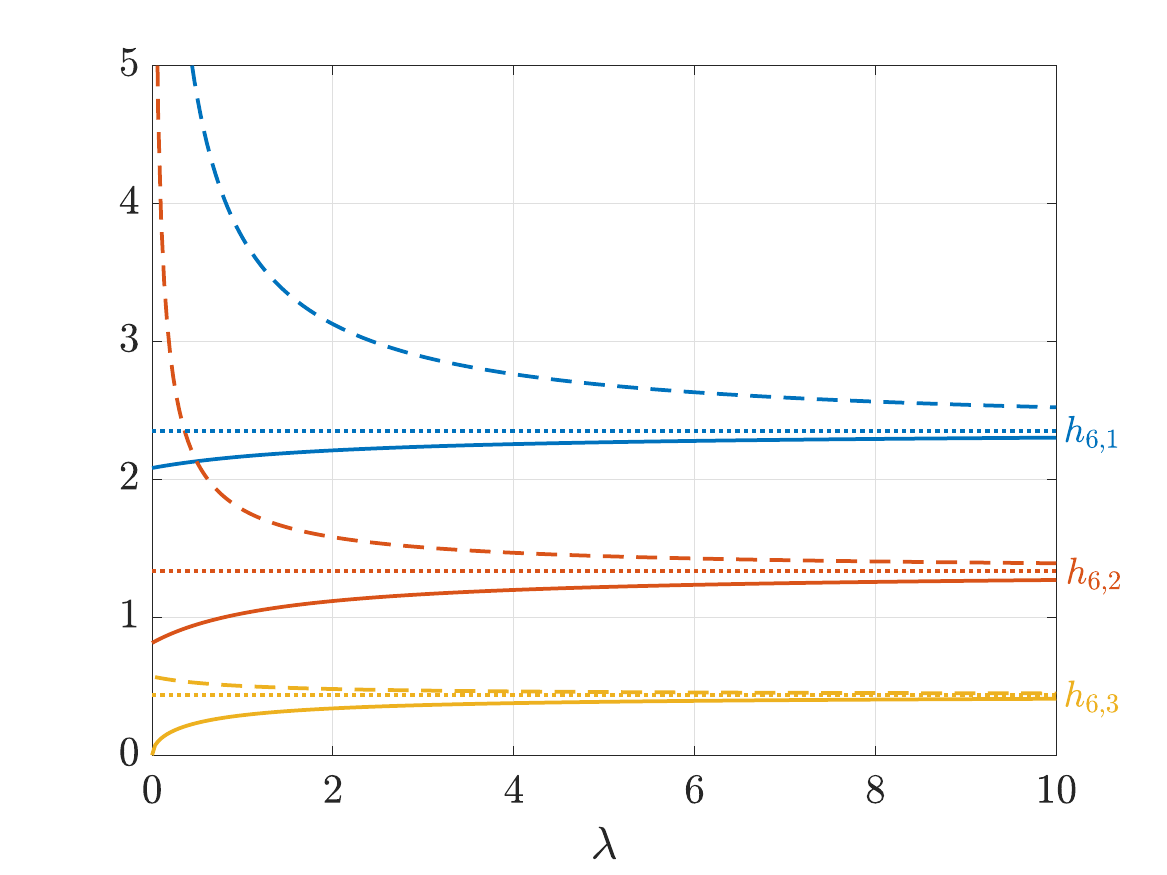}
\end{minipage}
\caption{Left: bounds in (\ref{eq:desZeroMP}) for each positive symmetric Meixner--Pollaczek zero with $n=15$ and $\lambda=40$. Right: monotone functions in (\ref{eq:funMP}) approaching the positive Hermite zeros for $n=6$ on $0<\lambda\leq 10$.}
\label{fig:MP}
\end{figure}

The upper bound for the largest zero $p_{n,1}^{(\lambda)}$ in (\ref{eq:desZeroMP}) coincides with the result of Chen and Ismail~\cite[p.\ 67]{ChenIsmail1997}\footnote{There is a typographical error: $X_{n,1}^2$ should be replaced by $X_{n,1}$.} and is sharper than the bound in~\cite[Thm. 7]{IsmailLi1992}. Figure~\ref{fig:MP} illustrates Theorem~\ref{teo:desMP} numerically.

Jooste and Jordaan~\cite{JoosteJordaan2025} recently obtained lower (respectively, upper) bounds for the largest (respectively, smallest) Meixner--Pollaczek zero for $\phi\neq\pi/2$. In~\cite{JoosteJordaan2026}, the same authors establish interlacing results for zeros of $P_n^{(\lambda)}(\cdot\,;\pi/2)$, $P_{n-1}^{(\lambda)}(\cdot\,;\pi/2)$, $P_{n-1}^{(\lambda+1)}(\cdot\,;\pi/2)$, and $P_{n}^{(\lambda+t)}(\cdot\,;\pi/2)$, $0\leq t\leq 1$. Li and Wong~\cite{LiWong2001} and Chen and Ismail~\cite{ChenIsmail1997} investigate the behavior of the zeros as $n$ increases.
\subsection{Gegenbauer}\label{subsec:gege-her}
Stieltjes~\cite{Stieltjes1887} proved that the positive zeros of the Gegenbauer polynomial $C_n^{(\lambda)}$ decrease as $\lambda$ increases. For $\lambda>1/2$, this result also follows from Theorem~\ref{teo:teste}. Since this is a classical result, we omit the details of the proof. The results in this subsection are motivated by the well-known limit~\cite[Eq.\ (5.6.3)]{Szego1975}
$$
\lim_{\lambda\rightarrow\infty}\lambda^{-n/2}C_n^{(\lambda)}(x/\sqrt{\lambda})\,=\,\frac{H_n(x)}{n!}.
$$

\begin{theorem}[Bounds for Gegenbauer zeros $(\lambda\geq 1/2)$]\label{teo:desGege}
Let $n\in \N$, $n\geq 2$, and $\lambda\geq 1/2$. For each $\kk$, the following inequalities hold:
\begin{equation}\label{eq:desZeroGege}
	\sqrt{\frac{n-2+2\lambda}{2(n-2+\lambda)(n-1+\lambda)}}\,h_{n,k}\;\leq\; x_{n,k}^{(\lambda)}\;\leq\; \frac{1}{\sqrt{\lambda+1}}\,h_{n,k},
\end{equation}
with equality attained at $n=2$. Moreover, for $n\geq 3$, the functions
\begin{equation}\label{eq:funGege}
	\sqrt{\lambda+1}\,x_{n,k}^{(\lambda)} \ee \sqrt{\frac{2(n-2+\lambda)( n-1+\lambda)}{n-2+2\lambda}}\,x_{n,k}^{(\lambda)}
\end{equation}
are increasing and decreasing in $\lambda\geq 1/2$, respectively, and converge to $h_{n,k}$, $\kk$. For $n=2$, both functions are constant and equal to $h_{2,1}$.
\end{theorem}
\begin{proof}
Consider the symmetric polynomials
	$$
	\wt C_n^{(\lambda)}(x):=C_n^{(\lambda)}(x/\sqrt{\lambda}), \quad n=0,1,\ldots.
	$$
They satisfy the recurrence relation
	$$
	\recsmall{\wt C_0^{(\lambda)}(x)=1}{\wt C_1^{(\lambda)}(x)=2\sqrt{\lambda}\,x}{\wt C_{j+1}^{(\lambda)}(x)\,=\,\frac{2(j+\lambda)}{(j+1)\sqrt{\lambda}}\,x\, \wt C_j^{(\lambda)}(x)\,-\,\frac{j+2\lambda-1}{j+1}\, \wt C_{j-1}^{(\lambda)}(x),\quad j=1,2,\ldots.}
	$$
The corresponding monic recurrence coefficient is
	$$
	\beta_j(\lambda)=\frac{\lambda j(j+2\lambda-1)}{4(j+\lambda)(j+\lambda-1)}.
	$$
For $\jn$, we have
	$$
	\eta_j(\lambda)=\derlogbeta{\lambda}=
	\frac{j^3+(4\lambda-2)j^2+(3\lambda^2-4\lambda+1)j-\lambda^2}{\lambda(j+2\lambda-1)(j+\lambda)(j+\lambda-1)}.
	$$
Thus, for $j=1,\ldots,n-2$,
	$$
	\eta_{j+1}(\lambda)-\eta_j(\lambda)
	=\frac{2[(2\lambda-1)j+3\lambda^2-2\lambda+1]}{(j+2\lambda)(j+2\lambda-1)(j+\lambda-1)(j+\lambda+1)}.
	$$
The preceding fraction is positive. Indeed, its denominator is always positive, and so is its numerator, since $2\lambda-1\geq0$ and $3\lambda^2-2\lambda+1=3(\lambda-1/3)^2+2/3>0$.
Therefore, for $n\geq 3$,
	$$
	\EtaNC{\lambda}.
	$$
Moreover,
	$$
	\lim_{\lambda\rightarrow\infty}\beta_j(\lambda)=\frac{j}{2}=B_j^{[H_n]}.
	$$
We apply Theorem~\ref{teo:desigualdadestipo1} with $\tau=\lambda$,
	$$
	R(\lambda)=\sqrt{\frac{1+\lambda}{\lambda}},\qquad\qquad
	S(\lambda)=\sqrt{\frac{2(n-2+\lambda)(n-1+\lambda)}{(n-2+2\lambda)\lambda}}
	$$
and $y_{n,k}$ denoting the $k$th zero of $H_n$. Finally, we express the zeros of $\wt C_n^{(\lambda)}$ in terms of those of $C_n^{(\lambda)}$.
\end{proof}

The fact that the function $\sqrt{\lambda+1}\,x_{n,k}^{(\lambda)}$ in Theorem~\ref{teo:desGege} is increasing was first conjectured in~\cite{Ismail1989} for $\lambda>-1/2$. Dimitrov~\cite{Dimitrov1996} first proved the conjecture for particular values of $\lambda$ and $n$, and Elbert and Siafarikas~\cite{ElbertSiafarikas1999} later proved it in full. The latter authors also obtained an upper bound sharper than the one in (\ref{eq:desZeroGege}). Other sharp upper bounds can be found in~\cite{ElbertLaforgia1990,AreaDimitrovGodoyRonveaux2004}. Dimitrov and Rodrigues~\cite{DimitrovRodrigues2002} give a more extensive study of the family of functions $f_{n}(\lambda)$ for which $f_{n}(\lambda)x_{n,k}^{(\lambda)}$ increases with $\lambda$.
 
\begin{figure}[ht]
\centering
\begin{minipage}[c]{0.56\textwidth}
    \centering
      {\small
    \begin{tabular}{c|c|c|c|c|c}
        $k$ & low.\ (\ref{eq:nikolov2}) & low.\ (\ref{eq:nikolov3})  &  low.\ (\ref{eq:desZeroGege})  & $x_{13,k}^{(25)}$ & upp.\ (\ref{eq:desZeroGege}) \\
        \hline
1 & 0.5883 & 0.6131 & 0.6206 & \textbf{0.6476} & 0.8043 \\ 
2 & - & -&  0.4913 & \textbf{0.5364} & 0.6367 \\ 
3 & - & -&  0.3813 & \textbf{0.4295} & 0.4942 \\ 
4 & - & -&  0.2804 & \textbf{0.3229} & 0.3634 \\ 
5 & - & -&  0.1846 & \textbf{0.2158} & 0.2393 \\ 
6 & - & -&  0.0917 & \textbf{0.1081} & 0.1188 \\ 
    \end{tabular}
    }
    \label{tab:Gege}
\end{minipage}
\begin{minipage}[c]{0.41\textwidth}
    \centering
    \includegraphics[width=\textwidth]{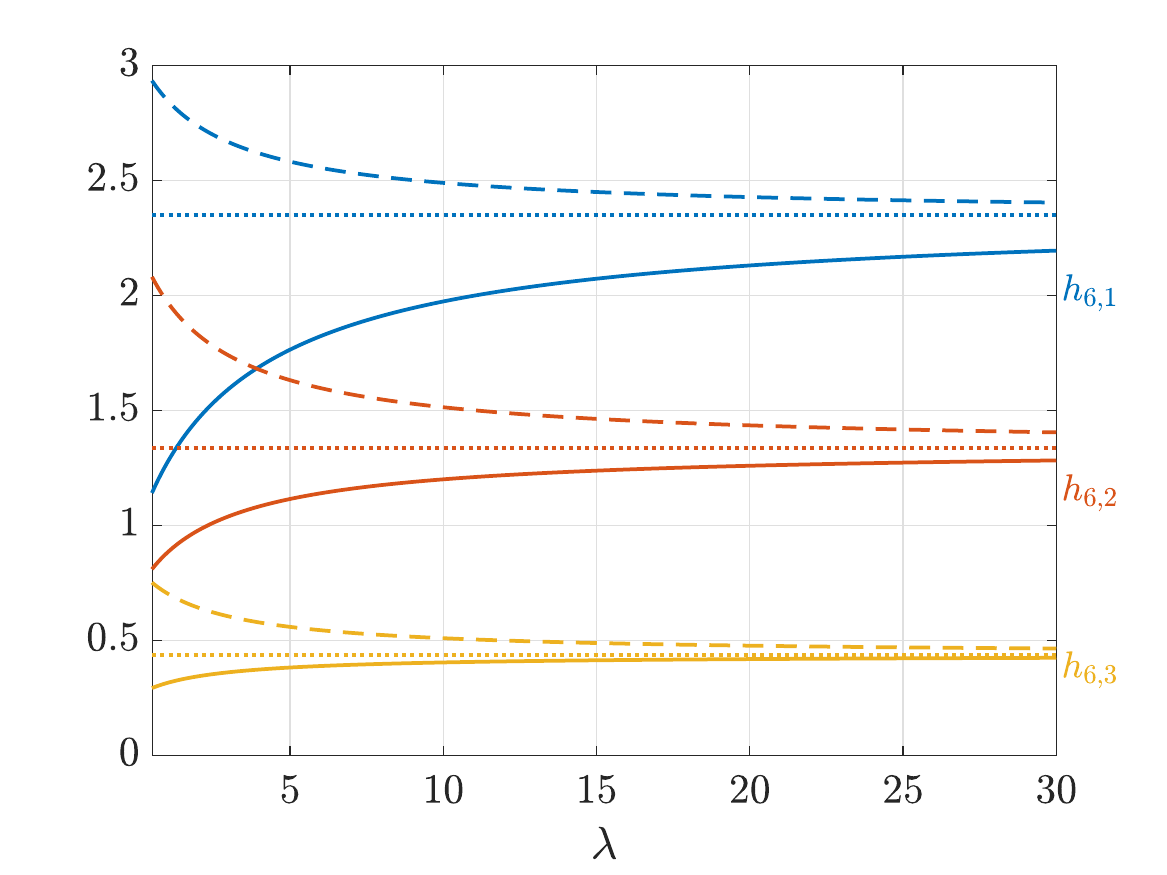}
\end{minipage}
\caption{Left: lower bounds (\ref{eq:nikolov2}) and (\ref{eq:nikolov3}) for the largest zero, together with the bounds in (\ref{eq:desZeroGege}) for each positive Gegenbauer zero with $n=13$ and $\lambda=25$. Right: monotone functions in (\ref{eq:funGege}) with $n=6$ approaching the positive Hermite zeros as $\lambda$ increases on $1/2\leq\lambda\leq 30$.}
\label{fig:Gege}
\end{figure}

For the lower bound, Nikolov~\cite{Nikolov2025} recently obtained two sharp inequalities for the largest zero $x_{n,1}^{(\lambda)}$ with $\lambda>-1/2$:

\begin{equation}
\label{eq:nikolov2}
\sqrt{
1-\frac{(2\lambda+1)(2\lambda+5)}
{2n(n+2\lambda)+(2\lambda+1)(2\lambda+2)}
}\;\leq\; x_{n,1}^{(\lambda)},\quad \text{for $n\geq 4$}
\end{equation}
and
\begin{equation}
\label{eq:nikolov3}
\sqrt{
1-\frac{2(2\lambda+1)(2\lambda+7)}
{c(\lambda)n(n+2\lambda)
+4(\lambda+2)(2\lambda+7-2c(\lambda))}
}\;<\; x_{n,1}^{(\lambda)},\quad \text{for $n\geq 5$,}
\end{equation}
where
\begin{equation}
\label{eq:nikolov-c}
c(\lambda)=3+
\sqrt{5+\frac{32}{(2\lambda+3)(2\lambda+5)}}.
\end{equation}
Figure~\ref{fig:Gege} compares the bounds and shows that ours is sharper in the example considered.

\begin{figure}[h]
\centering
\begin{minipage}[c]{0.48\textwidth}
    \centering
    \begin{tabular}{c|c}
        $\lambda$ & $\lambda\,x_{7,1}^{(\lambda)}\,/\,p_{7,1}^{(\lambda)}$  \\
        \hline
$10^2$ &	0.9585301370\\
$10^3$ &	0.9956763275\\
$10^4$ &	0.9995657772\\
$10^5$ &	0.9999565591\\
$10^6$ &	0.9999956557\\
$10^7$ &	0.9999995656\\
$10^8$ &	0.9999999566\\
    \end{tabular}
\end{minipage}
\hfill
\begin{minipage}[c]{0.51\textwidth}
    \centering
    \includegraphics[width=\textwidth]{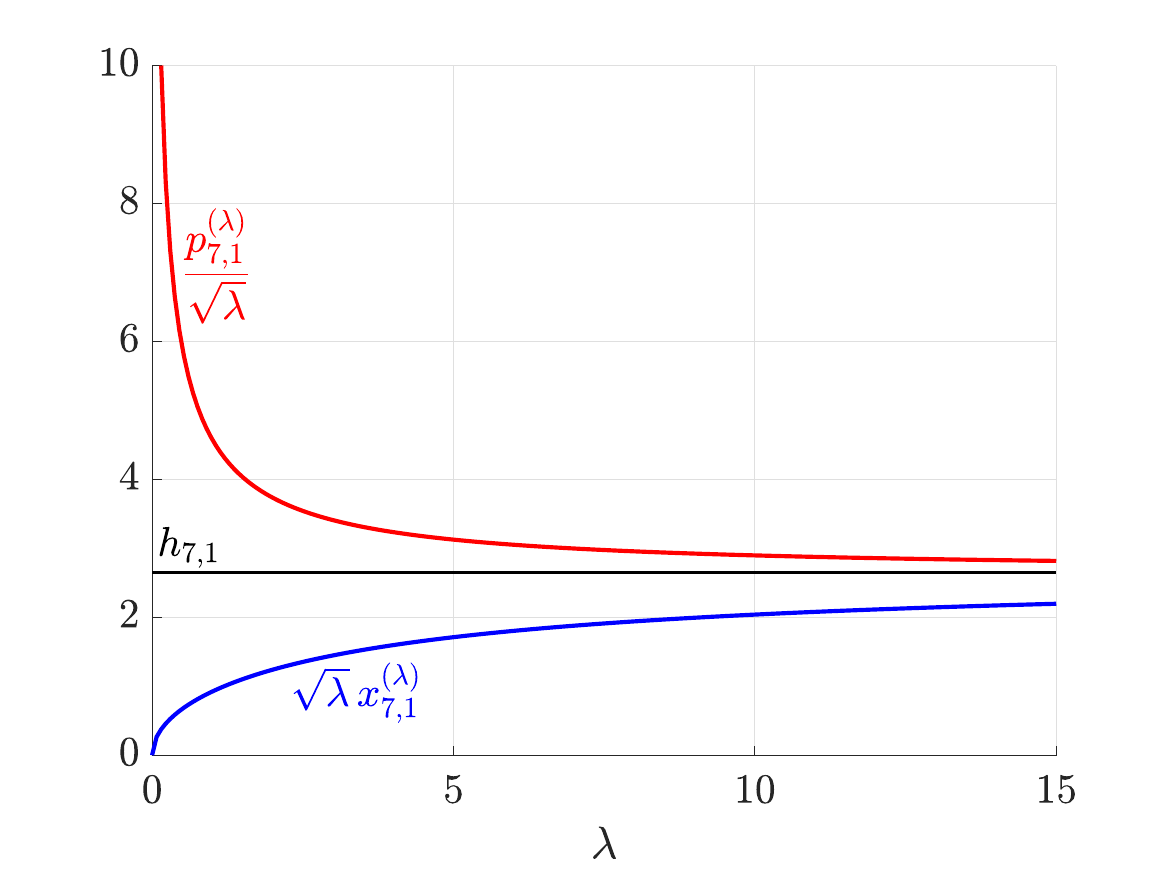}
\end{minipage}
\caption{Left: the function $\lambda\,x_{7,1}^{(\lambda)}/p_{7,1}^{(\lambda)}$ increases to 1. Right: the monotone functions $\sqrt{\lambda}x_{7,1}^{(\lambda)}$ and $p_{7,1}^{(\lambda)}/\sqrt{\lambda}$ converge to $h_{7,1}$ on $0< \lambda\leq 15$.}
\label{fig:LamGegeMPol}
\end{figure}

It is known~\cite{ElbertSiafarikas1999,AreaDimitrovGodoyRonveaux2004} that, for each $\kk$, the functions $\sqrt{\lambda}\,x_{n,k}^{(\lambda)}$ increase with $\lambda>0$ and converge to $h_{n,k}$. Combining this result with Theorem~\ref{teo:desMP} gives the following corollary.
\begin{corollary}\label{cor:LamGegeMPol} Let $n\in\N$ with $n\geq 2$ and $\lambda>0$. For each $k=1,\ldots,\lfloor n/2\rfloor$, the following inequalities hold:
$$
\lambda \, x_{n,k}^{(\lambda)}\,<\,p_{n,k}^{(\lambda)}.
$$
Moreover, the functions
$$
\lambda\,\frac{x_{n,k}^{(\lambda)}}{p_{n,k}^{(\lambda)}}
$$
increase with $\lambda>0$ and converge to $1$.
\end{corollary}
Analogous and even stronger results can be obtained, for example, from~\cite{ElbertSiafarikas1999,ElbertLaforgia1990,AreaDimitrovGodoyRonveaux2004}. We use the function $\sqrt{\lambda}\,x_{n,k}^{(\lambda)}$ because of its resemblance to $p_{n,k}^{(\lambda)}/\sqrt{\lambda}$. The table in Figure~\ref{fig:LamGegeMPol} illustrates Corollary~\ref{cor:LamGegeMPol} numerically.

\subsection{Modified Lommel} Consider the modified Lommel polynomial of degree $n\geq0$,
$$
L_n(x;\nu)\,=\,(\nu)_n(2x)^n\DoFTr{-n/2}{(1-n)/2}{\nu}{-n}{1-\nu-n}{-\frac{1}{x^2}}.
$$
These polynomials are symmetric and, when $\nu>0$, satisfy the discrete orthogonality relation
$$
\sum_{k=1}^\infty \frac{1}{j_k^2}\; L_m(\pm j_k;\nu)\,L_n(\pm j_k;\nu)\;=\;\frac{1}{2(n+\nu)}\delta_{mn},
$$
where $j_k:=j_k(\nu)=j_{\nu-1,k}^{-1}$ and
$$
0\,<\,j_{\nu-1,1}\,<\,j_{\nu-1,2}\,<\,\ldots
$$
are the positive zeros of the Bessel function $J_{\nu-1}$.
Let
$$
\zerosinterv{-j_1}{l_{n,n}(\nu)}{l_{n,2}(\nu)}{l_{n,1}(\nu)}{j_1}
$$
be the zeros of $L_n(\cdot\,;\nu)$ in decreasing order. Theorem~\ref{teo:teste} can be used to show that the positive zeros of the modified Lommel polynomials are decreasing functions of $\nu$ for $\nu>0$. We omit the proof because Ismail~\cite{Ismail1987} already established this result.

\begin{theorem}[Bounds for modified Lommel zeros]\label{teo:desLom} Let $n\in N$ with $n\geq 2$ and $\nu>0$. Then, for each $\kk$, the following inequalities hold:
\begin{equation}\label{eq:desZeroLom}
\frac{\cos (k\pi/(n+1))}{\sqrt{(n-2+\nu)(n-1+\nu)}} \;\;\leq \;\;
l_{n,k}(\nu) \;\;\leq\;\;
\frac{\cos(k\pi/(n+1))}{\sqrt{\nu(\nu+1)}},
\end{equation}
with equality attained at $n=2$. Moreover, for $n\geq 3$, the functions
\begin{equation}\label{eq:funLom}
	\sqrt{\nu(\nu+1)}\,l_{n,k}(\nu) \ee 
	\sqrt{(n-2+\nu)(n-1+\nu)}\,l_{n,k}(\nu)
\end{equation}
are increasing and decreasing in $\nu>0$, respectively, and converge to $\cos (k\pi/(n+1))$, \linebreak $\kk$. For $n=2$, both functions are constant and equal to $1/2$.
\end{theorem}
\begin{proof}
Consider the symmetric polynomials
	$$
	\wt L_n(x;\nu)=L_n(x/\nu;\nu), \quad n=0,1,\ldots.
	$$
From the recurrence relation for the modified Lommel polynomials~\cite[Eq.\ (6.2)]{Chihara1978}, we obtain
	$$
	\recsmall{\wt L_{0}(x;\nu)=1}{\wt L_1(x;\nu)=2x}{\wt L_{j+1}(x;\nu)\,=\,\frac{2(j+\nu)}{\nu}\,x\,\wt L_j(x;\nu)\,-\,\wt L_{j-1}(x;\nu),\quad j=1,2,\ldots.}
	$$
The corresponding monic recurrence coefficient is
	$$
	\beta_j(\nu)=\frac{\nu^2}{4(j+\nu)(j-1+\nu)}
	$$
with the property that
	$$
	\lim_{\nu\rightarrow\infty}\beta_j(\nu)=\frac{1}{4}=B_j,
	$$
where $B_j$ is the recurrence coefficient for the monic Chebyshev polynomials of the second kind~\cite[Eq.\ (9.8.42)]{KLS2010}. For $\jn$, we have
	$$
	\eta_{j}(\nu)=\derlogbeta{\nu}=\frac{2}{\nu}-\frac{1}{j+\nu}-\frac{1}{j-1+\nu}.
	$$
It follows that, for $n\geq 3$,
	$$
	\EtaPC{\nu}.
	$$
We apply Theorem~\ref{teo:desigualdadestipo1} with $\tau=\nu$,
	$$
	R(\nu)=\sqrt{\frac{\nu+1}{\nu}},\qquad\qquad 
	S(\nu)=\frac{\sqrt{(n-2+\nu)(n-1+\nu)}}{\nu}
	$$
and $y_{n,k}=\cos(k\pi/(n+1))$ denoting the $k$th zero of $U_n$. We then express the zeros of $\wt L_{n}(\cdot\,;\nu)$ in terms of those of $L_{n}(\cdot\,;\nu)$.
\end{proof}

\begin{figure}[ht]
\centering
\begin{minipage}[c]{0.49\textwidth}
    \centering
    \begin{tabular}{c|c|c|c}
        $k$ & low.\ (\ref{eq:desZeroLom})  & $l_{15,k}(60)$ & upp.\ (\ref{eq:desZeroLom}) \\
        \hline
1 & 0.0133 & \textbf{0.0150} & 0.0162 \\ 
2 & 0.0126 & \textbf{0.0137} & 0.0153 \\ 
3 & 0.0113 & \textbf{0.0124} & 0.0137 \\ 
4 & 0.0096 & \textbf{0.0105} & 0.0117 \\ 
5 & 0.0076 & \textbf{0.0083} & 0.0092 \\ 
6 & 0.0052 & \textbf{0.0057} & 0.0063 \\ 
7 & 0.0027 & \textbf{0.0029} & 0.0032 \\ 
    \end{tabular}
    \label{tab:Lom}
\end{minipage}
\begin{minipage}[c]{0.49\textwidth}
    \centering
    \includegraphics[width=\textwidth]{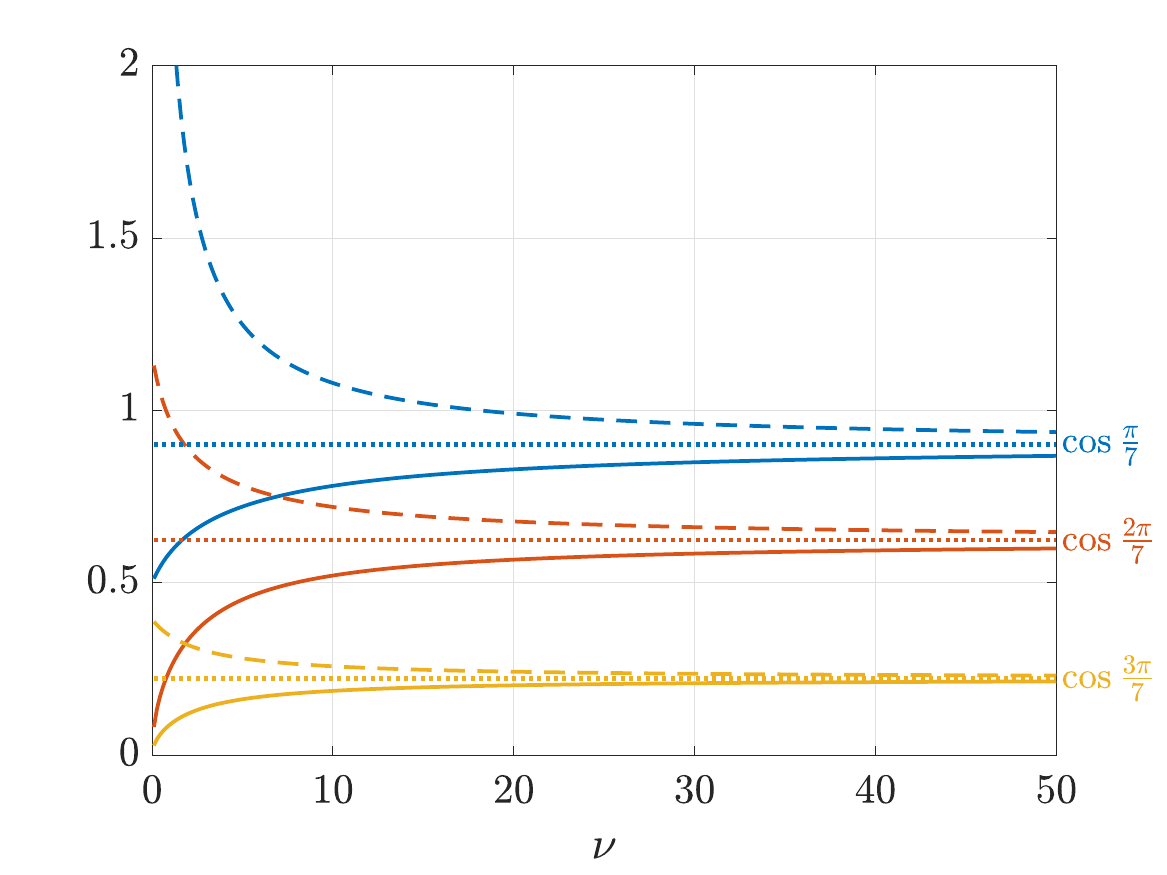}
  \end{minipage}
\caption{Left: bounds in (\ref{eq:desZeroLom}) for the positive modified Lommel zeros with $n=15$ and $\nu=60$. Right: monotone functions in (\ref{eq:funLom}) approaching the positive zeros of the Chebyshev polynomial of the second kind for $n=6$ on $0<\nu\leq 50$.}
\label{fig:Lom}
\end{figure}

Ismail~\cite{Ismail1989} proved that the function $\nu\,l_{n,k}(\nu)$ increases with $\nu$ for $\kk$. Theorem~\ref{teo:desLom} shows that the function $\sqrt{\nu(\nu+1)}l_{n,k}(\nu)$, which bounds Ismail's function from above, is increasing. Lee and Wong~\cite{LeeWong2014} investigate the asymptotic behavior of the modified Lommel zeros as $n$ increases. Figure~\ref{fig:Lom} illustrates Theorem~\ref{teo:desLom} numerically.

\subsection{Tricomi--Carlitz}

\newcommand{\TC}[3]{f_{#1}^{(#2)}(#3)}
\newcommand{\zTC}[2]{\sf{f}_{n,#1}^{(#2)}}
\newcommand{\TCtil}[3]{\widetilde{f}_{#1}^{(#2)}(#3)}

Consider the Tricomi--Carlitz polynomial of degree $n\geq 0$,
\begin{equation*}
	\TC{n}{\alpha}{x} =x^{-n}\sum_{k=0}^n(-1)^k\binom{x^{-2}-\alpha}{k}\frac{x^{2k}}{(n-k)!},\qquad \alpha>0.
\end{equation*}
These polynomials are symmetric and satisfy the discrete orthogonality relation
$$
\sum_{k=0}^{\infty}\frac{(k+\alpha)^{k-1}e^{-k}}{k!}\TC{m}{\alpha}{\pm x_k}\TC{n}{\alpha}{\pm x_k}\,=\,\frac{2e^\alpha}{(n+\alpha)n!}\delta_{mn},
$$
where $x_k=\frac{1}{\sqrt{k+\alpha}}$; see~\cite{Temme1998}. Let
$$
\zerosinterv{-1/\sqrt{\alpha}}{\zTC{n}{\alpha}}{\zTC{2}{\alpha}}{\zTC{1}{\alpha}}{1/\sqrt{\alpha}}
$$
be the zeros of $f_n^{(\alpha)}$ in decreasing order.

\begin{theorem}[Monotonicity of Tricomi--Carlitz zeros] Let $n\in \N$ with $n\geq2$. The positive zeros of $f_n^{(\alpha)}$ decrease with $\alpha>0$. Thus, for each $\kk$ and $0<\alpha_1<\alpha_2$,
$$
\zTC{k}{\alpha_2}\,<\,\zTC{k}{\alpha_1}.
$$
\end{theorem}
\begin{proof}
The Tricomi--Carlitz polynomials satisfy the recurrence relation
	\begin{equation}\label{eq:rec:TC}
		\recsmall{\TC{0}{\alpha}{x}=1}{\TC{1}{\alpha}{x}=\alpha x}{\TC{j+1}{\alpha}{x}\, =\,
	\frac{j+\alpha}{j+1}x\,\TC{j}{\alpha}{x} \,-\,
	\frac{1}{j+1}\TC{j-1}{\alpha}{x},\qquad \jinf.
	}
	\end{equation}
The corresponding monic recurrence coefficient is
	$$
	\beta_j(\alpha)=\frac{j}{(j+\alpha)(j-1+\alpha)}.
	$$
Thus, for $\jn$,
	$$
	\eta_j(\alpha)=\derlog{\alpha}\beta_j(\alpha)=\frac{1-2(j+\alpha)}{(j-1+\alpha)(j+\alpha)}\,<\,0
	$$
and, for $j=1,\ldots,n-2$,
	$$
	\eta_{j+1}(\alpha)-\eta_j(\alpha)=\frac{2}{(j-1+\alpha)(j+1+\alpha)}\,>\,0.
	$$
It follows that $\EtaNC{\alpha}\,<\,0$. Theorem~\ref{teo:teste} with $\tau=\alpha$ proves the result.
\end{proof}

The next result is motivated by the well-known limit
$$
\lim_{\alpha\rightarrow\infty}f_n^{(\alpha)}\left(\frac{x\sqrt{2}}{\alpha}\right)\,=\,\frac{2^{-n/2}}{n!}H_n(x).
$$

\begin{theorem}[Bounds for Tricomi--Carlitz zeros] Let $n\in \N$ with $n\geq2$ and $\alpha>0$. Then, for each $\kk$, the following inequalities hold:
\begin{equation}\label{eq:desZeroTC}
	\sqrt{\frac{2}{(n-2+\alpha)(n-1+\alpha)}}\,h_{n,k} \;\leq\;
	\zTC{k}{\alpha} \;\leq\;
	\sqrt{\frac{2}{\alpha(\alpha+1)}}\,h_{n,k}
\end{equation}
with equality attained at $n=2$. Moreover, for $n\geq3$, the functions
\begin{equation}\label{eq:funTC}
	\sqrt{\frac{\alpha(\alpha+1)}{2}}\,\zTC{k}{\alpha} \ee
	\sqrt{\frac{(n-2+\alpha)(n-1+\alpha)}{2}}\,\zTC{k}{\alpha}
\end{equation}
are increasing and decreasing in $\alpha>0$, respectively, and converge to $h_{n,k}$, $\kk$. For $n=2$, both functions are constant and equal to $h_{2,1}$.
\end{theorem}
\begin{proof}
Consider the symmetric polynomials
	$$
	\TCtil{n}{\alpha}{x}=\TC{n}{\alpha}{x\sqrt{2}/\alpha},\qquad n=0,1,\ldots,
	$$
whose corresponding monic recurrence coefficient is
	$$
	\beta_j(\alpha)=\frac{j\alpha^2}{2(j+\alpha)(j-1+\alpha)}
	$$
with the property that
	$$
	\lim_{\alpha\rightarrow\infty}\beta_j(\alpha)=\frac{j}{2}=B_j^{[H_n]}.
	$$
Thus, for $\jn$,
	$$
	\eta_j(\alpha)=\derlog{\alpha}\beta_j(\alpha)=\frac{j}{\alpha(j+\alpha)}+\frac{j-1}{\alpha(j-1+\alpha)}
	$$
and, for $j=1,\ldots,n-2$,
	$$
	\eta_{j+1}(\alpha)-\eta_j(\alpha)=\frac{2}{(j+\alpha)^2-1}>0.
	$$
Hence, for $n\geq3$, we have the ordering $\EtaPC{\alpha}$. We apply Theorem~\ref{teo:desigualdadestipo1} with $\tau=\alpha$,
	$$
	R(\alpha)=\sqrt{\frac{\alpha+1}{\alpha}},\qquad\qquad
	S(\alpha)=\frac{\sqrt{(n-2+\alpha)(n-1+\alpha)}}{\alpha}
	$$
and $y_{n,k}$ denoting the $k$th positive zero of $H_n$. We then express the zeros of $\wt{f}_n^{(\alpha)}$ in terms of those of $f_n^{(\alpha)}$.
\end{proof}

\begin{figure}[ht]
\centering
\begin{minipage}[c]{0.49\textwidth}
    \centering
    \begin{tabular}{c|c|c|c}
        $k$ & low.\ (\ref{eq:desZeroTC})  & $f_{13,k}^{(30)}$ & upp.\ (\ref{eq:desZeroTC}) \\
        \hline
1 & 0.1398 & \textbf{0.1475} & 0.1902 \\ 
2 & 0.1106 & \textbf{0.1233} & 0.1506 \\ 
3 & 0.0859 & \textbf{0.0992} & 0.1168 \\ 
4 & 0.0632 & \textbf{0.0748} & 0.0859 \\ 
5 & 0.0416 & \textbf{0.0501} & 0.0566 \\ 
6 & 0.0206 & \textbf{0.0251} & 0.0281 \\ 
    \end{tabular}
    \label{tab:TC}
\end{minipage}
\begin{minipage}[c]{0.49\textwidth}
    \centering
    \includegraphics[width=\textwidth]{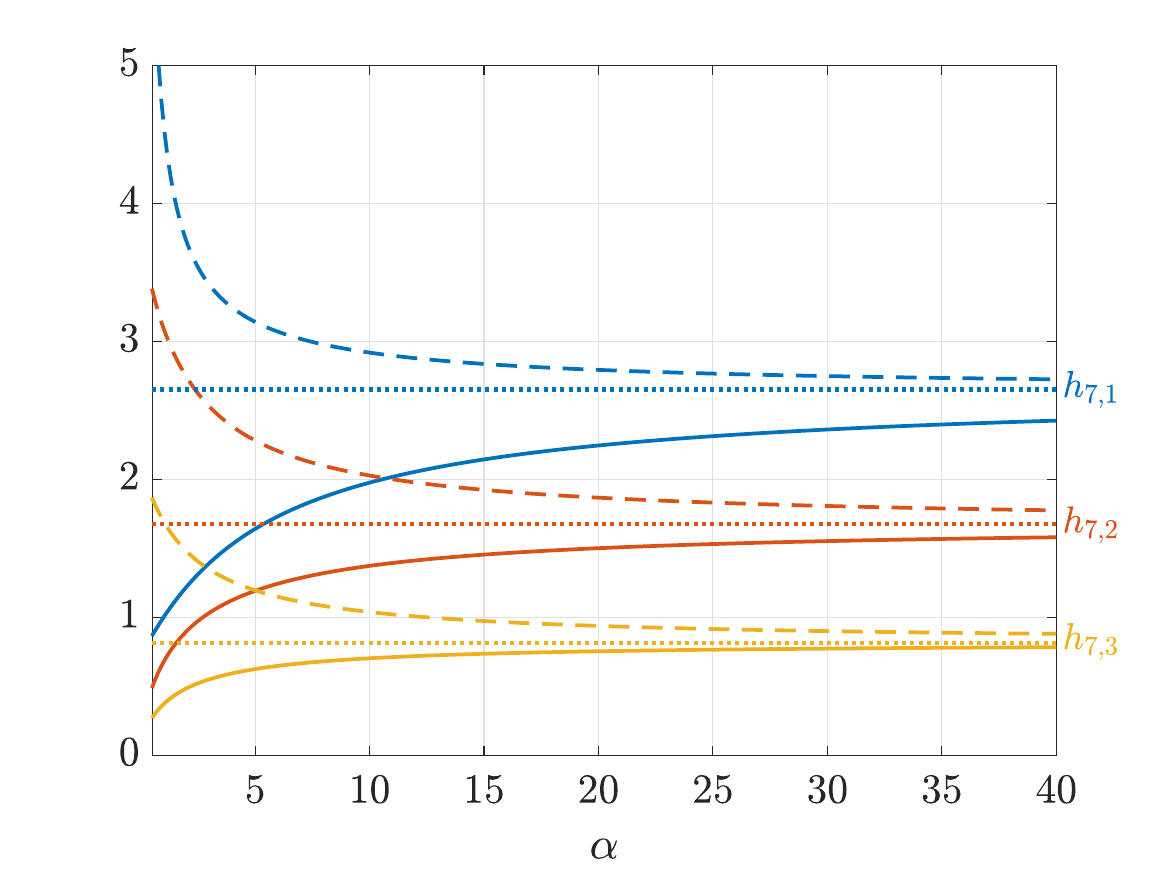}
  \end{minipage}
\caption{Left: bounds in (\ref{eq:desZeroTC}) for the positive Tricomi--Carlitz zeros with $n=13$ and $\alpha=30$. Right: monotone functions in (\ref{eq:funTC}) approaching the positive Hermite zeros for $n=7$ on $0<\alpha\leq 40$.}
\label{fig:TC}
\end{figure}

Lee and Wong~\cite{LeeWong2014TricomiCarlitz} derive asymptotic approximations for the Tricomi--Carlitz zeros as $n$ increases, and Goh and Wimp~\cite{GohWimp1994,GohWimp1997} investigate the distribution of the zeros. López and Temme~\cite{LopezTemme1999} give asymptotic approximations for the Tricomi--Carlitz zeros in terms of the Hermite zeros. Figure~\ref{fig:TC} illustrates our results numerically.

\subsection{Continuous $q$-Hermite} The continuous $q$-Hermite polynomial of degree $n\geq0$ is defined by the basic hypergeometric function with parameter $0<q<1$ as follows:
$$
\cqH{n}{x}=e^{in\theta}\DoPhiZe{q^{-n}}{0}{q}{q^ne^{-2i\theta}},\qquad x=\cos\theta.
$$
These polynomials are symmetric and have a continuous orthogonality measure supported on the interval $[-1,\,1]$.
Let
$$
\zerosinterv{-1}{\zcqH{n}}{\zcqH{2}}{\zcqH{1}}{1}
$$
be the zeros of $\cqH{n}{\cdot}$ in decreasing order.

\begin{theorem}[Monotonicity of continuous $q$-Hermite zeros] Let $n\in \N$ with $n\geq 2$. The positive zeros of $\cqH{n}{\cdot}$ decrease with $0<q<1$. Thus, for each $\kk$ and \linebreak $0<q_1<q_2<1$,
$$
{\sf h}_{n,k}(q_2)\,<\,{\sf h}_{n,k}(q_1).
$$
\end{theorem}
\begin{proof}
The monic recurrence coefficient for the continuous $q$-Hermite polynomials~\cite[Eq.\ (14.26.4)]{KLS2010} is
	$$
	\beta_j(q)=\frac{1-q^j}{4}.
	$$
Thus, for $\jn$,
	$$
	\eta_j(q)=\derlog{q}\beta_j(q)=-\frac{jq^{j-1}}{1-q^j}\,<\,0.
	$$
We have
	$$
	\frac{\partial}{\partial j}\eta_j(q)=\frac{q^{j-1}}{(1-q^j)^2}(q^j-1-\log q^j).
	$$
Since $\log x< x-1$ for $0<x<1$ (see~\cite[Eq.\ (4.1.36)]{AbramowitzStegun1964}), it follows that, for $n\geq2$,
	$$
	\EtaNC{q}\,<\,0.
	$$
The result follows from Theorem~\ref{teo:teste} with $\tau=q$.
\end{proof}

For $q\neq 0$ and $q\neq 1$, define the basic number
$$
[\alpha]_q:=\frac{1-q^{\alpha}}{1-q}.
$$

The following lemma will be used in the subsequent results.
\begin{lemma}\label{lema:ordenacaoF}
For $0<q<1$, let
$$
F_r(q):=\derlog{q}[r]_q.
$$
If $r>0$, then $F_r$ is strictly increasing in $r$, and
$$
0 \;<\; q(F_{r+1}(q)-F_r(q)) \;<\;\frac12.
$$
\end{lemma}

\begin{proof}
We have
\begin{equation*}\label{eq:lema:qF}
	qF_r(q)=\frac{q}{1-q}-\frac{rq^r}{1-q^r}.
\end{equation*}
With $s=-\log q>0$ and $f(r)=\frac{r}{e^{rs}-1}$, we have
$$
qF_r(q)=\frac{q}{1-q}-f(r).
$$
The function $f$ decreases with $r$. Indeed, for $u=rs>0$,
\begin{equation}\label{eq:lema}
	f'(r)=\frac{(1-u)e^u-1}{(e^u-1)^2}.
\end{equation}
Taking $g(u)=(1-u)e^u$, we have $g'(u)=-ue^u<0$ with $g(0)=1$. Hence $g(u)<1$ and $f'(r)<0$.
Therefore, $F_r$ increases with $r$. Since $(e^u-e^{-u})/2>u$ (see~\cite[Eq.~(4.5.62)]{AbramowitzStegun1964}), we have
\begin{eqnarray*}
	e^{2u}-2ue^u-1&>&0,\\
	2(1-u)e^u-2+(e^u-1)^2&>&0,\\
	\frac{(1-u)e^u-1}{(e^u-1)^2}&>&-\frac12.
\end{eqnarray*}
By (\ref{eq:lema}), $-\frac12\,<\,f'(r)\,<\,0$. Consequently,
$$
0\;<\;-\int_{r}^{r+1}f'(t)\dd t\;<\;\frac{1}{2}.
$$
The proof is complete upon noting that $\displaystyle q(F_{r+1}(q)-F_r(q))=f(r)-f(r+1)=-\int_{r}^{r+1}f'(t)\dd t$.
\end{proof}
The following results are motivated by the limit
\begin{equation}\label{eq:limContQHer-Her}
	\lim_{q\rightarrow 1}\frac{\cqH{n}{x\sqrt{(1-q)/2}}}{\left(\frac{1-q}{2}\right)^{\frac n2}}\,=\,H_n(x),
\end{equation}
see~\cite[Eq.\ (14.26.14)]{KLS2010}.

\begin{theorem}[Bounds for continuous $q$-Hermite zeros]\label{teo:ContQHerm} Let $n\in\N$ with $n\geq 2$ and \linebreak $0<q<1$. Then, for each $\kk$, the following inequalities hold:
\begin{equation}\label{eq:desZeroCqHerm}
	\sqrt{\frac{1-q^{n-1}}{2(n-1)}}\,h_{n,k} \;\leq\;
	\zcqH{k} \;\leq\;
	\sqrt{\frac{1-q}{2}}\,h_{n,k},
\end{equation}
with equality attained at $n=2$. Moreover, for $n\geq 3$, the functions
\begin{equation}\label{eq:funCqHerm}
	\sqrt{\frac{2}{1-q}}\,\zcqH{k} \ee
	\sqrt{\frac{2(n-1)}{1-q^{n-1}}}\,\zcqH{k}
\end{equation}
are increasing and decreasing in $0<q<1$, respectively, and converge to $h_{n,k}$, $\kk$. For $n=2$, both functions equal $h_{2,1}$.
\end{theorem}
\begin{proof}
Consider the symmetric polynomials
\begin{equation}\label{eq:cQHersim}
	\cqHtilde{n}{x} :=\cqH{n}{x\sqrt{(1-q)/2}},\qquad n=0,1,\ldots,
\end{equation}
which, by~\cite[Eq.\ (14.26.3)]{KLS2010}, satisfy the recurrence relation
$$
\recsmall{\cqHtilde{0}{x}=1}{\cqHtilde{1}{x}=\sqrt{2(1-q)}\,x}{\cqHtilde{j+1}{x} \,=\,
2x\sqrt{(1-q)/2}\,\cqHtilde{j}{x} \,-\, 
(1-q^j)\cqHtilde{j-1}{x}, \qquad j=1,2,\ldots.}
$$
The corresponding monic recurrence coefficient is
$$
\beta_j(q)=\frac{1-q^j}{2(1-q)}=\frac{[j]_q}{2}.
$$
As expected,
$$
\lim_{q\rightarrow 1}\beta_j(q)=\frac{j}{2}=B_j^{[H_n]}.
$$
We have
$$
\eta_j(q)=\derlogbeta{q} =\frac{[j]_q'}{[j]_q}.
$$
By Lemma~\ref{lema:ordenacaoF} and $n\geq 3$,
$$
\EtaPC{q}.
$$
We apply Theorem~\ref{teo:desigualdadestipo1} with $\tau=q$,
$$
R(q)=1, \qquad\qquad
S(q)=\sqrt{\frac{(n-1)}{[n-1]_q}}
$$
and $y_{n,k}$ denoting the $k$th zero of the Hermite polynomial. We then express the zeros of $\cqHtilde{n}{\cdot}$ in terms of those of $\cqH{n}{\cdot}$.
\end{proof}

\begin{figure}[ht]
\centering

\begin{minipage}[c]{0.49\textwidth}
    \centering
    \begin{tabular}{c|c|c|c}
        $k$ & low.\ (\ref{eq:desZeroCqHerm})  & ${\sf h}_{14,k}(0.99)$ & upp.\ (\ref{eq:desZeroCqHerm}) \\
        \hline
1 & 0.2954 & \textbf{0.2969} & 0.3044 \\ 
2 & 0.2377 & \textbf{0.2401} & 0.2448 \\ 
3 & 0.1886 & \textbf{0.1913} & 0.1943 \\ 
4 & 0.1438 & \textbf{0.1462} & 0.1482 \\ 
5 & 0.1014 & \textbf{0.1032} & 0.1044 \\ 
6 & 0.0603 & \textbf{0.0615} & 0.0621 \\ 
7 & 0.0200 & \textbf{0.0204} & 0.0206 \\ 
    \end{tabular}
    \label{tab:CqHerm}
\end{minipage}
\begin{minipage}[c]{0.49\textwidth}
    \centering
    \includegraphics[width=\textwidth]{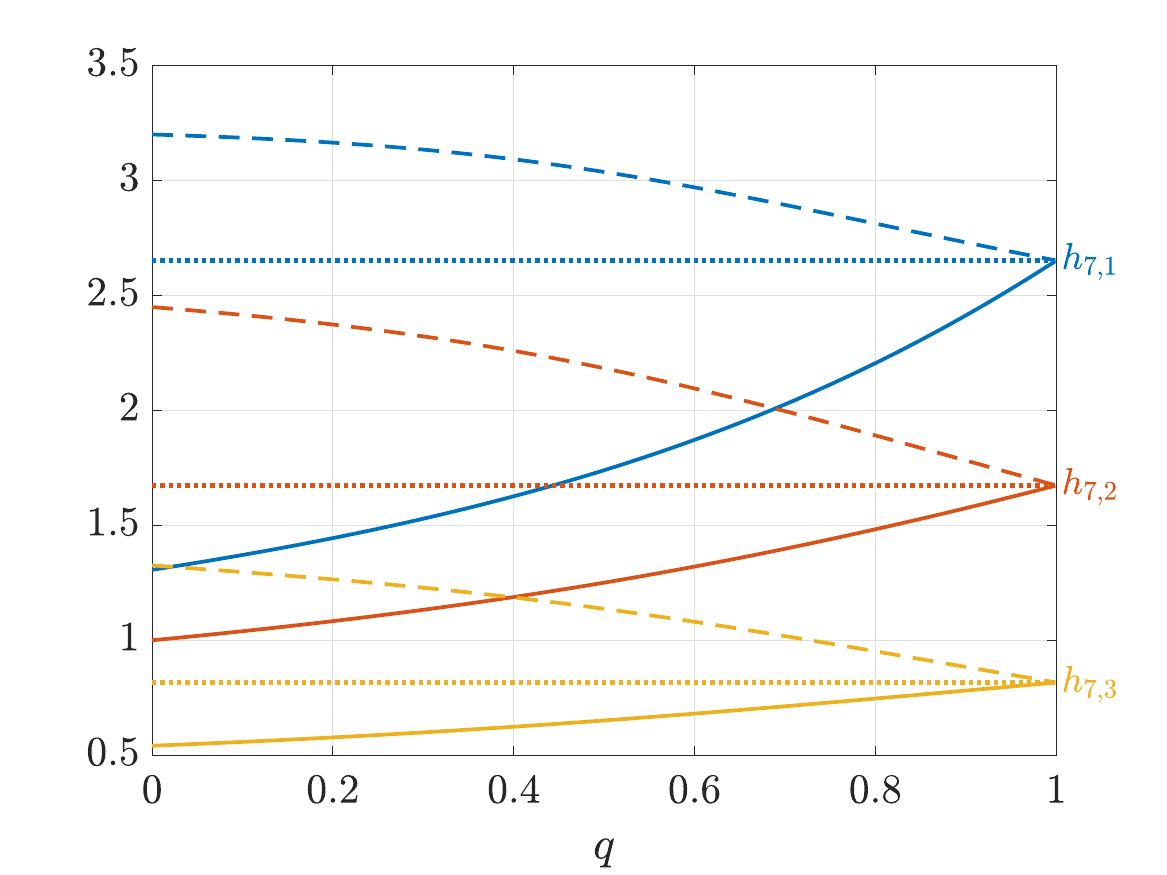}
   \end{minipage}
\caption{Left: bounds in (\ref{eq:desZeroCqHerm}) for the positive continuous $q$-Hermite zeros with $n=14$ and $q=0.99$. Right: monotone functions in (\ref{eq:funCqHerm}) approaching the positive Hermite zeros for $n=7$ on $0<q<1$.}
\label{fig:CqHerm}
\end{figure}

Figure~\ref{fig:CqHerm} gives numerical examples.

\subsection{Al-Salam--Chihara} Let the Al-Salam--Chihara polynomial of degree $n\geq 0$ be defined by the basic hypergeometric formula with parameter $0<q<1$,
$$
\SSS{n}{x}{a}{b}=\frac{(ab;q)_n}{a^n}\TrPhiDo{q^{-n}}{ae^{i\theta}}{ae^{-i\theta}}{ab}{0}{q}{q},\qquad x=\cos\theta,
$$
where $(a;q)_k:=\prod_{i=1}^k(1-aq^{i-1})$ denotes the $q$-shifted factorial for $k=1,2,\ldots$ with \linebreak $(a;q)_0:=1$.
If $a$ and $b$ are real or complex conjugates and $\max(|a|,|b|)<1$, then these polynomials are orthogonal, and their measure is supported on the interval $[-1,\,1]$. In particular, they are symmetric if $b=-a$. Consider the symmetric Al-Salam--Chihara polynomial of degree $n$,
$$
\mathcal{S}_n(x;a\,|\,q):=S_n(x;a,-a\,|\,q)
$$
with zeros denoted by
$$
s_{n,n}(a\,|\,q)\;<\;\ldots\;<\;s_{n,2}(a\,|\,q)\;<\;s_{n,1}(a\,|\,q).
$$
Jordaan, Wang, and Zhou~\cite[Thm. 3.4]{JordaanWangZhou2014} proved that the positive zeros of the symmetric Al-Salam--Chihara polynomials increase with $a$ for $0<a<1$. Symmetry with respect to $a$ immediately implies that the zeros decrease for $-1<a<0$. The following theorem and its corollary extend these monotonicity properties to the intervals $(0,+\infty)$ and $(-\infty,0)$, respectively.
\begin{theorem}[Monotonicity of symmetric Al-Salam--Chihara zeros] Let $n\in \N$ with $n\geq2$. The positive zeros of $\mathcal{S}_n(\cdot\,;a\,|\,q)$ increase with $a>0$. Thus, for each $\kk$ and $0<a_1<a_2$,
$$
s_{n,k}(a_1\,|\,q)\;<\;s_{n,k}(a_2\,|\,q).
$$ 
\end{theorem}
\begin{proof}
The monic recurrence coefficient for the symmetric Al-Salam--Chihara polynomials~\cite[Eq.\ (14.8.5)]{KLS2010} is
	$$
	\beta_j(a)=\frac{(1-q^j)(1+a^2q^{j-1})}{4}.
	$$
Hence, since $a>0$,
	$$
	\eta_j(a)=\derlog{a}\beta_j(a)=\frac{2aq^{j-1}}{1+a^2q^{j-1}}>0, \quad \jn,
	$$
with
	$$
	\frac{\partial}{\partial j}\eta_j(a)=\frac{2aq^{j+1}\log q}{(q+a^2q^j)^2}\,<\,0.
	$$
Thus, for $n\geq2$,
	$$
	0\,<\,\EtaPD{a}.
	$$
The result follows from Theorem~\ref{teo:teste} with $\tau=a$.
\end{proof}
The following corollary is immediate.
\begin{corollary}
Let $n\in \N$ with $n\geq2$. The positive zeros of the symmetric \linebreak Al-Salam--Chihara polynomial $\mathcal{S}_n(\cdot\,;a\,|\,q)$ decrease with $a<0$. Thus, for each $\kk$ and $a_1<a_2<0$,
$$
s_{n,k}(a_2\,|\,q)\;<\;s_{n,k}(a_1\,|\,q).
$$ 
\end{corollary}

\begin{theorem}[Bounds for symmetric Al-Salam--Chihara zeros ($a=\sqrt{1-t}$)]\label{teo:ASCre} Let $n\in\N$ with $n\geq 2$ and $0\leq t<1$. Then, for each $\kk$, the following inequalities hold:
\begin{equation}\label{eq:desZeroASCre}
\sqrt{1+(1-t)q^{n-2}}\,\zcqH{k} \;\leq\; 
\zs{k} \;\leq\;
\sqrt{2-t}\,\zcqH{k},
\end{equation}
with equality attained at $n=2$. Moreover, for $n\geq3$, the functions
\begin{equation}\label{eq:funASCre}
	\frac{1}{\sqrt{2-t}}\,\zs{k} \ee
	\frac{1}{\sqrt{1+(1-t)q^{n-2}}}\,\zs{k}
\end{equation}
increase and decrease, respectively, as $t$ increases in $0\leq t<1$, and converge to $\zcqH{k}$. For $n=2$, both functions are constant and equal to ${\sf h}_{2,1}(q)$.
\end{theorem}
\begin{proof}
By the recurrence relation~\cite[Eq.\ (14.8.4)]{KLS2010} with $a=\sqrt{1-t}$, we have
	$$
	\recsmall{\SSStre{0}{x}=1}{\SSStre{1}{x}=2x}{\SSStre{j+1}{x} \,=\,
	2x\,\SSStre{j}{x} \,-\,
	(1-q^j)(1+(1-t)q^{j-1})\SSStre{j-1}{x},}
	$$
	j=1,2\ldots. Hence the corresponding monic recurrence coefficient is
$$
\beta_j(t)=\frac{(1-q^j)(1+(1-t)q^{j-1})}{4}.
$$
Note that
$$
\lim_{t\rightarrow  1}\beta_j(t)=\frac{1-q^j}{4}=B_j^{[\cqH{n}{\cdot}]},
$$
where $B_j^{[\cqH{n}{\cdot}]}$ is the recurrence coefficient for the monic continuous $q$-Hermite polynomials~\cite[Eq.\ (14.26.4)]{KLS2010}. We have
$$
\eta_j(t)=\derlogbeta{t}=-\frac{q^{j-1}}{1+(1-t)q^{j-1}}
$$
and
$$
\frac{\partial}{\partial j} \eta_j(t)=-\frac{q^{j-1}\log q}{(1+(1-t)q^{j-1})^2}.
$$
The preceding fraction is negative for every real $j$ in $1\leq j\leq n-1$. Thus, for $n\geq 3$, we have the ordering
$$
\EtaPC{t}.
$$
We apply Theorem~\ref{teo:desigualdadestipo1} with $\tau=t$,
$$
R(t)=\frac{1}{\sqrt{2-t}}, \qquad\qquad
S(t)=\frac{1}{\sqrt{1+(1-t)q^{n-2}}}
$$
and $y_{n,k}$ denoting the $k$th zero of $\cqH{n}{\cdot}$.
\end{proof}

\begin{theorem}[Bounds for symmetric Al-Salam--Chihara zeros ($a=i\sqrt{1-t}$)]\label{teo:ASCim} Let $n\in\N$ with $n\geq 2$ and $a=i\sqrt{1-t}$, $0\leq t<1$. Then, for each $\kk$, the following inequalities hold:
\begin{equation}\label{eq:desZeroASCim}
\sqrt{t}\,\zcqH{k} \;\leq\; 
\zsim{k} \;\leq\;
\sqrt{1-(1-t)q^{n-2}}\,\zcqH{k},
\end{equation}
with equality attained at $n=2$. Moreover, for $n\geq3$, the functions
\begin{equation}\label{eq:funASCim}
	\frac{1}{\sqrt{1-(1-t)q^{n-2}}}\,\zsim{k} \ee
	\frac{1}{\sqrt{t}}\,\zsim{k}
\end{equation}
increase and decrease, respectively, as $t$ increases in $[0,\,1)$, and converge to $\zcqH{k}$. For $n=2$, both functions are constant and equal to ${\sf h}_{2,1}(q)$.
\end{theorem}
\begin{proof}
By the recurrence relation~\cite[Eq.\ (14.8.4)]{KLS2010} with $a=i\sqrt{1-t}$, we have
	$$
	\recsmall{\SSStim{0}{x}=1}{\SSStim{1}{x}=2x}{\SSStim{j+1}{x} \,=\,
	2x\,\SSStim{j}{x} \,-\, 
	(1-q^j)(1-(1-t)q^{j-1})\SSStim{j-1}{x},}
	$$
	j=1,2\ldots. Hence the corresponding monic recurrence coefficient is
$$
\beta_j(t)=\frac{(1-q^j)(1-(1-t)q^{j-1})}{4}.
$$
Note that
$$
\lim_{t\rightarrow  1}\beta_j(t)=\frac{1-q^j}{4}=B_j^{[\cqH{n}{\cdot} ]}.
$$
We have
$$
\eta_j(t)=\derlogbeta{t}=\frac{q^{j-1}}{1-(1-t)q^{j-1}}
$$
and
$$
\frac{\partial}{\partial j} \eta_j(t)=\frac{q^{j-1}\log q}{(1-(1-t)q^{j-1})^2}\,<\,0
$$
for every real $j$ in $1\leq j\leq n-1$. Thus, we have the ordering
$$
\EtaPD{t}.
$$
We apply Theorem~\ref{teo:desigualdadestipo1} with $\tau=t$,
$$
R(t)=\frac{1}{\sqrt{t}},\qquad\qquad 
S(t)=\frac{1}{\sqrt{1-(1-t)q^{n-2}}}
$$
and $y_{n,k}$ denoting the $k$th zero of $\cqH{n}{\cdot}$.
\end{proof}

\begin{figure}[h!]
\centering
\begin{minipage}[c]{0.52\textwidth}
    \centering
    {\small
    \begin{tabular}{c|c|c|c|c}
        $k$ & low.\ (\ref{eq:desNanhoJordaanRe}) & low.\ (\ref{eq:desZeroASCre})  & $s_{15,k}\left(\sqrt{\frac25} \Big|\frac{7}{10}\right)$ & upp.\ (\ref{eq:desZeroASCre}) \\
        \hline
1 & 0.5896 & 0.9502 & \textbf{0.9609} & 1.1222 \\ 
2 & - & 0.8597 & \textbf{0.8817} & 1.0153 \\ 
3 & - & 0.7465 & \textbf{0.7750} & 0.8816 \\ 
4 & - & 0.6163 & \textbf{0.6462} & 0.7278 \\ 
5 & - & 0.4731 & \textbf{0.4999} & 0.5587 \\ 
6 & - & 0.3205 & \textbf{0.3405} & 0.3785 \\ 
7 & - & 0.1618 & \textbf{0.1724} & 0.1910 \\ 
    \end{tabular}
    }
    \label{tab:ASCre}
\end{minipage}
\begin{minipage}[c]{0.46\textwidth}
    \centering
    \includegraphics[width=\textwidth]{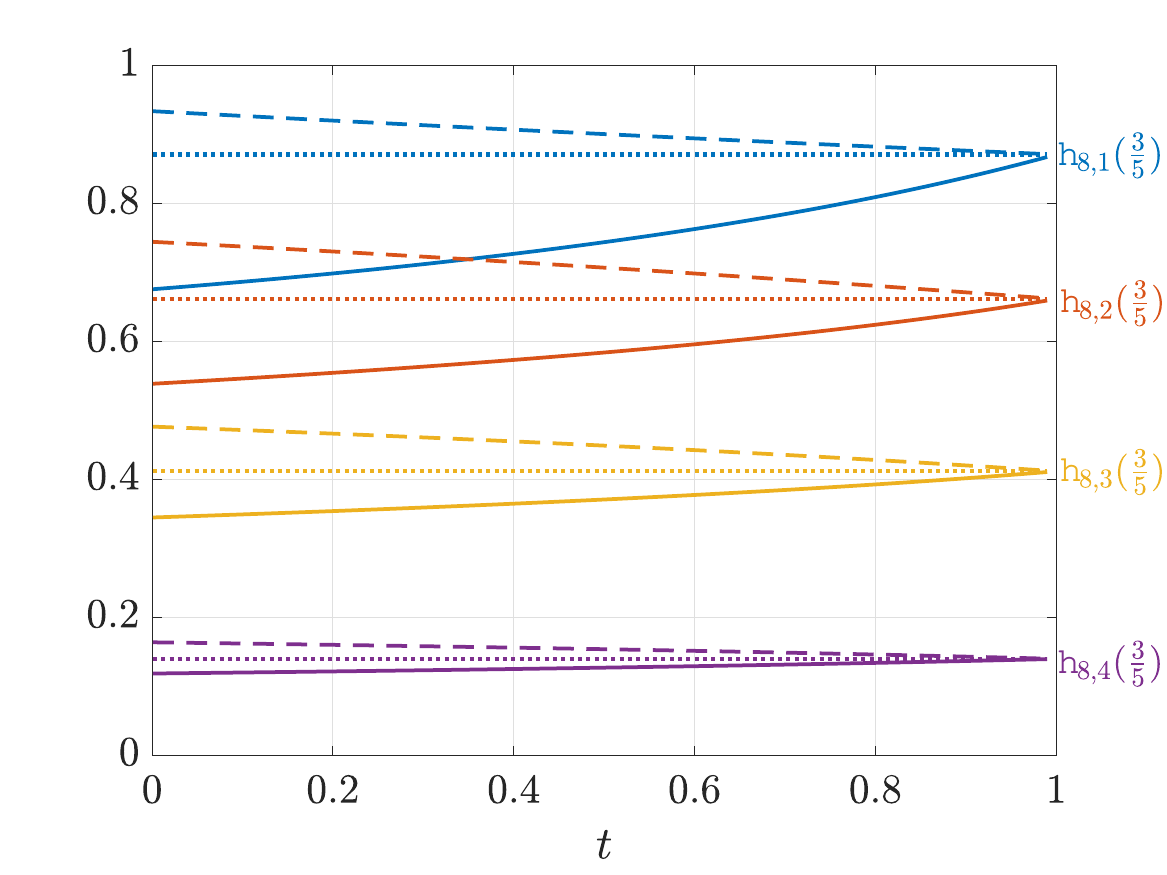}
\end{minipage}
\caption{Left: lower bound (\ref{eq:desNanhoJordaanRe}) for the largest zero, together with the bounds in (\ref{eq:desZeroASCre}) for each positive Al-Salam--Chihara zero ($a=\sqrt{1-t}$) with $n=15$, $t=3/5$, and $q=7/10$. Right: monotone functions in (\ref{eq:funASCre}) approaching the positive continuous \mbox{$q$-Hermite} zeros as $t$ increases with $n=8$ and $q=3/5$ on the interval $0<t<1$.}
\label{fig:ASCre}
\end{figure}

\begin{figure}[h!]
\centering
\begin{minipage}[c]{0.52\textwidth}
    \centering
    {\small
    \begin{tabular}{c|c|c|c|c}
        $k$ & low.\ (\ref{eq:desNanhoJordaanIm}) & low.\ (\ref{eq:desZeroASCim})  & \!$s_{15,k}\left(i\sqrt{\frac{3}{10}} \Big|\frac{4}{5}\right)$\! & upp.\ (\ref{eq:desZeroASCim}) \\
        \hline
1 & 0.4090 & 0.7594 & \textbf{0.8903} & 0.9002 \\ 
2 &  - & 0.6726 & \textbf{0.7774} & 0.7972 \\ 
3 &  - &  0.5752 & \textbf{0.6557} & 0.6818 \\ 
4 &  - &  0.4695 & \textbf{0.5282} & 0.5565 \\ 
5 &  - & 0.3575 & \textbf{0.3975} & 0.4237 \\ 
6 &  - & 0.2408 & \textbf{0.2652} & 0.2854 \\ 
7 &  - & 0.1211 & \textbf{0.1326} & 0.1436 \\ 
    \end{tabular}
    }
    \label{tab:ASCim}
\end{minipage}
\begin{minipage}[c]{0.47\textwidth}
    \centering
    \includegraphics[width=\textwidth]{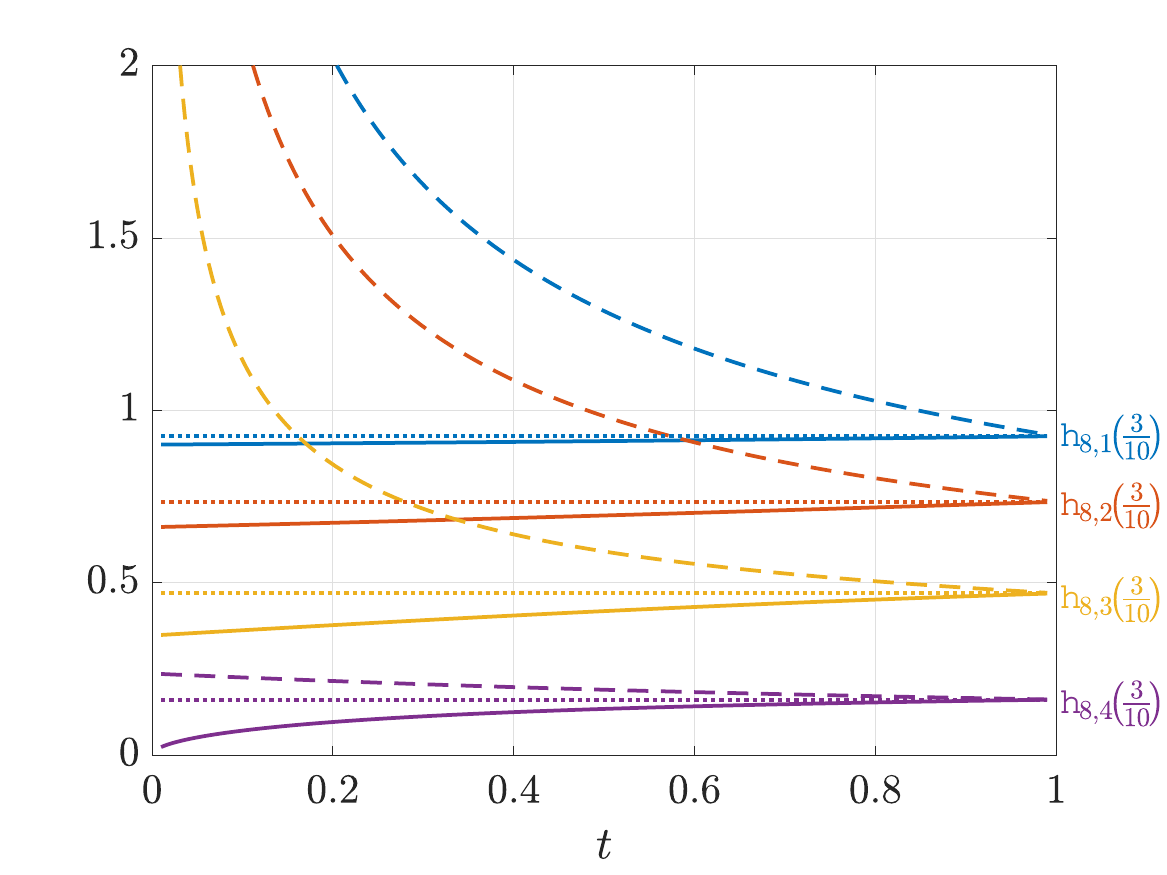}
\end{minipage}
\caption{Left: lower bound (\ref{eq:desNanhoJordaanIm}) for the largest zero, together with the bounds in (\ref{eq:desZeroASCim}) for each positive Al-Salam--Chihara zero ($a=i\sqrt{1-t}$) with $n=15$, $t=7/10$, and $q=4/5$. Right: monotone functions in (\ref{eq:funASCim}) approaching the positive continuous \mbox{$q$-Hermite} zeros as $t$ increases with $n=8$ and $q=3/10$ on $0<t<1$.}
\label{fig:ASCim}
\end{figure}

Nangho and Jordaan~\cite[Thm.~4.3]{NanghoJordaan2019} give a lower bound for the largest positive zero of the Askey--Wilson polynomial. Specializing the parameters to the Al-Salam--Chihara case gives
\begin{equation}\label{eq:desNanhoJordaanRe}
	\frac12\sqrt{(2-t)(1 - q^{n-1})}\,\leq\,\zs{1}
\end{equation}
and
\begin{equation}\label{eq:desNanhoJordaanIm}
	\frac12\sqrt{t(1 - q^{n-1})}\,\leq\,\zsim{1},
\end{equation}
for the real $(a=\sqrt{1-t})$ and purely imaginary ($a=i\sqrt{1-t}$) cases, respectively. The tables in Figures~\ref{fig:ASCre} and~\ref{fig:ASCim} show that the corresponding lower bounds in Theorems~\ref{teo:ASCre} and~\ref{teo:ASCim} can be considerably sharper.

\subsection{$q$-Meixner--Pollaczek}\label{subsec:qMP} The $q$-Meixner--Pollaczek polynomial of degree $n\geq 0$ with parameter $0<q<1$ is defined by
\begin{equation*}
	\qMP{n}{x(\phi)}=a^{-n}e^{-in\phi}\frac{(a^2;q)_n}{(q;q)_n}\TrPhiDo{q^{-n}}{ae^{i(\theta+2\phi)}}{ae^{-i\theta}}{a^2}{0}{q}{q},\qquad x(\phi)=\cos(\theta+\phi).
\end{equation*}
These polynomials are symmetric if $\phi=\pi/2$. Their orthogonality measure is supported on $[-1,\,1]$ when $0<a<1$. Let
$$
\zerosinterv{-1}{\zqMP{n}}{\zqMP{2}}{\zqMP{1}}{1}
$$
be the zeros of $\mathcal P_n(x(\pi/2);q^\lambda\,|\,q)$ for $\lambda>0$.

\begin{theorem}[Monotonicity of symmetric $q$-Meixner–Pollaczek zeros with respect to $\lambda$] Let $n\in \N$ with $n\geq2$. The positive zeros of  $\mathcal P_n(x(\pi/2);q^\lambda\,|\,q)$ increase with $\lambda>0$ and converge to the corresponding continuous $q$-Hermite zeros. Thus, for each $\kk$ and $0<\lambda_1<\lambda_2$,
	$$
	\rho_{n,k}^{(\lambda_1)}(q)\,<\,\rho_{n,k}^{(\lambda_2)}(q),\qquad \rho_{n,k}^{(\lambda)}(q)\nearrow {\sf h}_{n,k}(q),\quad\text{as $\lambda\rightarrow\infty$} .
	$$
	\end{theorem}
\begin{proof}
The monic recurrence coefficient for the symmetric $q$-Meixner--Pollaczek polynomials~\cite[Eq.\ (14.9.4)]{KLS2010} is
	$$
	\beta_j(\lambda)=\frac{(1-q^j)(1-q^{j+2\lambda-1})}{4}.
	$$
	Thus,
	$$
	\eta_j(\lambda)=\derlog{\lambda}\beta_j(\lambda)=-\frac{2q^{j+2\lambda-1}\log q}{1-q^{j+2\lambda-1}}, \quad \jn.
	$$
Since $0<q<1$, it follows that, for $n\geq2$,
	$$
	0\,<\,\EtaPD{\lambda}.
	$$
Theorem~\ref{teo:teste} with $\tau=\lambda$ therefore shows that $\rho_{n,k}^{(\lambda)}(q)$ increases with $\lambda$. To complete the proof, observe that
	$$
	\lim_{\lambda\rightarrow\infty}\beta_j(\lambda)=\frac{1-q^j}{4}=B_j^{[\cqH{n}{\cdot}]}.
	$$
\end{proof}

\begin{theorem}[Monotonicity of symmetric $q$-Meixner–Pollaczek zeros with respect to $q$] Let $n\in \N$ with $n\geq2$. The positive zeros of  $\mathcal P_n(x(\pi/2);q^\lambda\,|\,q)$ decrease with $0<q<1$ and converge to the corresponding zeros of the Chebyshev polynomial of the second kind as $q\rightarrow 0^{+}$. Thus, for each $\kk$ and $0<q_1<q_2<1$,
	$$
	\rho_{n,k}^{(\lambda)}(q_2)\,<\,\rho_{n,k}^{(\lambda)}(q_1),
	\qquad 
	\rho_{n,k}^{(\lambda)}(q)\nearrow \cos(k\pi/(n+1))\quad\text{as $q\rightarrow 0^{+}$}.
	$$
	\begin{proof}
We have
		$$
		\beta_j(q)=\frac{(1-q^j)(1-q^{j+2\lambda-1})}{4}.
		$$
		Thus,
		$$
		\eta_j(q)=\derlog{q}\beta_j(q)=-\frac{jq^{j-1}}{1-q^j}-\frac{(j+2\lambda-1)q^{j+2\lambda-2}}{1-q^{j+2\lambda-1}}, \quad \jn,
		$$
with
		$$
		\frac{\partial}{\partial j}\eta_j(q)=\frac{q^{j-1}(q^j-1-j\log q)}{(1-q^j)^2}+\frac{q^{j+2\lambda-2}[q^{j+2\lambda-1}-1-(j+2\lambda-1)\log q]}{(1-q^{j+2\lambda-1})^2}.
		$$
Since $\log x<x-1$ for $0<x<1$ (see~\cite[Eq.\ (4.1.36)]{AbramowitzStegun1964}), we conclude that, for $n\geq2$,
		$$
		\EtaNC{q}\,<\,0.
		$$
Theorem~\ref{teo:teste} therefore shows that $\rho_{n,k}^{(\lambda)}(q)$ decreases as $q$ increases to 1. The proof is complete upon observing that
		$$
		\lim_{q\rightarrow 0^{+}}\beta_j(q)=1/4=B_j,
		$$
where $B_j$ is the recurrence coefficient for the monic Chebyshev polynomials of the second kind.
	\end{proof}
\end{theorem}

\begin{theorem}[Bounds for symmetric $q$-Meixner--Pollaczek zeros ($a=q^\lambda$)]\label{teo:qMP}
Let $n\in \N$ with $n\geq 2$, $0<q<1$, and $\lambda>0$. Then, for each $\kk$, the following inequalities hold:
	\begin{equation}\label{eq:desZeroqMP}
		\sqrt{\frac{(q^{n+2\lambda-2}-1)(q^{n-1}-1)}{(n+2\lambda-2)(n-1)}}\,\zMP{k} \;\leq\; 
		\zqMP{k} \;\leq\; 
		\sqrt{\frac{(q^{2\lambda}-1)(q-1)}{2\lambda}}\,\zMP{k},
	\end{equation}
with equality attained at $n=2$. Moreover, for $n\geq 3$ and $0<a<1$, the functions
	\begin{equation}\label{eq:funqMP}
		\sqrt{\frac{2\lambda}{(q^{2\lambda}-1)(q-1)}}\,\zqMP{k} \ee \sqrt{\frac{(n+2\lambda-2)(n-1)}{(q^{n+2\lambda-2}-1)(q^{n-1}-1)}}\,\zqMP{k}
	\end{equation}
are increasing and decreasing in $0<q<1$, respectively, and are bounded by $\zMP{k}$. For $n=2$, both functions are constant and equal to $p_{2,1}^{(\lambda)}$.
\end{theorem}

\begin{proof}
Consider the polynomials
	$$
	\qMPtil{n}{x}:=\qMP{n}{(q-1)x},\qquad\ninf.
	$$
By~\cite[Eq.\ (14.9.4)]{KLS2010}, they satisfy the recurrence relation
	$$
	\recsmall{\qMPtil{0}{x}=1}{\qMPtil{1}{x}=-2x}{\qMPtil{j+1}{x} \;=\; 
	\frac{2(q-1)}{1-q^{j+1}}\,x\,
	\qMPtil{j}{x} \,-\, 
	\frac{1-q^{2\lambda+j-1}}{1-q^{j+1}}\,\qMPtil{j-1}{x}, \qquad\jinf.}
	$$
The corresponding monic recurrence coefficient is
	$$
	\beta_{j}(q)=\frac{(1-q^{2\lambda+j-1})(1-q^j)}{4(q-1)^2}=\frac{[2\lambda+j-1]_q\,\, [j]_q}{4}.
	$$
Hence
	$$
	\lim_{q\rightarrow 1}\beta_j(q)=\frac{(2\lambda+j-1)j}{4}=B_j,
	$$
where $B_j$ is the recurrence coefficient for the monic Meixner--Pollaczek polynomials with $\phi=\pi/2$~\cite[Eq.\ (9.7.4)]{KLS2010}.
We have
	\begin{eqnarray*}
		\eta_j(q)=\derlog{q} \left(\frac{[2\lambda+j-1]_q\,\, [j]_q}{4}\right)\;=\;\frac{\partial}{\partial q}\left(\log\frac14 +\log[2\lambda+j-1]_q + \log[j]_q \right).
	\end{eqnarray*}
Hence
	$$
	\eta_j(q)=F_{2\lambda+j-1}(q) + F_{j}(q).
	$$
Thus, for $j=1,\ldots,n-2$,
	$$
	\eta_{j+1}(q)-\eta_j(q)=[F_{j+1}(q)-F_j(q)]+[F_{2\lambda+j}(q)-F_{2\lambda+j-1}(q)].
	$$
By Lemma~\ref{lema:ordenacaoF}, the differences in brackets above are positive. Thus, for $n\geq3$,
	$$
	\EtaPC{q}.
	$$
We apply Theorem~\ref{teo:desigualdadestipo1} with $\tau=q$,
	$$
	R(q)=\sqrt{\frac{2\lambda(q-1)}{q^{2\lambda}-1}}, \qquad\qquad
	S(q)=(1-q)\sqrt{\frac{(n+2\lambda-2)(n-1)}{(q^{n+2\lambda-2}-1)(q^{n-1}-1)}}.
	$$
and $y_{n,k}$ denoting the $k$th zero of $\MP{n}{\cdot\,}{\pi/2}$. Finally, we express the zeros of $\wt{\mathcal{P}}_n$ in terms of those of $\qMP{n}{\cdot\,}$.
	\end{proof}

\begin{figure}[ht]
\centering
\begin{minipage}[c]{0.51\textwidth}
    \centering
    \begin{tabular}{c|c|c|c}
        $k$ & low.\ (\ref{eq:desZeroqMP})  & $\rho_{14,k}^{(0.5)}(0.9)$ & upp.\ (\ref{eq:desZeroqMP}) \\
        \hline
1 & 0.5864 & \textbf{0.6277} & 1.0221 \\ 
2 & 0.4217 & \textbf{0.4927} & 0.7351 \\ 
3 & 0.3003 & \textbf{0.3752} & 0.5235 \\ 
4 & 0.2041 & \textbf{0.2698} & 0.3557 \\ 
5 & 0.1262 & \textbf{0.1757} & 0.2201 \\ 
6 & 0.0640 & \textbf{0.0939} & 0.1116 \\ 
7 & 0.0176 & \textbf{0.0275} & 0.0307 \\ 
    \end{tabular}
    \label{tab:qMP}
\end{minipage}
\begin{minipage}[c]{0.48\textwidth}
    \centering
    \includegraphics[width=\textwidth]{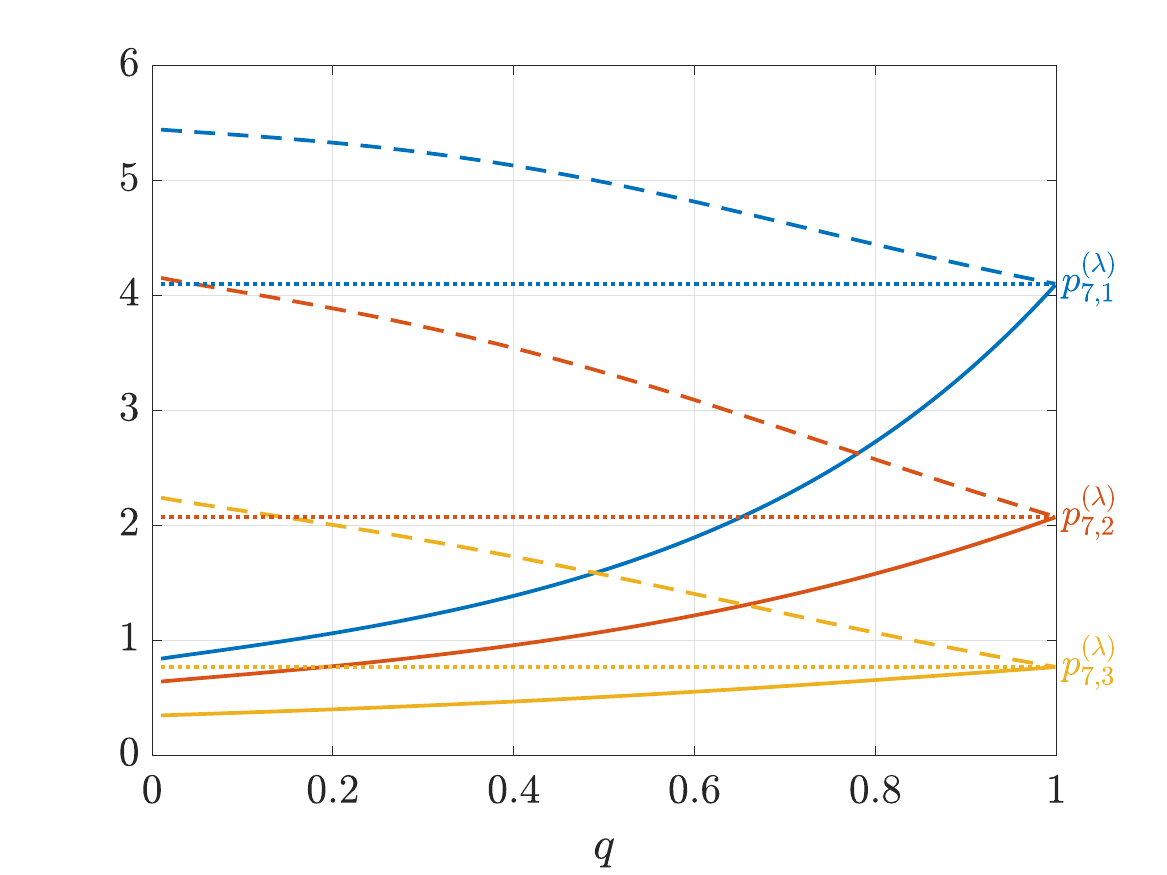}
\end{minipage}
\caption{Left: bounds in (\ref{eq:desZeroqMP}) for every positive \mbox{$q$-Meixner--Pollaczek} zero with $n=14$, $q=0.9$, and $\lambda=0.5$. Right: monotone functions in (\ref{eq:funqMP}) approaching the positive \mbox{Meixner--Pollaczek} zeros for $n=7$ and $\lambda=0.4$ on $0<q<1$.}
\label{fig:qMP}
\end{figure}

The studies~\cite{TookosJordaan2010,ErbTookos2011} establish interlacing for zeros of $q$-Meixner--Pollaczek polynomials with different parameter values while keeping $q$ fixed. Figure~\ref{fig:qMP} illustrates our results numerically.

\subsection{Discrete $q$-Hermite I}
Let the discrete $q$-Hermite I polynomial of degree $n\geq 0$ with parameter $0<q<1$ be defined by
$$
\dqHUm{n}{x} =q^{\binom{n}{2}}\DoPhiUm{q^{-n}}{x^{-1}}{0}{q}{-qx}.
$$ 
This is also the Al-Salam--Carlitz I polynomial with $a=-1$. These polynomials have a discrete orthogonality measure supported on the set $\{0\}\cup\{\pm q^k; k=0,1,2\ldots\}$.
Let
$$
\zerosinterv{-1}{\zdHUm{n}}{\zdHUm{2}}{\zdHUm{1}}{1}
$$
be the zeros of $\dqHUm{n}{\cdot}$ in decreasing order.

\begin{theorem}[Bounds for discrete $q$-Hermite I zeros]\label{teo:DqHerm1} Let $n\in\N$ with $n\geq 2$ and $0<q<1$. Then, for each $\kk$, the following inequalities hold:
\begin{equation}\label{eq:desZeroDqHerm1}
	\sqrt{\frac{2(1-q^{n-1})}{(n-1)q^{2-n}}}\,h_{n,k} \;\leq\;
	\varsigma_{n,k}(q) \;\leq\; 
	\sqrt{2(1-q)}\,h_{n,k},
\end{equation}
with equality attained at $n=2$. Moreover, for $n\geq 3$, the functions
\begin{equation}\label{eq:funDqHerm1}
	\frac{1}{\sqrt{2(1-q)}}\,\zdHUm{k} \ee
	\sqrt{\frac{(n-1)q^{2-n}}{2(1-q^{n-1})}}\,\zdHUm{k}
\end{equation}
are increasing and decreasing in $0<q<1$, respectively, and converge to $h_{n,k}$, $\kk$. For $n=2$, both functions are constant and equal to $h_{2,1}$.
\end{theorem}
\begin{proof}
Consider the symmetric polynomials
	$$
	\dqHUmtil{n}{x}:=\dqHUm{n}{x\sqrt{2(1-q)}}, \qquad n=0,1\ldots.
	$$
The preceding definition is motivated by the limit
$$
\lim_{q\rightarrow 1}\frac{\dqHUmtil{n}{x\sqrt{\frac{1+q}{2}}}}{(1-q^2)^{n/2}}=\frac{H_n(x)}{2^n},
$$
see~\cite[Eq.\ (14.28.12)]{KLS2010}. By~\cite[Eq.\ (14.28.3)]{KLS2010}, we have the recurrence
$$
\recsmall{\dqHUmtil{0}{x}=1}{\dqHUmtil{1}{x}=\sqrt{2(1-q)}\,x}{\dqHUmtil{j+1}{x} \;=\; 
	\sqrt{2(1-q)}\,x\,\dqHUmtil{j}{x} \,-\,
	q^{j-1}(1-q^j)\dqHUmtil{j-1}{x},\qquad \jinf.}
$$
The corresponding monic recurrence coefficient is
$$
\beta_j(q)=\frac{q^{j-1}}{2}[j]_q
$$
with
$$
\lim_{q\rightarrow 1}\beta_j(q)=\frac{j}{2}=B_j^{[H_n]}.
$$
Thus,
$$
\eta_j(q)=\derlogbeta{q}=\frac{j-1}{q}+F_j(q).
$$
By Lemma~\ref{lema:ordenacaoF}, for $n\geq3$,
$$
\EtaPC{q}.
$$
We now apply Theorem~\ref{teo:desigualdadestipo1} with $\tau=q$,
$$
R(q)=1, \qquad\qquad 
S(q)=\sqrt{\frac{(n-1)(q-1)q^2}{(q^{n-1}-1)q^n}}
$$
and $y_{n,k}$ denoting the $k$th zero of the Hermite polynomial. We then express the zeros of $\dqHUmtil{n}{\cdot}$ in terms of those of $\dqHUm{n}{\cdot}$.
\end{proof}

\begin{figure}[ht]
\centering

\begin{minipage}[c]{0.49\textwidth}
    \centering
    \begin{tabular}{c|c|c|c}
        $k$ & low.\ (\ref{eq:desZeroDqHerm1})  & $\varsigma_{15,k}(0.99)$ & upp.\ (\ref{eq:desZeroDqHerm1}) \\
        \hline
1 & 0.5772 & \textbf{0.5867} & 0.6364 \\ 
2 & 0.4708 & \textbf{0.4866} & 0.5190 \\ 
3 & 0.3806 & \textbf{0.3979} & 0.4196 \\ 
4 & 0.2983 & \textbf{0.3145} & 0.3289 \\ 
5 & 0.2206 & \textbf{0.2339} & 0.2432 \\ 
6 & 0.1457 & \textbf{0.1551} & 0.1607 \\ 
7 & 0.0725 & \textbf{0.0773} & 0.0799 \\ 
    \end{tabular}
    \label{tab:Dqherm1}
\end{minipage}
\begin{minipage}[c]{0.49\textwidth}
    \centering
    \includegraphics[width=\textwidth]{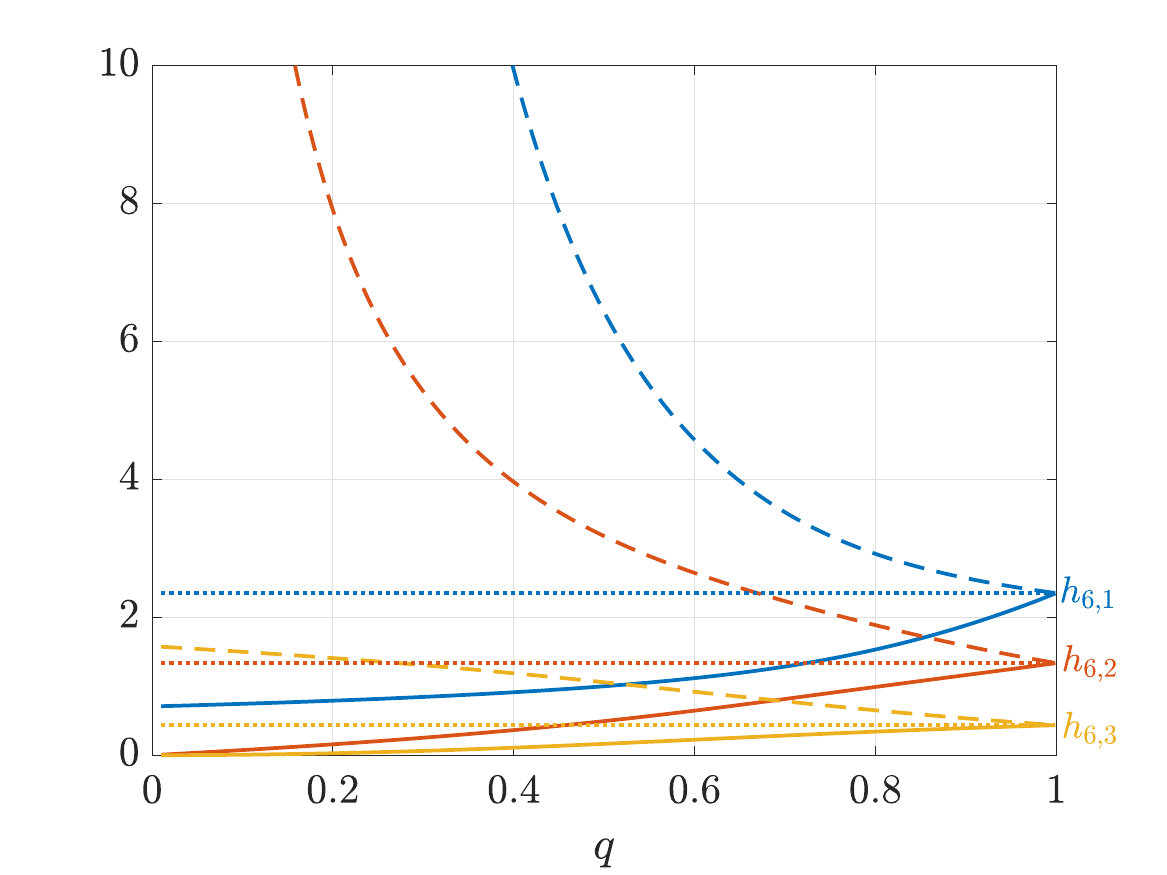}
 \end{minipage}
\caption{Left: bounds in (\ref{eq:desZeroDqHerm1}) for each positive discrete $q$-Hermite I zero with $n=15$ and $q=0.99$. Right: monotone functions in (\ref{eq:funDqHerm1}) approaching the positive Hermite zeros for $n=6$ on $0<q<1$.}
\label{fig:DqHerm1}
\end{figure}

Figure~\ref{fig:DqHerm1} gives numerical examples.

\subsection{Discrete $q$-Hermite II}
Let the discrete $q$-Hermite II polynomial of degree $n\geq0$ with parameter $0<q<1$ be defined by
$$
\dqHDo{n}{x}=i^{-n}q^{-\binom{n}{2}}\DoPhiZe{q^{-n}}{ix}{q}{-q^n}.
$$
This is also the Al-Salam--Carlitz II polynomial with $a=-1$. These polynomials are monic and have a discrete orthogonality measure supported on the set $\{0\}$ $\bigcup$ $\{\pm q^k; k\in \Z\}$. The results are motivated by the limit
\begin{equation}\label{eq:limDQHer-Her}
	\lim_{q\rightarrow 1}\frac{\dqHDo{n}{x\sqrt{1-q^2}}}{(1-q^2)^{n/2}}=\frac{H_n(x)}{2^n},
\end{equation}
see~\cite[Eq.\ (14.29.14)]{KLS2010}. Let
$$
\zerosinterv{-\infty}{\zdHDo{n}}{\zdHDo{2}}{\zdHDo{1}}{\infty}
$$
be the zeros of $\dqHDo{n}{\cdot}$ in decreasing order.

\begin{theorem}[Monotonicity of discrete $q$-Hermite II zeros] Let $n\in \N$ with $n\geq2$. The positive zeros of $\dqHDo{n}{\cdot}$ decrease with $0<q<1$. Thus, for each $\kk$ and $0<\!q_1\!<\!q_2\!<1$,
$$
\zeta_{n,k}(q_2)\,<\,\zeta_{n,k}(q_1).
$$	
\end{theorem}
\begin{proof}
The recurrence coefficient for the discrete $q$-Hermite II polynomials is
	$$
	\beta_j(q)=q^{-2j+1}(1-q^j).
	$$
Thus, for $\jn$,
	$$
	\eta_j(q)=\derlog{q}\beta_j(q)=\frac{1}{q}\left(1-j-\frac{j}{1-q^j}\right)<0
	$$
	and
	$$
	\eta_{j+1}(q)-\eta_j(q)=\frac{1}{q}\left[-1-\left(\frac{j+1}{1-q^{j+1}}-\frac{j}{1-q^j}\right)\right].
	$$
Since the function $f(t)=t/(1-q^t)$ increases with $t>0$, it follows that, for $n\geq2$,
	$$
	\EtaND{q}\,<\,0.
	$$
The result follows from Theorem~\ref{teo:teste} with $\tau=q$.
\end{proof}

\begin{theorem}[Bounds for discrete $q$-Hermite II zeros]\label{teo:DqHerm2} Let $n\in\N$ with $n\geq 2$ and \linebreak $0<q<1$. Then, for each $\kk$, the following inequalities hold:
\begin{equation}\label{eq:desZeroDqHerm2}
	\sqrt{\frac{2(1-q)}{q}}\,h_{n,k} \;\leq\; 
	\zdHDo{k} \;\leq\;
	\sqrt{\frac{2(1-q^{n-1})}{(n-1)q^{2n-3}}}\,h_{n,k},
\end{equation}
with equality attained at $n=2$. Moreover, for $n\geq 3$, the functions
\begin{equation}\label{eq:funDqHerm2}
	\sqrt{\frac{(n-1)q^{2n-3}}{2(1-q^{n-1})}}\,\zdHDo{k} \ee
	\sqrt{\frac{q}{2(1-q)}}\,\zdHDo{k} 
\end{equation}
are increasing and decreasing in $0<q<1$, respectively, and converge to $h_{n,k}$, $\kk$. For $n=2$, both functions are constant and equal to $h_{2,1}$.
\end{theorem}
\begin{proof}
Consider the symmetric polynomials
$$
\dqHDotil{n}{x} :=\dqHDo{n}{x\sqrt{1-q^2}},\qquad n=0,1\ldots,
$$
which, by~\cite[Eq.\ (14.29.4)]{KLS2010}, satisfy the recurrence relation
$$
\recsmall{\dqHDotil{0}{x}=1}{\dqHDotil{1}{x}=\sqrt{1-q^2}\,x}{\dqHDotil{j+1}{x}\,=\,\sqrt{1-q^2}\,x\,
	\dqHDotil{j}{x} \,-\, 
	q^{-2j+1}(1-q^j)\,\dqHDotil{j-1}{x},\qquad j=1,2,\ldots.}
$$
The corresponding monic recurrence coefficient is
$$
\beta_j(q)=\frac{q^{-2j+1}(1-q^j)}{1-q^2}
$$
with
$$
\lim_{q\rightarrow 1}\beta_j(q)=\frac{j}{2}=B_j^{[H_n]}.
$$
We have
$$
\eta_j(q)=\frac{\partial}{\partial q}[\log\beta_j(q)]=\frac{-2j+1}{q}+F_j(q)-\frac{1}{1+q}.
$$
Hence
$$
\eta_{j+1}(q)-\eta_j(q)\,=\,-\frac{2}{q}+F_{j+1}(q)-F_j(q).
$$
By Lemma~\ref{lema:ordenacaoF},
$$
-2\,<\,q(\eta_{j+1}(q)-\eta_j(q))\,<\,-\frac32.
$$
Therefore, $\eta_{j+1}(q)-\eta_j(q)<-\frac{3}{2q}<0$. Thus, for $n\geq 3$,
$$
\EtaND{q}.
$$
We apply Theorem~\ref{teo:desigualdadestipo1} with $\tau=q$,
$$
R(q)=\sqrt{\frac{q(q+1)}{2}}, \qquad\qquad
S(q)=\sqrt{\frac{(n-1)q^{2n-3}(q^2-1)}{2(q^{n-1}-1)}}
$$
and $y_{n,k}$ denoting the $k$th zero of $H_n$. We then express the zeros of $\dqHDotil{n}{\cdot}$ in terms of those of $\dqHDo{n}{\cdot}$.
\end{proof}

Tcheutia, Jooste, and Koepf~\cite[Eq.\ (18)]{TcheutiaJoosteKoepf2018} give the following lower bound for the largest discrete $q$-Hermite II zero with $0<q<1$:
{\footnotesize
\begin{eqnarray}\label{des:Tcheutia}
\sqrt{\frac{
(q+q^3-q^2-q^n)(q^2+q+1)
+\sqrt{(q^2+q^n-q-q^3)^2(q^2+q+1)^2
-4(q^n-q^3)(q^n-q)q^2}
}{2q^{2n-2}}}<\zdHDo{1}.
\end{eqnarray}}

\begin{figure}[ht]
\centering
\begin{minipage}[c]{0.51\textwidth}
    \centering
    {\small
    \begin{tabular}{c|c|c|c|c}
        $k$ & low.\ (\ref{des:Tcheutia}) & low.\ (\ref{eq:desZeroDqHerm2})  & $\zeta_{13,k}(0.999)$ & upp.\ (\ref{eq:desZeroDqHerm2}) \\
        \hline
1 & 0.17120 & 0.18351 & \textbf{0.18477} & 0.18503 \\ 
2 & - & 0.14527 & \textbf{0.14603} & 0.14647 \\ 
3 & - & 0.11274 & \textbf{0.11322} & 0.11368 \\ 
4 & - & 0.08291 & \textbf{0.08320} & 0.08360 \\ 
5 & - & 0.05459 & \textbf{0.05475} & 0.05504 \\ 
6 & - & 0.02710 & \textbf{0.02718} & 0.02733 \\ 
    \end{tabular}
    }
    \label{tab:Dqherm2}
\end{minipage}
\begin{minipage}[c]{0.48\textwidth}
    \centering
    \includegraphics[width=\textwidth]{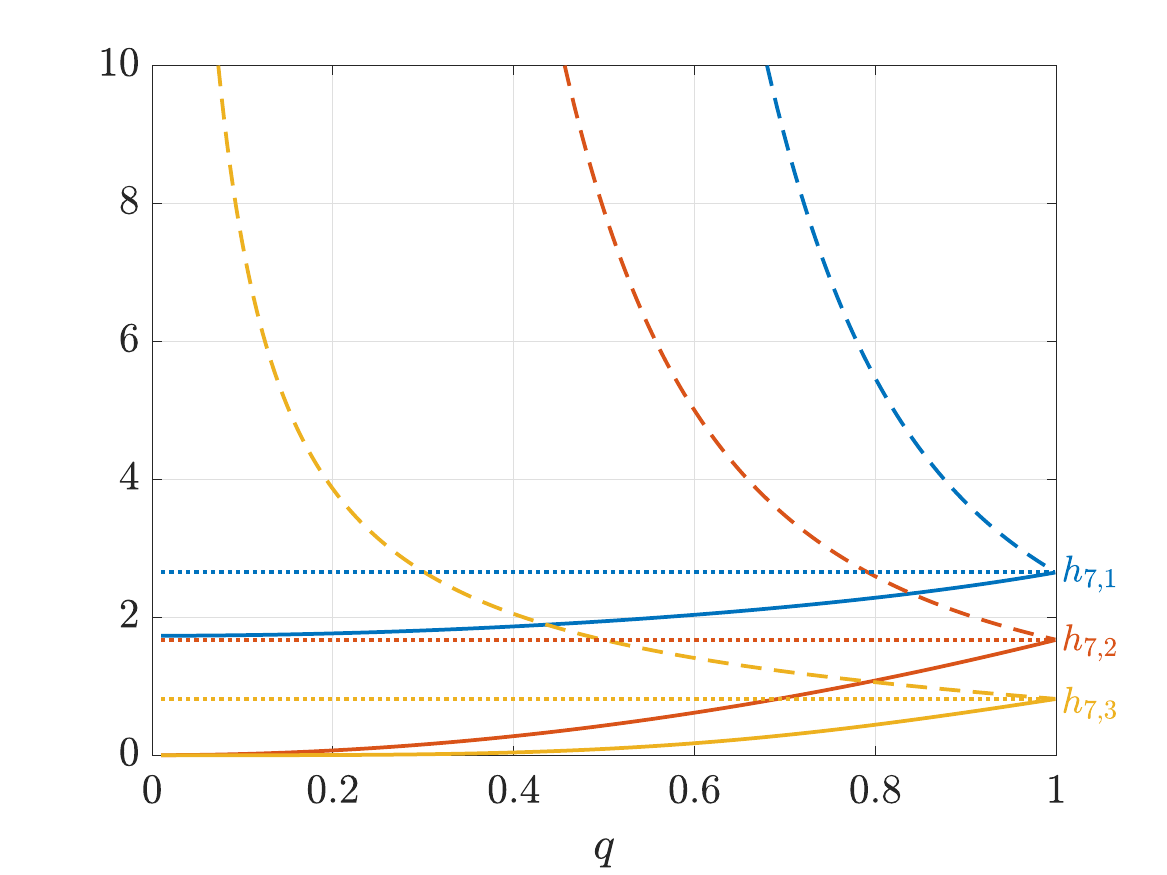}
\end{minipage}
\caption{Left: lower bound (\ref{des:Tcheutia}) for the largest zero, together with the bounds in (\ref{eq:desZeroDqHerm2}) for each positive discrete \mbox{$q$-Hermite II} zero with $n=13$ and $q=0.999$. Right: monotone functions in (\ref{eq:funDqHerm2}) approaching the positive Hermite zeros for $n=7$ on $0<q<1$.}
\label{fig:DqHerm2}
\end{figure}

Figure~\ref{fig:DqHerm2} illustrates the sharpness of our bounds, including a comparison with the lower bound (\ref{des:Tcheutia}).

Further numerical tests indicate that the lower bound (\ref{des:Tcheutia}) can be sharper than ours as $q$ approaches zero. Our results give both a lower and an upper bound for each zero. Although the discrete $q$-Hermite II polynomials can be expressed in terms of the Al-Salam--Carlitz II polynomials through a complex change of variable and the choice $a=-1$, the bounds for the extreme zeros established in \cite[Prop.~14 and Thm.~15]{WakreoEtAl2024} are not directly applicable, since this parameter value lies outside the orthogonality range considered therein.

\subsection{Dual $q$-Krawtchouk} The dual $q$-Krawtchouk polynomial of degree $n\leq N$, with $N\in \N$ and parameter $0<q<1$, is defined by
\begin{equation*}
	\K_n(\lambda(x);c,N\,|\,q):=\TrPhiDo{q^{-n}}{q^{-x}}{cq^{x-N}}{q^{-N}}{0}{q}{q},\qquad \lambda(x):=q^{-x}+cq^{x-N}.
\end{equation*}
With $c<0$, these polynomials have a discrete orthogonality measure supported on the points $\{\lambda(x)\}_{x=0}^N$. In particular, the polynomials are symmetric if $c=-1$. Let
$$
\zerosinterv{1-q^{-N}}{\zdqK{n}}{\zdqK{2}}{\zdqK{1}}{q^{-N}-1}
$$
be the zeros of $\K_n(\cdot\,;-1,N\,|\,q)$.

\begin{theorem}[Monotonicity of symmetric dual $q$-Krawtchouk] Let $n, N\in \N$ with \linebreak $2\leq n\leq N$. The positive zeros of $\K_n(\cdot\,;-1,N\,|\,q)$ increase with $N$. Thus, for each $\kk$ and $n\leq N_1<N_2$,
$$
\kappa_{n,k}(N_1\,|\,q) \,<\, \kappa_{n,k}(N_2\,|\,q).
$$
\end{theorem}
\begin{proof}
The monic recurrence coefficient for the symmetric dual $q$-Krawtchouk polynomials~\cite[Eq.\ (14.17.4)]{KLS2010} is
$$
\beta_j(N)=q^{-N}(q^j-1)(1-q^{j-N-1}).
$$
Thus, for $\jn$,
$$
\eta_j(N)=\derlog{N}\beta_j(N)=-\log q \left( 1+\frac{1}{1-q^{N-j+1}}\right)>0
$$
and, for $j=1,\ldots,n-2$,
$$
\eta_{j+1}(N)-\eta_j(N)=-\log q\left[ \frac{q^{N-j}(1-q)}{(1-q^{N-j})(1-q^{N-j+1})}\right]>0.
$$
Therefore, for $n\geq 2$,
$$
0\,<\,\EtaPC{N}.
$$
Theorem~\ref{teo:teste} with $\tau=N$ proves the result.
\end{proof}

\begin{theorem}[Bounds for symmetric dual $q$-Krawtchouk zeros in terms of Krawtchouk zeros]\label{teo:desdqK} Let $n,\,N \in \N$ with $2\leq n\leq N$ and $0<q<1$. Then, for each $\kk$, the following inequalities hold:
\begin{eqnarray}\label{eq:desZerodqK}
	\frac{2}{q^{N+1}}\,\sqrt{\frac{(1-q^{n-1})(1-q^{N-n+2})q^n}{(n-1)(N+2-n)}}\,\left(k_{n,k}(N)-\frac{N}{2}\right)\;&\leq &\; \kappa_{n,k}(N|q)\;\leq\;\\
	 \frac{2}{q^N}\,\sqrt{\frac{(1-q)(1-q^N)}{N}}\,\left(k_{n,k}(N)-\frac{N}{2}\right),&&
\end{eqnarray}
with equality attained at $n=2$. Moreover, for $n\geq 3$, the functions
\begin{equation}\label{eq:fundqK}
	\frac{q^N}{2}\sqrt{\frac{N}{(1-q)(1-q^N)}}\,\zdqK{k} \ee \frac{q^{N+1}}{2}\sqrt{\frac{(n-1)(N+2-n)}{(1-q^{n-1})(1-q^{N-n+2})q^n}}\,\zdqK{k}
\end{equation}
are increasing and decreasing in $0<q<1$, respectively, and converge to $k_{n,k}(N)-\frac{N}{2}$, $\kk$. For $n=2$, both functions are constant and equal to $k_{2,1}-\frac{N}{2}$.
\end{theorem}
\begin{proof}
Consider the symmetric polynomials
	$$
	\wt\K_j(x):=\K_j(2(1-q)x;\,-1,\,N\,|\,q), \qquad j=0,\ldots,N.
	$$
By~\cite[Eq.\ (14.17.3)]{KLS2010}, they satisfy the recurrence
	$$
	\recsmall{\wt\K_0(x)=1}{\wt\K_1(x)=\frac{2q^{N}(1-q)}{q^N-1}x}{\wt\K_{j+1}(x)\,=\,\frac{2(1-q)}{1-q^{j-N}}\,x\,\wt\K_j(x)\,+\,\frac{q^{-N}(1-q^j)}{1-q^{j-N}}\,\wt\K_{j-1}(x), \qquad\jN.}
	$$
The corresponding monic recurrence coefficient is
	\begin{eqnarray*}
		\beta_j(q)\,=\,\frac{q^{-N}(q^j-1)(1-q^{j-1-N})}{4(1-q)^2}\,=\,\frac14\, q^{j-2N-1}\,[j]_q\,[N-j+1]_q.
	\end{eqnarray*}
Moreover,
	$$
	\lim_{q\rightarrow 1}\beta_j(q)=\frac{j(N-j+1)}{4}=B_j,
	$$
where $B_j$ is the recurrence coefficient for the monic Krawtchouk polynomials in the variable $x+\frac{N}{2}$ with $p=1/2$; see~\cite[Eq.\ (9.11.4)]{KLS2010}.

We have
	\begin{eqnarray*}
		\eta_j(q)\,=\,\derlog{q}\beta_j(q)\,=\,\frac{j-2N-1}{q}+F_j(q)+F_{N-j+1}(q), \qquad\jn.
	\end{eqnarray*}
With $3\leq n\leq N$, Lemma~\ref{lema:ordenacaoF} implies
	$$
	\EtaPC{q}.
	$$
We apply Theorem~\ref{teo:desigualdadestipo1} with $\tau=q$,
	$$
	R(q)=q^N\sqrt{\frac{N(1-q)}{1-q^N}}, \qquad\qquad
	S(q)=q^{N+1}(1-q)\sqrt{\frac{(n-1)(N+2-n)}{(1-q^{n-1})(1-q^{N-n+2})q^n}}
	$$
and $y_{n,k}$ denoting the $k$th zero of $K_n\left(x+\frac{N}{2};\frac12,N\right)$. Finally, we express the zeros of $\wt\K_n$ in terms of those of $\K_n(\cdot\,;-1,N\,|\,q)$.
\end{proof}

\begin{figure}[ht]
\centering
\begin{minipage}[c]{0.51\textwidth}
    \centering
    \begin{tabular}{c|c|c|c}
        $k$ & low.\ (\ref{eq:desZerodqK})  & $\kappa_{13,k}(21|0.9)$ & upp.\ (\ref{eq:desZerodqK}) \\
        \hline
1 & 6.4228 & \textbf{7.2235} & 7.6913 \\ 
2 & 5.6508 & \textbf{6.2573} & 6.7668 \\ 
3 & 4.7275 & \textbf{5.2323} & 5.6611 \\ 
4 & 3.6604 & \textbf{4.0687} & 4.3833 \\ 
5 & 2.4924 & \textbf{2.7802} & 2.9846 \\ 
6 & 1.2614 & \textbf{1.4099} & 1.5105 \\ 
    \end{tabular}
    \label{tab:dqK}
\end{minipage}
\begin{minipage}[c]{0.48\textwidth}
    \centering
    \includegraphics[width=\textwidth]{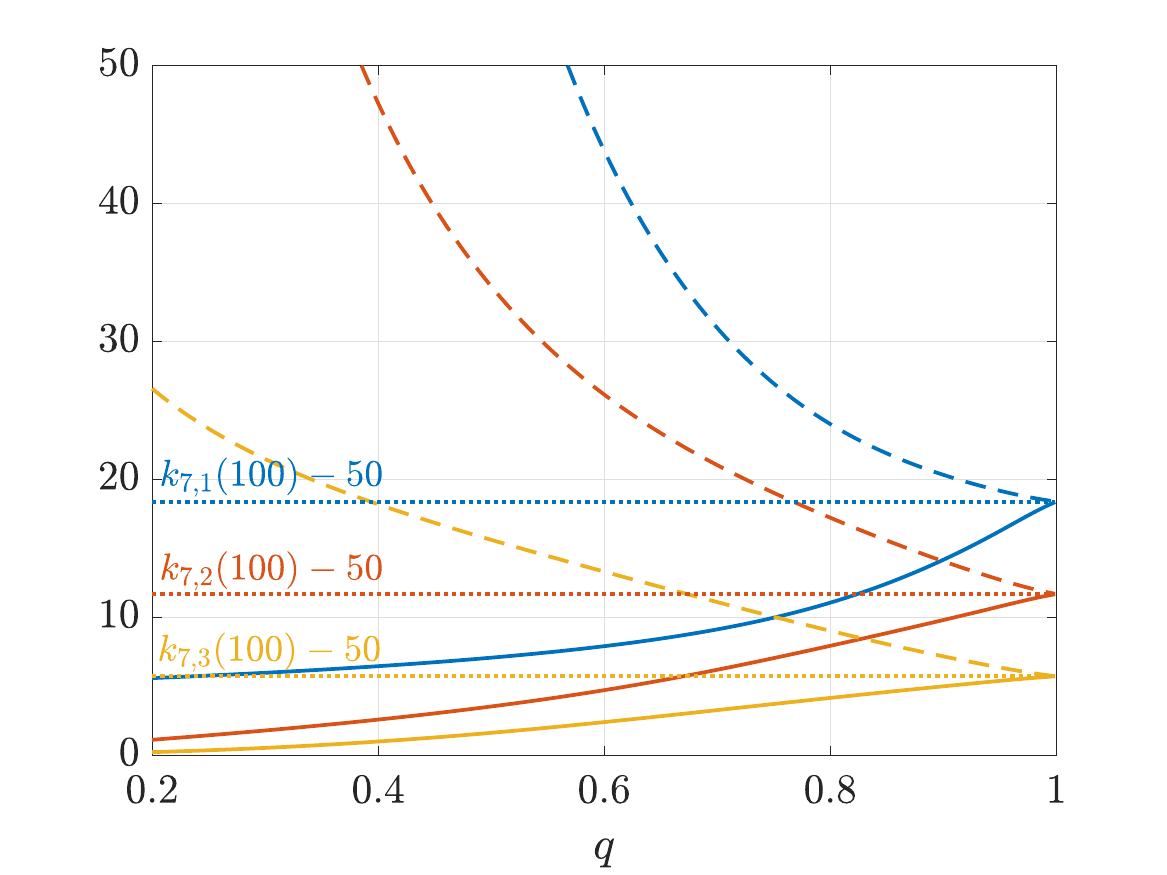}
\end{minipage}
\caption{Left: bounds in (\ref{eq:desZerodqK}) for each positive dual $q$-Krawtchouk zero with $n=13$, $N=21$, and $q=0.9$. Right: monotone functions in (\ref{eq:fundqK}) approaching the shifted Krawtchouk zeros for $n=7$ and $N=100$ on $0<q<1$.}
\label{fig:DqKraw}
\end{figure}

Figure~\ref{fig:DqKraw} gives numerical examples.

\begin{theorem}[Bounds for symmetric dual $q$-Krawtchouk zeros in terms of \linebreak discrete $q$-Hermite I zeros]\label{teo:desdqK2H}
Let $n,N\in \N$ with $2\leq n\leq N$ and $0<q<1$. Then, for each $\kk$, the following inequalities hold:
\begin{equation}\label{eq:desZerodqK2H}
	\frac{\sqrt{1-q^{N-n+2}}}{q^N}\,\varsigma_{n,k}(q) \;\leq\;
	\kappa_{n,k}(N) \;\leq\;
	\frac{\sqrt{1-q^N}}{q^N}\,\varsigma_{n,k}(q)
\end{equation}
with equality attained at $n=2$. Moreover, for $n\geq 3$, the functions
\begin{equation}\label{eq:fundqK2H}
	\frac{q^N}{\sqrt{1-q^N}}\,\kappa_{n,k}(N) \ee
	\frac{q^N}{\sqrt{1-q^{N-n+2}}}\,\kappa_{n,k}(N)
\end{equation}
are increasing and decreasing in $N$, respectively, and converge to $\varsigma_{n,k}(q)$, $\kk$. For $n=2$, both functions are constant and equal to $\varsigma_{2,1}$.
\end{theorem}
\begin{proof}
Consider the symmetric polynomials
	$$
	\widehat\K_j(x):=\K_j(x/q^N;-1,N\,|\,q),\qquad j=0,\ldots n,
	$$
whose corresponding monic recurrence coefficient is
	$$
	\beta_j(N)=q^{j-1}(1-q^j)(1-q^{N-j+1}).
	$$
We have
	$$
	\lim_{N\rightarrow\infty}\beta_j(N)=q^{j-1}(1-q^j)=B_j,
	$$
where $B_j$ is the recurrence coefficient for the discrete $q$-Hermite I polynomials~\cite[Eq.\ (14.28.4)]{KLS2010}.
For $\jn$,
	$$
	\eta_j(N)=\derlog{N}\beta_j(N)=-\frac{q^{N-j+1}\log q}{1-q^{N-j+1}}
	$$
and, for $j=1,\ldots,n-2$,
	$$
	\eta_{j+1}(N)-\eta_j(N)=-\log q\left[ \frac{q^{N-j}(1-q)}{(1-q^{N-j})(1-q^{N-j+1})}\right]>0.
	$$
Hence $\EtaPC{N}$. We apply Theorem~\ref{teo:desigualdadestipo1} with $\tau=N$,
	$$
	R(N)=\frac{1}{\sqrt{1-q^N}},\qquad\qquad
	S(N)=\frac{1}{\sqrt{1-q^{N-n+2}}}
	$$
and $y_{n,k}$ denoting the $k$th positive zero of $\dqHUm{n}{\cdot}$. Finally, we express the zeros of $\widehat\K_n$ in terms of those of $\K_n(\cdot\,;-1,N\,|\,q)$.
\end{proof}

\begin{figure}[ht]
\centering
\begin{minipage}[c]{0.51\textwidth}
    \centering
    \begin{tabular}{c|c|c|c}
        $k$ & low.\ (\ref{eq:desZerodqK2H})  & $\kappa_{13,k}(20|0.9)$ & upp.\ (\ref{eq:desZerodqK2H}) \\
        \hline
1 & 6.4228 & \textbf{7.2235} & 7.6913 \\ 
2 & 5.6508 & \textbf{6.2573} & 6.7668 \\ 
3 & 4.7275 & \textbf{5.2323} & 5.6611 \\ 
4 & 3.6604 & \textbf{4.0687} & 4.3833 \\ 
5 & 2.4924 & \textbf{2.7802} & 2.9846 \\ 
6 & 1.2614 & \textbf{1.4099} & 1.5105 \\     
\end{tabular}
    \label{tab:dqK2H}
\end{minipage}
\begin{minipage}[c]{0.48\textwidth}
    \centering
    \includegraphics[width=\textwidth]{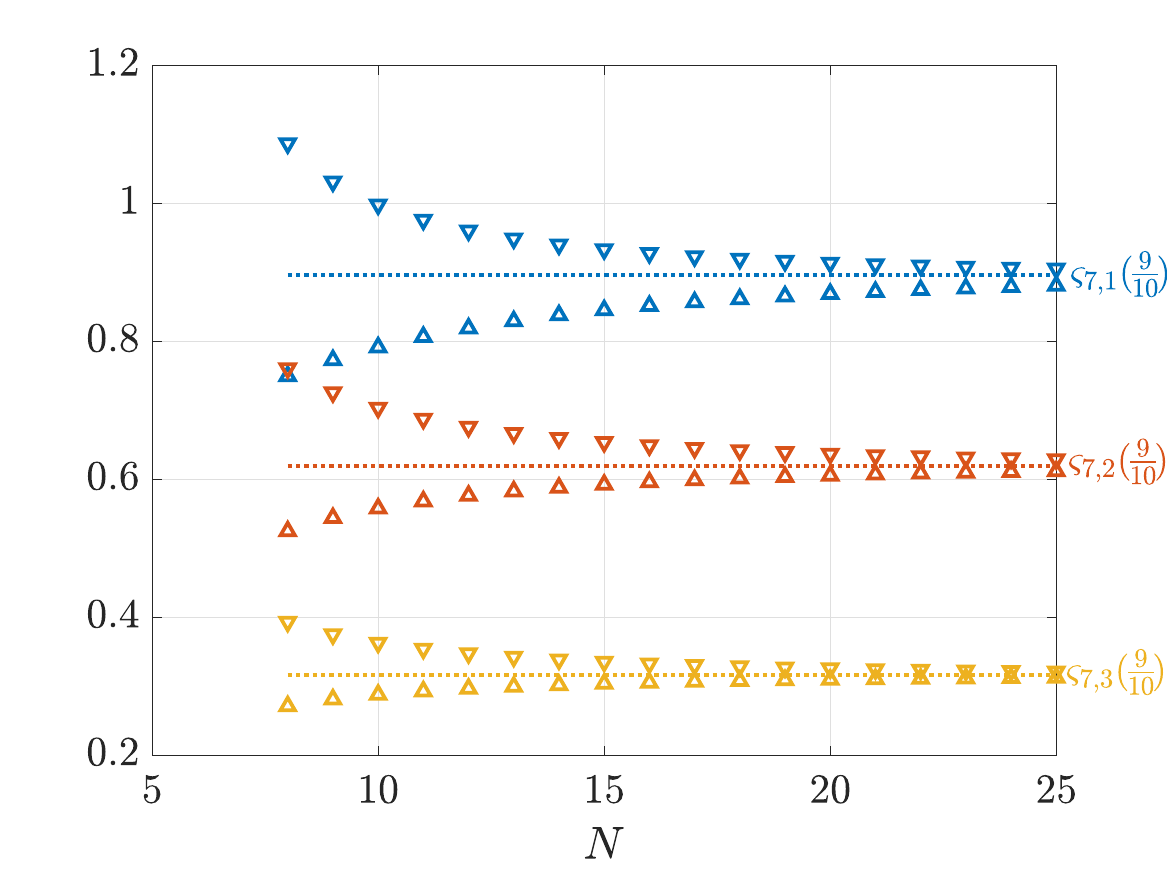}
  \end{minipage}
\caption{Left: bounds in (\ref{eq:desZerodqK2H}) for each positive dual $q$-Krawtchouk zero with $n=13$, $N=20$, and $q=0.9$. Right: monotone functions in (\ref{eq:fundqK2H}) approaching the positive discrete $q$-Hermite I zeros for $n=7$, $q=0.9$, and $N=8,9,\ldots,25$.}
\label{fig:DqKraw2H}
\end{figure}

Figure~\ref{fig:DqKraw2H} gives numerical examples.

\section{Concluding remarks}\label{sec:conclusao}

Known elementary bounds for the zeros of the limiting polynomials (Gegenbauer, Hermite, and others) can be used to derive new bounds for the zeros of the polynomials considered in Section~\ref{sec:aplicacoes}. Our criterion complements classical results on the monotonicity of zeros, such as Markov's theorem. It requires only the three-term recurrence relation and therefore dispenses with the need for an explicit expression for the weight function. This feature is particularly relevant for families of $q$-orthogonal polynomials, whose weight functions may have more complicated expressions~\cite{JordaanWangZhou2014,ErbTookos2011}.
The applications in Section~\ref{sec:aplicacoes} are illustrative and by no means exhaustive. Since the criterion requires only the three-term recurrence relation, it applies to any family of symmetric orthogonal polynomials whose coefficients satisfy the hypothesis of Theorem~\ref{teo:desigualdadestipo1}. Examples not treated here include the modified $q$-Lommel, the continuous $q$-ultraspherical (Rogers), and the symmetric Pollaczek polynomials.

\bibliographystyle{plain}
\bibliography{referencias.bib}

\end{document}